\documentclass[11pt]{article}

\usepackage{xcolor} 

\usepackage{enumerate}
\usepackage{enumitem}

\usepackage{hyperref}

\usepackage{amsmath, amsrefs}
\usepackage{amsthm}
\usepackage{amssymb}
\usepackage{amsfonts}
\usepackage{bbm}
\usepackage{upgreek}

\usepackage[title, toc]{appendix}

\usepackage{microtype}

\usepackage{standalone} 
\usepackage{tikz}
\usetikzlibrary{arrows}
\usetikzlibrary{decorations.markings}
\usepackage{color}
\usepackage{graphicx}
\usepackage{fullpage}
\usepackage{float}
\usepackage{wrapfig}
\usepackage{caption}
\usepackage{subcaption}
\usepackage{listings}
\usepackage{verbatim}
\numberwithin{equation}{section}

\usepackage{makecell}

\DeclareMathOperator{\Var}{Var}

\DeclareMathOperator*{\im}{Im}
\DeclareMathOperator*{\re}{Re}

\newcommand{\beq}{ \begin{equation} }
\newcommand{\eeq}{ \end{equation} }
\newcommand{\beqq}{ \begin{equation*} }
\newcommand{\eeqq}{ \end{equation*} }

\def \dd {\mathrm{d}}
\def \ii {\mathrm{i}}

\def \a {\alpha}
\def \b {\beta}
\def \g {\gamma}
\def \e {\varepsilon}

\def \d {\delta}
\def \la {\lambda}
\def \s {\sigma}

\def \bN {\mathbb{N}}

\def \bR {\mathbb{R}}
\def \bC {\mathbb{C}}

\def \ZZ {\mathbb{Z}}

\def \CC {\mathbb{C}}
\def \EE {\mathbb{E}}
\def \PP {\mathbb{P}}

\def \bE {\mathbb{E}}

\def \cF {\mathcal{F}}
\def \cN {\mathcal{N}}
\def \cG {\mathcal{G}}

\def \cS {\mathcal{S}}
\def \cE {\mathcal{E}}
\def \cA {\mathcal{A}}
\def \cL {\mathcal{L}}
\def \cZ {\mathcal{Z}}

\def \gt {\tilde{\gamma}}

\def \xt {\tilde{x}}

\def \lah {\hat{\lambda}}

\def \gh {\hat{\gamma}}

\def \event {\mathcal{E}_\xi}
\def \Fone {\mathcal{F}^{(1)}_\d}
\def \Ftwo {\mathcal{F}^{(2)}_K}
\def \Fthree {\mathcal{F}^{(3)}_{t,T}}
\def \Ffour {\mathcal{F}^{(4)}_{r,R}}
\def \Ffive {\mathcal{F}_{K,Q}^{(5)}}
\def \Fsix {\mathcal{F}^{(6)}_{K,M}}

\def \Olog {\tilde{\tilde{O}}}

\def \spin {\boldsymbol{\sigma}}
\def \bg {\mathbf{g}}
\def \bu {\mathbf{u}}

\newtheorem{theorem}{Theorem}[section]
\newtheorem{proposition}[theorem]{Proposition}
\newtheorem{corollary}[theorem]{Corollary}
\newtheorem{lemma}[theorem]{Lemma}

\newtheorem{definition}[theorem]{Definition}

\theoremstyle{remark}
\newtheorem{remark}[theorem]{Remark}

\def \Glc {\Gamma_{\mathrm{lc}}}

\DeclareMathOperator{\Ar}{Airy}
\DeclareMathOperator{\Arg}{Arg}

\def \ft {\mathfrak{t}}

\def \bN {\mathbb{N}}

\def \bR {\mathbb{R}}
\def \bC {\mathbb{C}}

\def \bE {\mathbb{E}}

\def \bP {\mathbb{P}}

\def \tta {\mathtt{a}}
\def \ttb {\mathtt{b}}
\def \ttc {\mathtt{c}}

\def \cA {\mathcal{A}}
\def \cC {\mathcal{C}}
\def \cE {\mathcal{E}}
\def \cF {\mathcal{F}}
\def \cG {\mathcal{G}}

\def \cL {\mathcal{L}}
\def \cN {\mathcal{N}}
\def \cQ {\mathcal{Q}}
\def \cR {\mathcal{R}}
\def \cS {\mathcal{S}}
\def \cX {\mathcal{X}}
\def \cZ {\mathcal{Z}}

\usepackage{amsmath,amssymb} 
\usetikzlibrary{calc, arrows.meta,decorations.markings}
\colorlet{paper}{white}
\colorlet{ink}{black}
\definecolor{axis}{HTML}{959BA3}
\definecolor{original}{HTML}{777D85}
\colorlet{descent}{black}
\colorlet{circlearc}{black}
\colorlet{vertical}{black}
\pagecolor{paper}
\color{ink}

\begin{document}

\title{Free energy fluctuations of SSK along the non-monotonic critical-external-field curve}

\author{Elizabeth W. Collins-Woodfin\footnote{Department of Mathematics, University of Oregon,
Eugene, OR, 97403, USA \newline email: \texttt{collinsw@uoregon.edu}} 
\and 
Han Gia Le\footnote{Department of Statistics and Actuarial Science, University of Waterloo, Waterloo, ON, N2L 3G1, Canada \newline email: \texttt{han.le1@uwaterloo.ca}}}

	\date{\today}

	\maketitle

\begin{abstract}
The free energy of the Spherical Sherrington--Kirkpatrick (SSK) spin glass model exhibits transitions with respect to two parameters: inverse temperature ($\beta$) and external magnetic field strength ($h$).  When $h=0$, the free energy is Gaussian at high temperature and Tracy--Widom at low temperature.  When $h>0$, the fluctuations are Gaussian and larger in magnitude than in the $h=0$ case.  Works by Baik et al and by Landon--Sosoe studied the fluctuations when $h\sim N^{-\alpha}$ and found that a transition occurs at $h\sim N^{-1/4}$ when $\beta<1$ but at $N^{-1/6}$ when $\beta>1$.

We study the free energy fluctuations when $\b$ and $h$ are both critically scaled.  We identify a critical-external-field curve $h_c(N,\beta_N)$, which is non-monotonic.  
In the high and low temperature regimes, $h_c$ agrees with the transitional $h$ scalings from prior work.
Between the two regimes, $h_c$ can be lower, reaching a minimum of $h_c\sim N^{-1/3}(\log N)^{1/4}$ when $(\beta-1)_+\sim N^{-1/3}(\log N)^{1/2}$.  We provide explicit asymptotic formulas for the free energy fluctuations along the $h_c$ curve.  If $(\beta-1)_+N^{2/3}/\sqrt{\log N}\to0$ (high temperature and critical temperature), these fluctuations are Gaussian.  Otherwise, fluctuations are a function of Gaussian variables and Airy point process.  In the course of the analysis we prove a mesoscopic CLT for log-determinants, which follows from the work of Lambert--Paquette and may be of independent interest.
\end{abstract}

\section{Introduction}
\subsection{Background and motivation}
The Sherrington--Kirkpatrick (SK) model and its spherical analog, the SSK model, were first introduced in the 1970s by Sherrington and Kirkpatrick \cite{SherringtonKirkpatrick1975} and Kosterlitz, Thouless, and Jones \cite{kosterlitz1976spherical}, respectively.  The first paper addressing the fluctuations of the free energy was in 1987 when Aizenman, Lebowitz, and Ruelle proved that the fluctuations of the SK free energy in the high temperature regime are asymptotically Gaussian \cite{AizenmanLebowitzRuelle}. Other works established Gaussianity of SK at high temperature via other methods \cites{FrohlochZegarlinski, CometsNeveu}.  Over the past 20 years, and especially in the last 10 years, there has been substantial additional progress in mathematical understanding of the fluctuations of the free energy, for the SK model \cites{Chatterjee09,Chatterjee2014book, Banerjee2020,Chatterjee19,DeyWu23,ChenDeyPanchenko,ChenLam19,ChenHandschyLerman2018}, the SSK model 
\cites{BaikLeeSSK,BaikLeeFerromagnetic,BaikLeeWu,Baiketal21,JKOP2,landon2020fluctuations,Landon22,kivimae2019critical,beliusfrober},
and their multi-species analogs \cites{BaikLeeBipartite,CWL_BSSK,CWL_variancebound,DeyWu21,Liu21}.  See our survey paper \cite{CWL_survey} for a detailed review of the progress in this area. In the year since we wrote that survey, there has been additional progress, especially with regard to the SK fluctuations at low temperature \cites{aronow_lopatto2026,OpenAI_lowtempfluct} and at critical temperature \cites{DeyKang26_SK_critical,Schertzer26_SK_critical,DuHuang26_SK_critical,YChen26_SK_critical,DuHuang26_perceptron_critical}.

Our focus in this paper in on the SSK model with an external field and the fluctuations of its free energy at transitional scalings.  The SSK free energy exhibits phase transitions with respect to two model parameters: the inverse temperature, $\b$, and the external field strength, $h$.  For fixed parameter values (independent of $N$), the phase space splits into three regimes where the limiting distribution of the fluctuations are characterized as follows:
\begin{itemize}
\item External field regime ($h>0,\;\b>0$): Gaussian fluctuations, order $N^{-1/2}$
\item High temperature regime ($h=0,\;0<\b<1$): Gaussian fluctuations, order $N^{-1}$
\item Low temperature regime ($h=0,\;\b>1$): Tracy--Widom fluctuations, order $N^{-2/3}$
\end{itemize}
The transition between the high and low temperature regimes (with no external field) was studied by Landon \cite{Landon22} and by Johnstone, Klochkov, Onatski, Pavlyshyn \cite{JKOP2}, who showed that, in a transitional window around $\b=1$, the limiting fluctuations are the sum of independent Gaussian and Tracy-Widom components.  The transition between the $h>0$ and $h=0$ regimes was studied in a physics context by Fyodorov and le Doussal \cite{FyodorovleDoussal}.  The free energy fluctuations at the transitional field scalings were established by Baik et al \cite{Baiketal21} and by Landon and Sosoe \cite{landon2020fluctuations}.  These papers work in the setting where $h\sim N^{-\a}$ for some $\a>0$ and find that the relevant transition occurs at $\a=\frac14$ when $\b>1$ but at $\a=\frac16$ when $\b<1$.

The goal of the current paper is to examine the free energy fluctuations in the case where both $\b$ and $h$ are critically scaled, i.e. $\b\to1$ and $h\to0$ as $N\to\infty$.  We are aware of one other paper that examined a two-parameter transition in the free energy fluctuations, but in a different model.  Johnstone et al \cite{JKOP2} derived a formula for the free energy fluctuations of the SSK model with ferromagnetic interaction at the triple point (where the paramagnetic, ferromagnetic, and spin glass regimes meet).  Our study also looks at a simultaneous transition between three regimes.  Unlike in \cite{JKOP2}, however, our 2-parameter transition does not occur at a single point in the interior of the phase space.  Indeed, the transition with respect to $h$ is at an $N$-dependent scaling and that scaling is different on either side of the line $\b=1$.  Our contributions are:
\begin{itemize}
\item We define a critical external field strength curve $h_c(N,\b)$, which gives the critical external field strength scaling at every value of $\b$, including throughout the critical window around $\b=1$.  The function $h_c$ is non-monotonic in $\b$ and reaches its minimum in the $\b$-regime where $(\b-1)_+\sim N^{-1/3}\sqrt{\log N}$.
\item We derive precise formulas for the free energy fluctuations at all points along the curve $h_c$.  In particular, the fluctuations along this curve are Gaussian for $\b<1$ and for a window around $\b=1$.  For $\b>1$ outside the critical window, the fluctuations become a function of Gaussian variables and an Airy point process.
\item Finally, in the course of obtaining these results, we derive a CLT for log-characteristic polynomials of Gaussian beta ensembles, evaluated at a mesoscopic distance from the spectral edge.  This provides a missing ingredient identified by Landon and Sosoe   \cite{landon2020fluctuations}, and enables us to complete the picture of the Gaussian regime.
\end{itemize}

\subsection{Model set-up}\label{sec:modelsetup}
The SSK model has $N$ continuous spins, encoded in the configuration vector $\spin=(\s_1,...,\s_N)$, which lives in the sphere $S_{N-1}= \{x\in \bR^N: \|x\|=\sqrt{N}\}$.
We work exclusively with the 2-spin SSK model which has Hamiltonian
\beq
H(\spin)=\frac12\spin^TJ\spin+h\bg^T\spin.
\eeq
Here $J,\bg$ are random and denote the disorder matrix and external vector respectively.  The matrix $J$ is taken from the Gaussian orthogonal ensemble (GOE), scaled such that $\Var(J_{ij})=(1+\d_{ij})N^{-1}$, while $\bg$ is a standard Gaussian vector.  The free energy at inverse temperature $\b$ and field strength $h$ is defined as
\beq\label{eq:def_FreeEnergyZ}
F_N(\b,h):=\frac1N\log Z_N,\quad\text{where}\quad
Z_N:=\int_{S_{N-1}}e^{\b H(\spin)}\dd\omega_N(\spin),
\eeq
and $\omega_n$ is the normalized uniform measure on $S_{N-1}$.  The free energy $F_N$ concentrates around a deterministic value for large $N$ and we are interested in the limiting distribution of its fluctuations as $N\to\infty$.

\paragraph{Defining the transitional scaling:}
We characterize the critical external field strength $h_c$ as a threshold for sensitivity of $\Var(F_{N,h}(\b))$ to the external field.  More precisely, we define a function $h_c(N,\b)$ such that, as $N\to\infty$,
\begin{itemize}
\item If $h(N,\b)\ll h_c(N,\b)$, then $\Var(F_{N}(\b,h))/\Var(F_{N}(\b,0))\to1$;
\item If $h(N,\b)= C_1h_c(N,\b)$, then $\Var(F_{N}(\b,h))/\Var(F_{N}(\b,0))\to C_2>1$;
\item If $h(N,\b)\gg h_c(N,\b)$, then $\Var(F_{N}(\b,h))/\Var(F_{N}(\b,0))\to\infty$.
\end{itemize}
The function $h_c(N,\b)$ is not unique but is well-defined up to multiplicative constants.  It is already known \cites{Baiketal21,landon2020fluctuations} that
\begin{itemize}
\item For $\b<1$ fixed, $h_c(N,\b)\sim N^{-1/4}$;
\item For $\b>1$ fixed, $h_c(N,\b)\sim N^{-1/6}$.
\end{itemize}
The next step is to define the scaling of this function when $\b=\b_N$ is a convergent sequence and we will be particularly interested in the case when $\b-1\to0$ as $N\to\infty$ at various rates.  
We note that Landon and Sosoe examined the free energy at certain $N$-dependent scalings of $(h,\b)$, although not precisely on the $h_c$ scaling curve.  In particular, they showed that the fluctuations are Gaussian (with a precise formula provided) when $h$ satisfies
\beq\label{eq:LS_hcontour}
h\geq N^c\left(N^{-\frac14}(1-\b)_+^{\frac14}+N^{-\frac16}(\b-1)^{\frac12}_++N^{-\frac13}\right)
\eeq
for some arbitrarily small constant $c>0$.  This region of $h$ falls within the external field regime and the righthand side of \eqref{eq:LS_hcontour} roughly agrees with our function $h_c$, up to the factor $N^c$, which we replace with a poly-log factor whose precise scaling depends explicitly on $(1-\b)$.

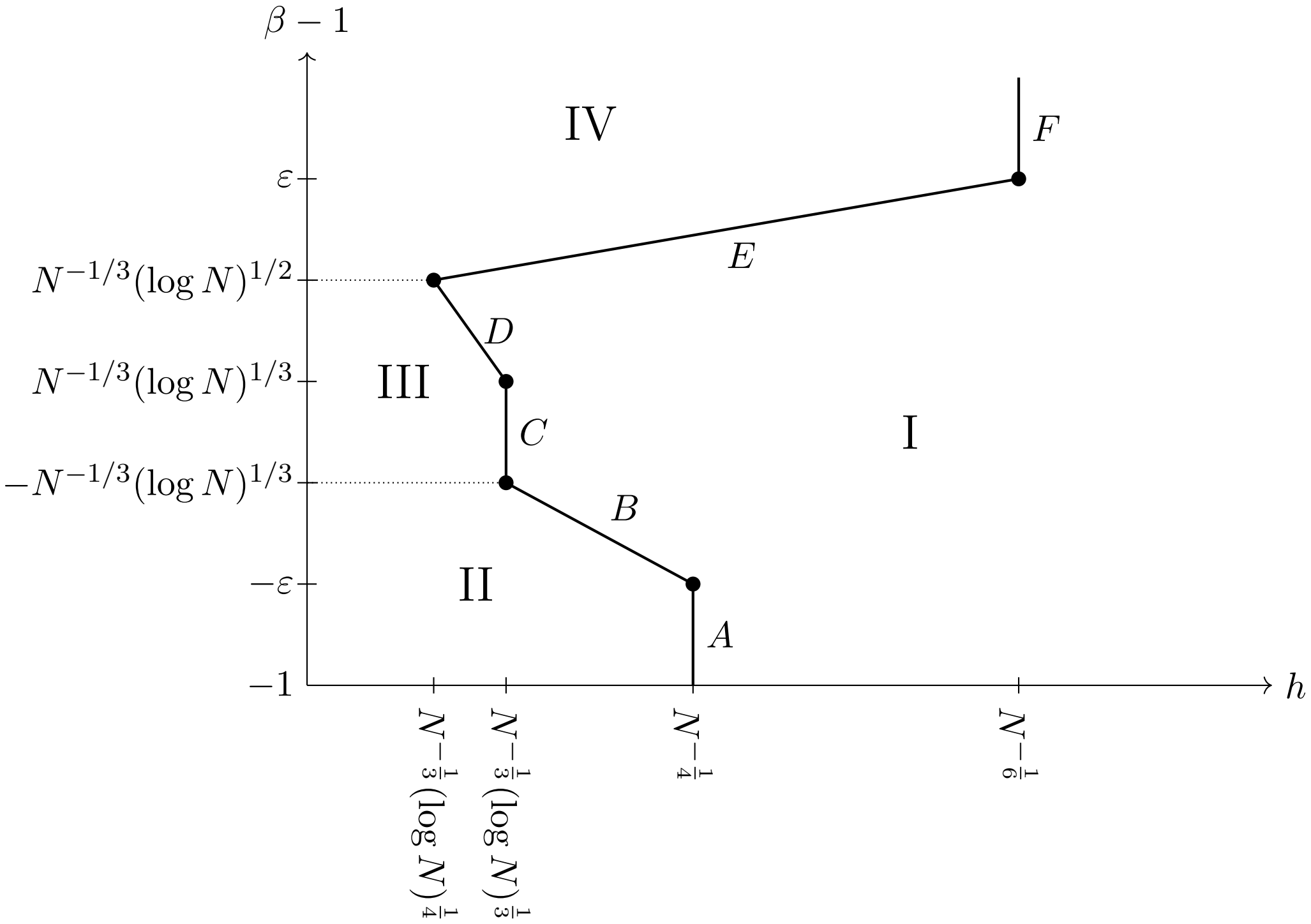
\begin{figure}[H]
    \centering
 \begin{tikzpicture}[x=1.25cm,y=1.05cm]

  \draw[->] (0,0) -- (0,6.25) node[above] {$\beta-1$};
  \draw[->] (0,0) -- (8.0,0) node[right] {$h$};

  \foreach \y in {1,2,3,4,5} {
    \draw (-0.08,\y) -- (0.08,\y);
  }
  \foreach \x in {1.05,1.65,3.2,5.9} {
    \draw (\x,-0.08) -- (\x,0.08);
  }

  \draw[densely dotted] (0,2) -- (1.65,2);
  \draw[densely dotted] (0,4) -- (1.05,4);

  \draw[thick]
   (3.20,0) -- (3.20,1) -- (1.65,2) -- (1.65,3) -- (1.05,4) -- (5.90,5) -- (5.90,6);

  \fill (3.20,1) circle (2.2pt);
  \fill (1.65,2) circle (2.2pt);
  \fill (1.65,3) circle (2.2pt);
  \fill (1.05,4) circle (2.2pt);
  \fill (5.90,5) circle (2.2pt);

  \node[right] at (3.20,0.5) {$A$};
  \node[above right] at (2.4,1.5) {$B$};
  \node[right] at (1.65,2.5) {$C$};
  \node[right] at (1.35,3.5) {$D$};
  \node[below] at (3.6,4.5) {$E$};
  \node[right] at (5.90,5.5) {$F$};

  \node at (5,2.5) {\Large I};
  \node at (2.35,5.55) {\Large IV};
  \node at (0.80,3) {\Large III};
  \node at (1.4,1) {\Large II};

  \node[left,align=right] at (0,0) {$-1$};
  \node[left,align=right] at (0,1) {$-\varepsilon$};
  \node[left,align=right] at (0,2) {$-N^{-1/3}(\log N)^{1/3}$};
  \node[left,align=right] at (0,3) {$N^{-1/3}(\log N)^{1/3}$};
  \node[left,align=right] at (0,4) {$N^{-1/3}(\log N)^{1/2}$};
  \node[left,align=right] at (0,5) {$\varepsilon$};

  \node[rotate=-90,right] at (1.05,-0.08) {$N^{-\frac13}(\log N)^{\frac14}$};
  \node[rotate=-90,right] at (1.65,-0.08) {$N^{-\frac13}(\log N)^{\frac13}$};
  \node[rotate=-90,right] at (3.20,-0.08) {$N^{-\frac14}$};
  \node[rotate=-90,right] at (5.90,-0.08) {$N^{-\frac16}$};

\end{tikzpicture}
    \caption{SSK free energy fluctuation phase diagram -- This cartoon illustrates the fluctuation regimes.  Regions I, II, and III have Gaussian fluctuations whereas region IV has Tracy-Widom fluctuations.  The piecewise curve represents the critical external field scaling $h_c$.  We study the free energy fluctuations precisely along this boundary.}\label{fig:hc_line}
\end{figure}

The scalings of the function $h_c(N,\b)$ satisfying the characterization above are given in Table \ref{tab:hc_def}, which displays the \textit{order} of $h_c$, without regard for multiplicative constants (since $h_c$ is only well-defined up to multiplicative constants).  We also provide a cartoon phase diagram with the boundary $h_c$ in Figure \ref{fig:hc_line}.  In section \ref{sec:heuristics}, we provide a heuristic derivation of the values in the table.  We then verify in the course of our proofs that, indeed, these scalings of $h_c$ satisfy the characterization above.

\begin{table}[h]
\caption{Definition of temperature regimes and critical external field scaling}
\label{tab:hc_def}
\renewcommand{\arraystretch}{1.4}\begin{tabular}{c|c|c}
Temp. regime & $\b-1$ range & $h_c$ scaling \\
\hline
high & $-1<\b-1\leq-N^{-\frac13}(\log N)^{\frac13}$ & $N^{-\frac14}(1-\b)^{\frac14}(\log\frac{1}{1-\b})^{\frac14}$ \\
critical & $-N^{-\frac13}(\log N)^{\frac13}\leq\b-1\leq N^{-\frac13}(\log N)^{\frac13}$ & $N^{-\frac13}(\log N)^{\frac13}$ \\
low-crit & $N^{-\frac13}(\log N)^{\frac13}\leq\b-1\ll N^{-\frac13}\sqrt{\log N}$ & $\frac{N^{-\frac12}(\log N)^{\frac12}}{(\b-1)^{\frac12}}$ \\
low & $c N^{-\frac13}\sqrt{\log N}\leq\b-1\leq C$ & $N^{-\frac16}\sqrt{\b-1}$ 
\end{tabular}
\end{table}

\subsection{Main results}
\subsubsection{Free energy fluctuations along the critical curve \texorpdfstring{$h_c$}{hc}}
Our main theorem concerns the free energy fluctuations along the critical external field strength curve $h_c(N,\b)$, which represents the temperature-dependent scaling at which the external field begins to impact the free energy fluctuations.  At a high level we find the following:
\begin{itemize}
\item At high temperature and in a small window around the critical temperature the fluctuations are of order $N^{-1}\sqrt{\log(\min\{N,\frac{1}{1-\b}\})}$ and are Gaussian.
\item At sufficiently low temperature (i.e. $\b-1\gg N^{-\frac13}\sqrt{\log N}$), the fluctuations have order $N^{-\frac23}(\b-1)$ and are a function of an Airy point process and chi-squared variables.
\item The Gaussian (high temp) and Airy (low temp) regimes identified in \cite{Baiketal21} and \cite{landon2020fluctuations} coincide in an interpolating regime that occurs at the scaling $(\b-1)_+\asymp N^{-1/3}\sqrt{\log N}$.  In this regime, the free energy can be expressed as the sum of a Gaussian term and a non-Gaussian term (function of Airy point process and chi-squared variables) that are asymptotically independent.
\end{itemize}
\begin{theorem}[Free energy fluctuations at low-critical, critical, and high temperature]\label{thm:main}
Let $\b=\b_N$ satisfy $(\b-1)_+\ll N^{-\frac13}\sqrt{\log N}$ and let $h\sim h_c$ as defined in Table \ref{tab:hc_def}.  Then we have the following convergence in distribution for the free energy:
\beq\label{eq:thm_Fconv_high}
\frac{F_N- c_N(2+p_N)}{v_N}\to\cN(0,1),\qquad v_N^2=\frac{1}{4N^2}\left(\log(p_N^{-1})+\frac{h^4\b^2N}{\sqrt{p_N}}\right)
\eeq
where
\beq
 p_N=\begin{cases} (1-\b)^2\b^{-1}+h^2\b&1-\b>N^{-\frac13}\log N,\\
\left(\tfrac12(1-\b)+\tfrac12\sqrt{(1-\b)^2+2h^2\b}\right)^2&1-\b<N^{-\frac13}\log N,\end{cases}
 \eeq
and 
\beq
c_N(2+p_N)=\b-\frac34-\frac12 \log \b +\frac12 h^2\b +O\left(p_N^\frac32+h^2p_N^\frac12\right)
\eeq
with more precise formulas and asymptotics for $c_N$ given in \eqref{eq:cN(gt)} and \eqref{eq:cN_asymptotics}.
\end{theorem}

\begin{theorem}[Free energy fluctuations at low temperature]\label{thm:main-low}

Let $\b=\b_N$ satisfy $C_1N^{-1/3}\sqrt{\log N} \leq \b-1 \leq C_2$ for some positive constants $C_1, C_2$ and let $h\sim h_c$ as defined in Table \ref{tab:hc_def}, namely $h= HN^{-1/6}(\b-1)^{1/2}$ for some constant $H>0$. If $\b-1=BN^{-1/3}\sqrt{\log N}$ for some constant $B>0$, then as $N\to\infty$, we have the convergence in distribution 
\[
\frac{N}{\sqrt{\log N}}\left(F_N(\b,h)-\widetilde C_N\right) \to \frac{2}{B}\left(\a_1+\zeta_\infty+H^2\cQ\right) - \frac{1}{\sqrt{6}}\cZ.
\]
If $\b-1 \gg N^{-1/3}\sqrt{\log N}$ but $\b \to \ttb$ for some $\ttb\geq 1$, then it holds that 
\[
\frac{2}{(\b-1)N^{-2/3}}\left(F_N(\b,h)-\widetilde C_N\right) \to \a_1+\zeta_\infty+H^2\cQ.
\]
In both cases, the deterministic shift is 
\beqq
\begin{split}
\widetilde C_N 
&=\b - \frac34 -\frac12\log \b+ \frac{h^2\b}{2N}\sum_{j=1}^N\frac{1}{2-\lah_j}
+\frac1{12}\frac{\log N}{N} - \frac{1}{2N}\log\left((\b-1)N^{1/3}\right),
\end{split}
\eeqq
The random variables $\a_1, \zeta_\infty$ and $\cQ$ are given by an $\Ar_1$ point process and a sequence of i.i.d.\@ chi-squared random variables in Lemma \ref{lem:joint-conv}, and they are independent of $\cZ\sim \cN(0,1)$.
\end{theorem}

\paragraph{Connecting the two theorems}
    We see agreement between the theorems at their common endpoint. Theorem \ref{thm:main-low} restricted to $\b-1\sim N^{-1/3}\sqrt{\log N}$ is related to the low-critical temperature regime of Theorem \ref{thm:main}. If we formally extend the low-critical result to include $\b-1\sim N^{-1/3}\sqrt{\log N}$ (equivalently, taking $p_N \sim N^{-2/3}$), then the deterministic shift $c_N(\gt-2)$ in Theorem \ref{thm:main} and $\tilde C_N$ in Theorem \ref{thm:main-low} match, up to order $o(N^{-1}\sqrt{\log N})$, noting that $\frac1N\sum_{j=1}^N\frac{1}{2-\lah_j}$ converges to 1. The fluctuations of very different natures, but are of the same order at the $\b-1\sim N^{-1/3}\sqrt{\log N}$ scaling.

\paragraph{Role of the external field} One observes from the formula \eqref{eq:thm_Fconv_high} that the Gaussian variance is the sum of two terms, only one of which involves the external field.  Our definition of $h_c$ tunes the external field strength such that these two additive terms have the same order of magnitude.  Thus, the $h_c$ scaling curve is exactly the region in which the presence of an external field changes the coefficient of the variance but not its magnitude.  One formally sees from this equation that $h_c$ satisfies the characterization in Section \ref{sec:modelsetup}.

\paragraph{Relationship to theorems for fixed $h,\b$.} 
In Theorem \ref{thm:main-low}, we see that, when $(\b-1)_+\sim N^{-1/3}\sqrt{\log N},$ the limiting fluctuations are the sum of two independent variables; one is Gaussian and the other involves an Airy point process.  This is the same temperature scaling at which, in the $h=0$ case, the fluctuations are an independent sum of Gaussian and Tracy--Widom variables \cite{JKOP2} (Tracy--Widom corresponds to the first point in the Airy point process).

Theorems \ref{thm:main} and \ref{thm:main-low} can also be compared to the non-critical temperature case in \cite{Baiketal21}*{Results 6.2 and 7.2}, which correspond to the free energy fluctuations at fixed $\b<1$ and $\b>1$ respectively (both with $h$ critically scaled).  Their fluctuations formulas correspond to a constant-$\b$ limit of ours and a discussion of the comparison is provided in Remarks \ref{rmk:hightemp_BLcompare} and \ref{rmk:lowtemp_BLcomparison}).  
\paragraph{Potential implications for the SK model} 
Recent work by Du and Huang \cite{DuHuang26_SK_critical} proves Gaussian fluctuations of the SK model (without an external field) at critical temperature by establishing a connection between the partition functions of the SK and SSK models.  Using this connection, they derive the SK fluctuations from the previously known SSK fluctuations.   The same authors have subsequently extended this method to other models \cite{DuHuang26_perceptron_critical} and suggest that it could be much broader.  If one could establish such a connection between the partition functions of SK and SSK with a weak external field (on the order of our $h_c$), then it would enable the transfer of our results to the SK model. We do not attempt to establish such a connection in this paper, although we suspect that it could be done (for sufficiently weak external field and within some scaling window around the critical temperature).

\subsubsection{Mesoscopic CLT}

In order to prove Gaussian convergence on the high-temperature side of the critical window, we needed the following mesoscopic CLT, which may be of interest in other contexts.  Although our SSK setting requires this CLT only for GOE matrices, we provide a more general theorem for Gaussian $\upbeta$-ensembles, a random matrix family in which GOE is the special case of $\upbeta=1$ (note that we use upright $\upbeta$ for the random matrix parameter in contrast to the italic $\beta$ denoting inverse temperature of the spin glass.)

\begin{definition}[G$\upbeta$E with spectral edge at 2] For any $\upbeta>0$, the Gaussian $\upbeta$-ensemble is defined to be the real, $N$-point process with joint probability density function
\beq
f_\upbeta(\la_1,\la_2,...,\la_N)=\frac{1}{\mathcal{Z}_{N,\upbeta}}\prod_{i<j}|\la_i-\la_j|^\upbeta\exp\left(-\frac{\upbeta N}{4}\sum_{i=1}^N\la_i^2\right).
\eeq
\end{definition}
For $\upbeta=1$, this corresponds to the joint eigenvalue density of GOE matrix.  For general $\upbeta$, this point process can be realized as the eigenvalues of a tridiagonal random matrix of the form
\beq
\begin{bmatrix}
a_1&b_1&&&\\
b_1&a_2&b_2&&\\
&b_2&a_3&\ddots&\\
&&\ddots&\ddots&b_{n-1}\\
&&&b_{n-1}&a_n
\end{bmatrix}
\eeq
where $\{a_i,b_i\}$ are independent and are distributed as $a_i\sim\cN(0,\frac2\upbeta)$ and $b_i\sim\chi^2(\upbeta i)/(\upbeta i)$ \cite{DE02}.

\begin{theorem}[Mesoscopic CLT]\label{cor:mesorescaled}
Let $\{\la_i\}_{i=1}^N$ be from a Gaussian $\upbeta$-ensemble, which is scaled to have spectral edge at 2.  Given a sequence of $z = z_N$ converging to the spectral edge as 
    \[
    z = 2+ p_N \quad \text{where} \quad N^{-2/3}(\log N)^{\frac23(1+\a)} \leq p_N \leq C,
    \]
    for some constants $\a,C>0$, we have the following convergence in distribution.
   \beq\begin{split}
    &\frac{\sum_{i=1}^N\log(z-\la_i) - Ns_0(z)-m(z)}{\sqrt{v(z)}} \to \cN\left(0,1\right),\\
    &m(z)=\left(\frac{1}{\upbeta}-\frac12\right) \log\left(\frac{2\sqrt{z^2-4}}{z+\sqrt{z^2-4}}\right),\qquad 
    v(z)=\frac2\upbeta\log\left(\frac{z+\sqrt{z^2-4}}{2\sqrt{z^2-4}}\right)\label{eq:mesorescaled_meanvar}
    \end{split}\eeq
    where $s_0(z)$ is the integral of $\log(z-x)$ with respect to the semicircle measure.
\end{theorem}

Theorem \ref{cor:mesorescaled} interpolates between with the analogous CLTs at the macroscopic scaling ($z-2> C>0$) and edge scaling ($0<z-2< N^{-\frac23}(\log N)^2$).  See Section \ref{sec:CLT_background} for precise statements of these theorems.  The macroscopic version comes from Johansson's CLT for linear statistics of eigenvalues \cite{Johansson98}, which can be used to compute the mean and variance of $\sum_{i=1}^N\log(z-\la_i) - Ns_0(z)$ at the macroscopic scaling (see e.g. \cite{Baiketal21}) and the formulas match our \eqref{eq:mesorescaled_meanvar}.

On the other hand, Johnstone et al \cite{JKOP1} work in the scaling where $N^{-\frac23}(\log\log N)^2< z-2<N^{-\frac23} (\log N)^2$.  
Our CLT overlaps with theirs when $z-2=p_N=N^{-\frac23}(\log N)^\a$ for $\frac23<\a<2$.  Working in this setting, our \eqref{eq:mesorescaled_meanvar} gives the asymptotics
\beq\begin{split}
s_0(z)&=\frac12N+p_NN^\frac13-\frac23p_N^\frac32+O(p_N^2),\\
m(z)&=-\frac13\left(\frac1\upbeta-\frac12\right)\log N+O(\log\log N),
\quad v(z)=\frac{2}{3\upbeta}\log N+O(\log\log N),
\end{split}\eeq
and these asymptotics exactly match those in the edge CLT.

\subsection{Acknowledgments and AI disclosure}
\paragraph{Acknowledgments:} The authors thank Brice Huang, Elliot Paquette, and Qiang Wu for insightful discussions about their related research.   The first author acknowledges funding support from the Office of the Vice President for Research \& Innovation at the University of Oregon, and Fonds de recherche du Qu\'ebec – Nature et technologies
 (DOI https://doi.org/10.69777/344253). The second author is partially supported by the Canada Research Chairs program CRC-2022-00142, the University of Waterloo Mathematics Faculty Research Fund, and the National Science Foundation grant DMS-2602657.

\paragraph{AI disclosure:} The main ideas and proofs in this paper were developed by the authors without AI assistance and all writing was done by the authors.  AI was only used in diagram creation, proofreading, and for some derivative computations in the proof of Lemma \ref{lem:local}.

\section{Proof outline and heuristics}
\subsection{Contour integral representation of the free energy}
All of the analysis in this paper relies upon a contour integral representation of the partition function $Z_N$ defined in \eqref{eq:def_FreeEnergyZ}.  A contour integral representation of the SSK partition function first appeared in \cite{kosterlitz1976spherical} and has subsequently been used in numerous other studies of the SSK model.  We use the formulation from \cite{Baiketal21}*{Lemma 3.1}.  

Let $\la_1\geq\cdots\geq\la_N$ denote the eigenvalues of $J$ and let $\bu_1,...,\bu_N$ be corresponding unit eigenvalues.  Finally, we denote the coordinates of the external field vector in the eigenbasis by $n_i:=\bg^T\bu_i$.  Then the partition function can be expressed as
\beq\label{eq:BL_contourrep}\begin{split}
Z_N&=C_N\int_{\g-\ii\infty}^{\g+\ii\infty}e^{\frac{N}{2}\cG(z)}\dd z,\quad\text{where}\quad C_N=\frac{\Gamma(\frac{N}{2})}{2\pi\ii(\frac{N\b}{2})^{N/2-1}},\\
&\cG(z)=\b z-\frac1N\sum_{i=1}^N\log(z-\la_i)+\frac{h^2\b}{N}\sum_{i=1}^N\frac{n_i^2}{z-\la_i}
\end{split}\eeq
for any $\g>\la_1$ (i.e. the contour of integration is a vertical line passing to the right of the spectrum of $J$).  This formula can be derived via a short computation involving the Laplace transform of the spherical integral representation of $Z_N$ (see, e.g., \cite{Baiketal21}).

\subsection{Proof outline}
The analysis of the free energy begins with the contour integral representation \eqref{eq:BL_contourrep}.  Since this formula holds for any choice of $\g>\la_1$, we choose $\g$ to be the unique critical point of $\cG(z)$ satisfying $\g>\la_1$.  Uniqueness of the critical point comes from the monotonicity of $\cG'(z)$, 
which approaches $-\infty$ as $z\downarrow\la_1$ and approaches $\b$ as $z\uparrow\infty$.  It turns out that the main contribution to this integral comes from a neighborhood of the $\g$.  The proof then consists of the following broad tasks, which are described in more detail below:
\begin{enumerate}
    \item\label{item:steepest} \textit{Steepest-descent analysis:} Derive an asymptotic formula for contour integral as a function of $\cG(\g)$ and $\cG''(\g)$.
    \item\label{item:G(gamma)} \textit{Critical point analysis:} Approximate the location of $\g$ and use random matrix theory to derive asymptotics for $\cG(\g)$ and $\cG''(\g)$. 
    \item\label{item:fluct} \textit{Limiting fluctuations:} After combining tasks \ref{item:steepest} and \ref{item:G(gamma)} to obtain an asymptotic formula for the free energy, use random matrix theory and various central limit theorems to express the limiting fluctuations as a function of Gaussian random variables and an Airy point process.
\end{enumerate}

\paragraph{Steepest descent overview}
The free energy is $\frac1N\log(Z_N)$ where, using the contour integral representation \eqref{eq:BL_contourrep},  the partition function $Z_N$ can be factored as
\beq
Z_N=C_N\int_{\g-\ii\infty}^{\g+\ii\infty}e^{\frac{N}{2}\cG(z)}\dd z
=C_Ne^{\frac N2 \cG(\g)}\int_{\g-\ii\infty}^{\g+\ii\infty}e^{\frac{N}{2}(\cG(z)-\cG(\g))}\dd z.
\eeq
In Section \ref{sec:steepestdescent}, we use the method of steepest descent to show that the integral factor satisfies
\begin{equation}
    \int_{\g-\ii\infty}^{\g+\ii\infty}e^{\frac{N}{2}(\cG(z)-\cG(\g))}\dd z=\ii\sqrt{\frac{4\pi}{N\cG''(\g)}}(1+O(\text{higher derivative terms})).
\end{equation}
It remains in the subsequent sections to compute $\cG(\g)$ and $\cG''(\g)$ while showing that the remaining terms are suitably small, on some event with probability close to 1.

\paragraph{Critical point overview}
The bulk of the technical work in this paper is devoted to approximating the critical point $\g$ and the asymptotics of $\cG$ and its derivatives in a neighborhood of $\g$.  Both the function $\cG$ and its critical point $\g$ are random, depending on the eigenvalues of $J$ and the projections of the eigenvectors onto the external field vector.  The methods used to approximate the critical point are significantly different in the low temperature regime as compared to the other regimes, so we split the analysis into two sections.

In Section \ref{sec:hightemp}, we present the approximation of $\g$ and the asymptotics of $\cG$ and its derivatives for the low-critical, critical, and high temperature regimes.  In these settings, it suffices to provide a deterministic approximation, $\gt$, for the true critical point, $\g$.  This approximation involves the Stieltjes transform of the semicircle measure, and we use random matrix theory to prove that $\gt$ is close to $\g$.  We then separate the function $\cG$ as $\cG_0+\cG_1$ where $\cG_0(\gt)$ gives the deterministic mean of $\cG(\gt)$ and $\cG_1(\gt)$ gives the fluctuations.

In Section \ref{sec:lowtemp} we present the approximation of $\g$ and the asymptotics of $\cG$ and its derivatives for the low temperature regime. 

Unlike in Section \ref{sec:hightemp}, we do not have a deterministic approximation of $\g$, because the typical distance $\g-\la_1$ is on the same order as the fluctuations of $\la_1$.  Instead we approximate $\g$ as an implicit function of the first $n$ eigenvalues, where $n$ is some large (but not growing with $N$) constant.  By showing that the first finitely many eigenvalues suffice to approximate $\g$, we can express the limiting distribution of $\cG(\g)$ as a function of an Airy point process.

In both Section \ref{sec:hightemp} and Section \ref{sec:lowtemp}, we also verify the derivative conditions required by Proposition \ref{prop:contour_general} for the steepest descent analysis.

\paragraph{Limiting fluctuation overview}
Finally, combining the results described above, we obtain an asymptotic expansion of the free energy in each regime.
In Section \ref{sec:hightemp_FE}, we show that, in the low-critical, critical, and high temperature regimes, the fluctuations are Gaussian.  This requires various central limit theorems that hold in different regimes, including a mesoscopic CLT for the log-determinant, which we prove in Section \ref{sec:mesoCLT}.

In Section \ref{sec:lowtemp} (Theorem \ref{thm:fe-expansion}), we address the low temperature regime and show that, when $\b-1\gg N^{-1/3}\sqrt{\log N},$ the free energy converges in distribution to an explicit function of an Airy point process and chi-squared random variables.  When $\b-1\asymp N^{-1/3}\sqrt{\log N}$, we have the sum of the function described above with a Gaussian variable and these two terms are asymptotically independent.  Proving the asymptotic independence involves an argument building on the work of Lambert--Paquette with the stochastic Airy function \cite{LambertPaquette21}. 

\subsection{Heuristics for regime thresholds and \texorpdfstring{$h_c$}{hc} formula}\label{sec:heuristics}

Before proceeding to the proofs, we provide a heuristic derivation of the regime thresholds and the critical-external-field curve as we have defined them.  This is meant to give the reader some intuition for the starting point of our analysis.  First we define some useful functions.

\paragraph{Semicircle measure and deterministic approximations} The empirical distribution of eigenvalues of a GOE matrix converges to the semicircle measure defined as
\[\rho_{\text{sc}}(\dd x)=\tfrac{1}{2\pi}\sqrt{4-x^2}\;\mathbf{1}_{[-2,2]}(x)\dd x.\]
The semicircle measure can provide deterministic approximations for functions of GOE eigenvalues (i.e. $\frac1N\sum f(\la_i)\approx \int f(x)\dd\rho_{\text{sc}}(x)$ for analytic $f$).  In particular, we will use the following functions:
\beq
s_0(z):=\int\log(z-x)\rho_{\text{sc}}(\dd x),\qquad s_k(z):=\int\frac{\rho_{\text{sc}}(\dd x)}{(z-x)^k}\quad\text{for }k=1,2,...
\eeq
For $z$ not in the real interval $[-2,2]$, these functions can be evaluated explicitly as
\beq \label{eq:s_1}
\begin{split}
	s_0(z) =& \frac14 z(z - \sqrt{z^2 - 4}) + \log(z + \sqrt{z^2 - 4}) - \log 2 - \frac 12,\\
	s_1(z) =& \frac{z - \sqrt{z^2 - 4}}{2}, \quad 
	s_2(z) = \frac{z - \sqrt{z^2 - 4}}{2\sqrt{z^2 - 4}},
	\quad s_3(z) = \frac{1}{(z^2 - 4)^{3/2}},\cdots
\end{split} \eeq

\paragraph{Heuristics for $h_c$:}  Baik et al \cite{Baiketal21} studied the free energy fluctuations for fixed non-critical $(\b,h)$ and found that, when $h>0$, the variance of the free energy is asymptotically $\frac{2h^4\b^2}{N}s_2(\g)$ where $\g$ denotes the critical point of $\cG(z)$.  Thus, understanding the location of this critical point equation is essential.  We can approximate the critical point equation as
\beq\label{eq:cp_eq_approx}
\b-s_1(\g)-h^2\b s_2(\g)\approx0,\qquad\begin{cases}s_1(z)=1-\sqrt{z-2}+O(z-2),\\ s_2(z)=\frac{1}{2\sqrt{z-2}}+O(1).\end{cases}
\eeq
This approximation is good enough to deduce the order of $\g-2$ in the case where this quantity is of order $N^{-2/3}$ or greater, which will always be the case in our setting. 
From here the heuristic procedure is as follows:
\begin{itemize}
\item Make a conjecture for what $h_c$ should be for a particular region of $\b$.
\item Plug in those values of $h_c$ and $\b$ and compute the order of $\g-2$ using \eqref{eq:cp_eq_approx}.
\item Compute the variance coming from the external field term, which should be $\frac{2h^4\b^2}{N}s_2(\g)$.
\item Match this variance with the order of the variance for the same $\b$ when $h=0$.
\end{itemize}

\paragraph{Regimes and scalings:} The values given in this table represent the order of the each quantity, without regard for multiplicative constants. 

\hspace{-0.5in}\textls[-50]{
\noindent\renewcommand{\arraystretch}{1.4}\begin{tabular}{ccccc}
Regime & $\b-1$ & $h_c$ & $\g-2$ & $\Var(F_{N,h}(\b))$\\
\hline
high & $-1<\b-1\leq-N^{-\frac13}(\log N)^{\frac13}$ & $N^{-\frac14}(1-\b)^{\frac14}(\log\frac{1}{1-\b})^{\frac14}$ & $(1-\b)^2$ & $N^{-2}\log\frac{1}{1-\b}$\\
critical & $-N^{-\frac13}(\log N)^{\frac13}\leq\b-1\leq N^{-\frac13}(\log N)^{\frac13}$ & $N^{-\frac13}(\log N)^{\frac13}$ & $N^{-\frac23}(\log N)^{\frac23}$ & $N^{-2}\log N$\\
low-crit & $N^{-\frac13}(\log N)^{\frac13}\leq\b-1\ll N^{-\frac13}\sqrt{\log N}$ & $\dfrac{N^{-\frac12}(\log N)^{\frac12}}{(\b-1)^{\frac12}}$ & $\dfrac{N^{-2}\log^2N}{(\b-1)^4}$ & $N^{-2}\log N$\\
low & $c N^{-\frac13}\sqrt{\log N}\leq\b-1\leq C$ & $N^{-\frac16}\sqrt{\b-1}$ & $N^{-\frac23}$ & $N^{-\frac43}(\b-1)^2$
\end{tabular}}

\paragraph{Low temp heuristics:}
Taking $\b-1\geq N^{-\frac13}\sqrt{\log N}$ (the edge of the critical temperature window shown by Landon \cite{Landon22} and Johnstone et al \cite{JKOP2}) and setting $h= HN^{-1/6}\sqrt{\b-1}$, we plug these into the asymptotics in \eqref{eq:cp_eq_approx}, we get
\beq
\b-1+\sqrt{\g-2}\approx\frac{H^2\b(\b-1)}{2N^{1/3}\sqrt{\g-2}}
\eeq
The assumption $\sqrt{\g-2}=\Omega(\b-1)$ leads to a contradiction, so $\b-1\gg\sqrt{\g-2}$, which gives 
\beq
\b-1\approx\frac{H^2\b(\b-1)}{2N^{1/3}\sqrt{\g-2}}\qquad \implies \qquad 
\sqrt{\g-2}\approx \tfrac12 H^2\b N^{-1/3}.
\eeq
We arrive at the order of $\g-2$ displayed in the table.  Next, we compute the variance coming from the external field term, which is 
\beq
2h^4\b^2N^{-1}s_2(\g)\approx2H^4\b^2(\b-1)^2N^{-5/3}\cdot\tfrac12(\g-2)^{-1/2}
\approx H^2\b(\b-1)^2N^{-4/3}.
\eeq
This matches the variance for the $h=0$ case in this regime, as calculated by Landon \cite{Landon22}, thus confirming our heuristics for the low temp regime.

\paragraph{Low-critical heuristics (and low side of critical window):}
Taking $0\leq\b-1\leq N^{-1/3}\sqrt{\log N}$ and $h$ to be determined, we have, from \eqref{eq:cp_eq_approx},
\beq
\b-1+\sqrt{\g-2}\approx\frac{h^2\b}{2\sqrt{\g-2}}.
\eeq
Rewriting this as a quadratic in $\sqrt{\g-2}$ and solving, we get
\beq\label{eq:gammaheuristic_lowcrit}\begin{split}
\sqrt{\g-2}&\approx-\tfrac12(\b-1)+\sqrt{\tfrac14(\b-1)^2+\tfrac12 h^2\b}\\
&\sim \max\left\{\sqrt{\frac{\b}{2}} h,\frac{h^2\b}{2(\b-1)}\right\}
\end{split}\eeq
where this gives the correct leading order coefficient when one term is on larger order than the other.  When they are comparable order, the coefficient needs adjustment. Next, we compute the variance coming from the $h$ term in the free energy and get
\beq
2h^4\b^2N^{-1}s_2(\g)\sim\frac{h^4}{N\max\{h,\frac{h^2}{\b-1}\}}\sim\frac1N\min\{h^3,h^2(\b-1)\}.
\eeq
They should be proportional to the variance in the $h=0$ case, which is $N^{-2}\log N$.  Equating these variance expressions gives us the definitions of $h_c$ in the low-crit regime and low side of the critical window.  Then, plugging those values of $h_c$ back into \eqref{eq:gammaheuristic_lowcrit} provides the asymptotics for $\g-2$.

\paragraph{High temp heuristics} Taking $0<1-\b\ll1$ and $h$ to be determined, we recall the asymptotics in  \eqref{eq:cp_eq_approx}, namely
\beq\label{eq:hightemp_cp_approx_approx}
1-\b\approx\sqrt{\g-2}-\frac{h^2\b}{2\sqrt{\g-2}}.
\eeq
Rewriting this as a quadratic in $\sqrt{\g-2}$ and solving, we get
\beq\begin{split}
\sqrt{\g-2}&\approx\frac12(1-\b)+\sqrt{\tfrac14(\b-1)^2+\tfrac12 h^2\b}\\
&\sim\max\left\{1-\b,\sqrt{\frac{\b}{2}}h\right\}.
\end{split}\eeq
Again, this gives the correct leading order coefficient when one term is on larger order than the other.  When they are comparable order, the coefficient needs adjustment.  Next, we compute the variance coming from the $h$ term in the free energy and get
\beq
2h^4\b^2N^{-1}s_2(\g)\sim\frac{h^4}{N\max\{1-\b,h\}}.
\eeq
We want this to be proportional to the variance in the $h=0$ case.  Based on our mesoscopic CLT, Theorem \ref{cor:mesorescaled}, this should be order $N^{-2}\log(\frac{1}{1-\b})$. 

For the case of $1-\b<h$ one sets $h^3N^{-1}\sim N^{-2}\log N$, which yields $h=N^{-1/3}(\log N)^{1/3}$, so this will be the order of $h_c$ when $1-\b<N^{-1/3}(\log N)^{1/3}$ (i.e. high temp side of critical window).

On the other hand, for the case of $1-\b>h$, one finds the order of $h_c$ by solving
\beq
h^4N^{-1}(1-\b)^{-1}\sim N^{-2}\log\left(\frac{1}{1-\b}\right).
\eeq
Solving this gives $h_c$ in the high-crit regime and, plugging it back into the preceding asymptotics, we obtain the corresponding values for $\g-2$ and variance.

\section{Random matrix preliminaries}

Before moving the the critical point analysis and asymptotics of $\cG$ in Sections \ref{sec:hightemp} and \ref{sec:lowtemp}, we introduce some key ideas that we will need from random matrix theory.

\subsection{Key notations and classical RMT properties}

\subsubsection{Classical locations of eigenvalues}
Recall that the semicircle measure $\rho_{\text{sc}}$ is the limiting spectral measure of a GOE matrix.
The ``classical locations'' $\{\hat\la_i\}_{i=1}^N$ of ordered GOE eigenvalues are defined based on quantiles of the semicircle measure.  In particular, they satisfy
\beq\label{eq:classical-loc}
\int_{\hat\la_i}^2\rho_{\text{sc}}(\dd x)=\frac1N\left(i-\frac12\right).
\eeq
Classical locations offer a deterministic approximation of the eigenvalues.  In Section \ref{sec:highprobevent}, we will see high-probability bounds on the distance between eigenvalues and their classical locations.

\subsubsection{CLTs for linear statistics of eigenvalues}\label{sec:CLT_background}
The central limit theorem proven by Johansson \cite{Johansson98} states that, when $f$ is analytic in a neighborhood of $[-2,2]$, the difference
 \beq
 \sum f(\la_i)- N\int f(x)\rho_{\text{sc}}(\dd x),
 \eeq
 without rescaling, converges to a Gaussian random variable with explicit mean and variance.  In the special case where the matrix is GOE and $f(x)=\log(z-x)$ for some fixed $z>2$, the CLT is as follows:
 \begin{theorem}[Macroscopic CLT, \cite{Johansson98}*{Theorem 2.4} and \cite{Baiketal21}*{Section 4.5}] Let $\{\la_i\}_{i=1}^N$ be the eigenvalues of a GOE matrix. For any fixed $z>2$, we have the following convergence in distribution.
   \beq\begin{split}
    &\frac{\sum_{i=1}^N\log(z-\la_i) - Ns_0(z)-m(z)}{\sqrt{v(z)}} \to \cN\left(0,1\right),\\
    &m(z)=\frac12 \log\left(\frac{2\sqrt{z^2-4}}{z+\sqrt{z^2-4}}\right),\qquad 
    v(z)=2\log\left(\frac{z+\sqrt{z^2-4}}{2\sqrt{z^2-4}}\right).
    \end{split}\eeq
 \end{theorem}
 The theorem above is valid only when $z>2$ is fixed.  To analyze the SSK free energy near the critical temperature, we need to understand the behavior of $\sum_{i=1}^N\log(z-\la_i)$ in the case where $z=z_N\downarrow2$.  Depending on the rate at which $z_N\downarrow2$, we will use either our mesoscopic CLT (Theorem \ref{cor:mesorescaled}) or the following edge CLT.
 
 \begin{theorem}[Edge CLT, Theorem 1 of \cite{JKOP1} and Corollary 1.6 of \cite{LambertPaquette21}]\label{thm:edgeCLT} Let $\{\la_i\}_{i=1}^N$ be the eigenvalues of a GOE matrix and $p_N$ be some real sequence satisfying $-cN^{-\frac23}< p_N\ll N^{-\frac23} (\log N)^2$ for some $c>0$.  Then we have the following convergence in distribution.
 \beq\begin{split}
 &\frac{\sum_{i=1}^N\log(2+p_N-\la_i) - \mu_N}{\sqrt{v_N}}\to\cN(0,1),\\
 &\mu_N=\frac12 N+p_N N^\frac13-\frac23 (p_N\vee0)^\frac32-\frac16\log N,\qquad v_N=\frac23 \log N.
 \end{split}\eeq
 \end{theorem}

\subsection{Random matrix probability events}\label{sec:highprobevent}

Throughout the paper, we use several properties of random matrix eigenvalues that hold with probability close to 1.  We define an event for each of these properties and show that each event, as well as their intersection, holds with probability arbitrarily close to 1, subject to an appropriate choice of certain parameters.  The event definitions and proofs are modeled after the approach that we used in \cite{CWL_BSSK} in the context of bipartite spin glasses (where the underlying matrix is real Wishart rather than GOE).
\begin{definition}[Eigenvalue events]
Let $\delta, t,T, r, R,Q>0$ where $t<T$ and $r<R$.  Let $K$ be a positive integer. We define the events $\Fone,\Ftwo,\Fthree,\Ffour,\Ffive$ as follows. 
\begin{align}
\Fone&=\bigcap_{1\leq i\leq N}\left\{|\la_i-\lah_i|\leq \frac{N^\d}{N^{2/3}\min\{i^{1/3},(N+1-i)^{1/3}\}} \right\},\\
\Ftwo&=\bigcap_{K\leq j\leq N^{2/5}}\left\{\left|N^{2/3}(\la_j-2)+\left(\frac{3\pi j}{2}\right)^{2/3}\right|\leq\frac{j^{2/3}}{10} \right\},\\
\Fthree&=\left\{N^{2/3}|2-\la_1|\in[t,T] \right\},\qquad0<t<T,\\
\Ffour&=\left\{ r<N^{2/3}(\la_1-\la_2)<R\right\},\\
\Ffive&=\bigcap_{i=1}^K\{|\la_i-\lah_i|\leq QN^{-2/3}\}
\end{align}
\end{definition}
\begin{lemma}[Eigenvalue event probability bounds]\label{lem:eventprob} Given the events as defined above,
\begin{itemize} 
\item For any fixed $\delta>0$, the event $\Fone$ holds with overwhelming probability.  
\item For any $\xi>0$ there exist positive constants $K, t, T, r, R,Q$ depending on $\xi$ but not on $N$ such that, for sufficiently large $N$,
\[
\PP[\Ftwo]\geq1-\tfrac\xi5,\qquad\PP[\Fthree]\geq1-\tfrac\xi5,\qquad\PP[\Ffour]\geq1-\tfrac\xi5,\qquad\PP[\Ffive]\geq1-\tfrac\xi5.
\]
\end{itemize}
\end{lemma}
\begin{proof}
The overwhelming probability bound on $\Fone$ is a classical random matrix result known as eigenvalue rigidity (see, e.g., \cite{ErdosYauYin}).  The bound on $\Ftwo$ is proved in Lemma \ref{lem:rigidity_logversion}.  The bound on $\Fthree$ follows from Tracy-Widom convergence.  Finally, the two-sided bound $\Ffour$ follows from the convergence of the joint distribution of $N^{2/3}\la_1$ and $N^{2/3}\la_2$ to some fixed distribution under which the points coincide with probability 0.  See \cites{TracyWidom94,TracyWidom96,soshnikov1999universality} for more information about edge behavior in random matrices and the theory underlying the $\Fthree$ and $\Ffour$ bounds.

For $\Ffive$, we have $|2-\lah_i|=O(N^{-2/3})$ deterministically for $i\leq K$.  Thus, it suffices to show that there exists some $Q>0$ such that, with probability at least $1-\frac\xi5$, there will be at least $K$ eigenvalues above $2-QN^{-2/3}$.  We use a result from \cite{LS22}*{Proposition 6.5}, which states that there exist constants $C,C_1$ such that, for any fixed $Q>C_1$,
\beq
\left|\EE[|\{i:\la_i\geq2-QN^{-\frac23}\}|]-\frac{2}{3\pi}Q^\frac32\right|\leq C,\qquad
\Var(|\{i:\la_i\geq2-QN^{-\frac23}\}|)\leq C\log(Q).
\eeq
This, along with Chebyshev's inquality, implies that
\beq
\PP(|\{i:\la_i\geq2-QN^{-\frac23}\}|<K)\leq\frac{C\log(Q)}{(\frac{2}{3\pi}Q^\frac32-C-K)^2}.
\eeq
Thus, we can pick $Q$ sufficiently large to get the required bound.
\end{proof}
\begin{definition}[Eigenvector event] Let $M>0$ and let $K$ be a positive integer.  We define
\begin{align}
\Fsix&=\left(\bigcap_{i=1}^K\{n_i^2<M\}\right)\cap\left(\bigcap_{i=1}^N\{n_i^2<3\log N\}\right),
\end{align}
\end{definition}
\begin{lemma}[Eigenvector event probability bound]\label{lem:event'prob}
For any positive integer $K$, and any $\xi>0$, there exists $M>0$ such that, for $N$ sufficiently large, 
$\PP(\Fsix)\geq1-\xi.$
\end{lemma}
\begin{proof}
 Recall that $\{n_i^2\}$ are independent $\chi^2$ random variables with one degree of freedom.  Let $F$ denote the cumulative distribution function (c.d.f.) of $n_1^2$.  Set 
\beq
M=F^{-1}\left(1-\tfrac{\xi}{2K}\right).
\eeq
Then $\PP(\cap_{i=1}^K\{n_i^2<M\})\geq1-\frac{\xi}{2}$, so it remains to show that the probability of the second part of $\Fsix$ is at least $1-\frac\xi2$.  We have $F(t)=1-\frac{e^{-t/2}}{\sqrt{\pi t/2}}(1+o(1))$ and thus
\[
\PP\left(\bigcap_{i=1}^N\{n_i^2<t\}\right)\geq1-\frac{Ne^{-t/2}}{\sqrt{\pi t/2}}(1+o(1)).
\]
With $t=3\log N$, the right hand side gets arbitrarily close to 1 as $N$ grows.
\end{proof}

\begin{definition}[Big events]\label{def:event}
Given $\xi>0$, we define $\event$ to be an event
\[
\event:=\Fone\cap\Ftwo\cap\Fthree\cap\Ffour\cap\Ffive
\]
where the parameters $K,t,T,r, R,Q$ depend on $\xi$ and are chosen to satisfy the probability bounds for $\Ftwo,\Fthree,\Ffour,\Ffive$ in Lemma \ref{lem:eventprob} (the parameter $\d>0$ is arbitrary).  Thus, for any given $\xi>0$, the choice of the other parameters is not unique, but we can fix these values to satisfy Lemma \ref{lem:eventprob} and define $\event$ accordingly.  Likewise, define
\[
\event':=\Fsix
\]
where $K$ is the same as above and $M$ is chosen to satisfy the probability bounds in Lemma \ref{lem:event'prob}.
\end{definition}
An immediate corollary of Lemma \ref{lem:eventprob}, Lemma \ref{lem:event'prob}, and Definition \ref{def:event} is the following.
\begin{corollary}\label{cor:event}
For any $\xi>0$, we have
\[\PP[\event]\geq 1-\xi,\qquad
\PP[\event']\geq 1-\xi.
\]
\end{corollary}

\subsection{Lemmas on the random matrix probability event}
We now prove three results that hold on the random matrix probability event. They will be used throughout the paper.
\begin{lemma}[Adapted from \cite{LS22}]\label{lem:rigidity_logversion}
For each $j$, define
\beq
A_j=\left(\frac{3\pi j}{2}\right)^{2/3}-N^{2/3}(2-\la_j).
\eeq
For any $\la>0$, there exists $K$ such that, for any $k\geq K$ and sufficiently large $N$,
\beq\label{eq:rigidity_logversion_i}
\PP\left(\bigcap_{k\leq j\leq N^{2/5}}\left\{|A_j|\leq\la j^{2/3}\right\}\right)\geq1-k^{-1/2}.
\eeq
Furthermore, noting that the event in \eqref{eq:rigidity_logversion_i} is $\cF^{(2)}_k$, there exist constants $C_1,c>0$ such that
\beq\label{eq:rigidity_logversion_ii}
\EE\left[\mathbf{1}_{\Ftwo\cap\{N^{2/3}(\la_j-2)\leq-C_1\}}|A_j|\right]\leq\frac{c\log j}{j^{1/3}},\quad \text{for }K\leq j\leq N^{2/5}.
\eeq
\end{lemma}
\begin{proof}
This lemma comes almost directly from Section 6 of \cite{LS22}.  In particular, they show in (6.25) and (6.27) that, there exist $C,C_1,C'>0$ such that, for any $j\leq N^{2/5}$,
\beq\label{eq:Aj_uppertail_prob}
\PP\left[A_j\geq s\right]\leq C'\frac{1+\log j}{(sj^{1/3}-C)^2}\quad\text{for any }0\leq s\leq\left(\frac{3\pi j}{2}\right)^{2/3}-C_1,
\eeq
and
\beq\label{eq:Aj_lowertail_prob}
\PP[A_j\leq -s]\leq C'\frac{1+\log j+\log(1+s)}{(sj^{1/3}-C)^2}\quad\text{for any }0\leq s\leq N^{4/15}.
\eeq
Taking $s=\la j^{2/3}$ and applying the probability bounds \eqref{eq:Aj_uppertail_prob} and \eqref{eq:Aj_lowertail_prob}, we obtain \eqref{eq:rigidity_logversion_i}.  For the second part of the lemma, let $\cA_j$ denote the event $\Ftwo\cap\{N^{2/3}(\la_j-2)\leq-C_1\}$ and let $t^*=2Cj^{-1/3}$.  Then we have
\beq\begin{split}
\EE\left[\mathbf{1}_{\cA_j}|A_j|\right]&=\int_0^\infty\PP(\mathbf{1}_{\cA_j}|A_j|\geq t)\dd t\\
&\leq t^*+\int_{t^*}^\infty \PP(\mathbf{1}_{\cA_j}A_j\geq t)\dd t
+\int_{t^*}^\infty \PP(\mathbf{1}_{\cA_j}A_j\leq -t)\dd t\\
&=t^*+\int_{t^*}^{(\frac{3\pi j}{2})^{\frac23}-C_1} \PP(\mathbf{1}_{\cA_j}A_j\geq t)\dd t+0+\int_{t^*}^{N^\frac{4}{15}}
\PP(\mathbf{1}_{\cA_j}A_j\leq -t)\dd t+0\\
&\leq t^*+\int_{t^*}^\infty C'\frac{2+2\log j+\log(1+t)}{(tj^{1/3}-C)^2}\dd t
\end{split}\eeq
where the 0's in line three come from the events $\{N^{2/3}(\la_j-2)\leq-C_1\}$ and $\Ftwo$ respectively.
\end{proof}

\begin{lemma}\label{lem:s_k_errorbd_above_k} 
Let $\event$ be the event from Definition \ref{def:event}, which holds with probability $1-\xi$.  Let $z\in\CC$ with $\re(z)\geq2$.  Let $\{\lah_i\}$ denote the classical locations of GOE eigenvalues.  Then, for any $\xi>0$ and any $\ell\in\ZZ_+$,
\beq
\EE\left[\mathbf{1}_{\event}\left|\frac1N\sum_{i=K}^N\frac{1}{(z-\la_i)^\ell}-\int_{-2}^{\lah_K}\frac{\rho_{\text{sc}}(y)\dd y}{(z-y)^\ell}\right|\right]
=O\left(N^{\frac23\ell-1}\min\left\{\frac{\left|\log(N^{2/3}|z-2|)\right|}{(N^{2/3}|z-2|)^\ell},1\right\}\right).
\eeq
Here $K$ is a constant depending on  $\xi$ from the event $\event$.
\end{lemma}
Lemma \ref{lem:s_k_errorbd_above_k} is a corollary of Lemma \ref{lem:rigidity_logversion}.  Once Lemma \ref{lem:rigidity_logversion} has been proved, Lemma \ref{lem:s_k_errorbd_above_k} can be verified using exactly the same steps as in the proof of Lemma 2.8 in \cite{CWL_BSSK} (that lemma is analogous to our Lemma \ref{lem:s_k_errorbd_above_k}, but for LOE matrices rather than GOE).

\begin{lemma}\label{lem:s_k_errorbd}
Let $\event$ be the event from Definition \ref{def:event}, which holds with probability at least $1-\xi$.  Let $\re(z)>2$ with $|z-2|\gg N^{-2/3}$.  Then, for any $\xi>0$ and any $\ell\in\ZZ_+$,
\beq
\EE\left[\mathbf{1}_{\event}\left|\frac1N\sum_{i=1}^N\frac{1}{(z-\la_i)^\ell}-s_\ell(z)\right|\right]
=O\left(N^{\frac23\ell-1}\frac{\log(N^{2/3}|z-2|)}{(N^{2/3}|z-2|)^\ell}\right).
\eeq
\end{lemma}

\begin{proof}
Applying Lemma \ref{lem:s_k_errorbd_above_k}, it suffices to bound $\EE\left[\mathbf{1}_{\event}\left|\frac1N\sum_{i=1}^{K-1}\frac{1}{(z-\la_i)^\ell}-\int_{\lah_K}^2\frac{1}{(z-y)^\ell}\rho_{\text{sc}}(y)\dd y\right|\right]$.  On the event $\event$, and for any $i<K$, we have $N^{2/3}|2-\la_i|$ uniformly bounded, whereas $|z-2|\gg N^{-2/3}$ by assumption.  Thus, we have, on $\event$,
\beq
\begin{split}
&\frac1N\sum_{i=1}^{K-1}\frac{1}{|z-\la_i|^\ell}+\int_{\lah_K}^2\frac{1}{|z-y|^\ell}\rho_{\text{sc}}(y)\dd y\\
&\quad \leq \frac1N\sum_{i=1}^{K-1}\frac{1}{(\frac12|z-2|)^\ell}+\int_{\lah_K}^2\frac{1}{|z-2|^\ell}\rho_{\text{sc}}(y)\dd y\leq \frac{C_\ell K}{N|z-2|^\ell},
\end{split}
\eeq
and the lemma follows.
\end{proof}

\section{Steepest descent analysis for the contour integral}\label{sec:steepestdescent}

In this section, we derive an asymptotic expansion for the integral along the contour $\g+\ii\bR$. Due to the oscillatory nature of the integrand along this vertical contour, we apply a contour deformation to instead study the steepest-descent passing through $\g$, restricted to small disk centered at $\g$. With probability arbitrarily close to 1, the difference between the two integrals is negligible. 

As a result, we obtain an asymptotic expansion for the original contour integral in terms of $\cG''(\g)$ and $\cG^{(4)}(\g)$, as stated in Proposition \ref{prop:contour_general}. The analysis holds under an event involving the product $(\g-\la_1)\sqrt{\cG''(\g)}$, which holds with probability arbitrarily close to 1.

\begin{proposition}[Contribution of the contour integral]\label{prop:contour_general}
Consider the probability event given by $(\g-\la_1)\sqrt{\cG''(\g)}\gg N^{-1/2}$ as $N \to\infty$. On this event, there exists an absolute constant $\tta>0$ such that, for $\d_N:= \tta (\g-\la_1)\sqrt{\cG''(\g)}$, then for sufficiently large $N$,
\[
\int_{\g  -\ii\infty}^{\g  +\ii\infty}e^{\frac{N}{2}[\cG(z)-\cG(\g )]}\dd z 
= \ii\sqrt{\frac{4\pi}{N\cG''(\g )}}\left[1+O\left(\frac{\cG^{(4)}(\g)}{N\cG''(\g)^2}\right) +O\left(\left[(\g-\la_1)+(\d \sqrt{N})^{-1}\right]e^{-cN\d^2}\right) \right].
\]
\end{proposition}

The rest of the section is devoted to proving Proposition \ref{prop:contour_general}. Section \ref{sec:steepest} analyzes a restriction of the steepest-descent contour to a small neighborhood of $\g$, which we refer to as a \emph{local} region. Section \ref{sec:deformation} discusses an explicit contour deformation, from which contribution from outside of the local region is shown to be negligible. Finally, the proof of Proposition \ref{prop:contour_general} is provided in Section \ref{sec:combined-local-nonlocal}.

\subsection{The steepest-descent contour}\label{sec:steepest}
We recall that 
\[
\cG(z) = \b z - \frac1N\sum_{j=1}^N\log(z-\la_j) + \frac{h^2\b}{N}\sum_{j=1}^N\frac{n_j^2}{z-\la_j}
\]
where $\log(\cdot)$ denotes the principal logarithm, whose imaginary part is the argument $\Arg(z)$ taking value in $(-\pi,\pi]$. As a result, $\cG(z)$ is analytic on $\bC\setminus (-\infty, \la_1]$ and is real on $(\la_1,\infty)$. 

Consider $\Gamma$, the steepest descent contour passing through the critical point $\g$. That is, $\Gamma$ is the level curve $\{z: \im \cG(z)=0\}$. Note that $\g$ is a non-degenerate saddle point, since $\cG''(\g)>0$. 

From the definition of $\cG(z)$, we obtain the following properties of the steepest descent contour. A proof of the properties is provided in Section \ref{sec:deferred-contour}.

\begin{lemma}\label{lem:contour-properties}
For every fixed $N$, $h>0$, and every $\b>1$, the steepest-descent contour $\Gamma$ satisfies the following properties. 
\begin{enumerate}[label={(\roman*)}]
\item the tangent line of $\Gamma$ at $\g$ is parallel to the imaginary axis,
\item $\Gamma^+:= \Gamma\cap \{x+\ii y: y>0\}$ is a $C^1$ curve,
\item $\Gamma$ is symmetric across the $x$-axis,
\item $\Gamma$ intersects the real axis only at $\g$.
\end{enumerate}
\end{lemma}

The following asymptotic result gives the local contribution. While the proof approach is standard in asymptotic analysis, as $\cG$ is $N$-dependent, various modifications are needed to correctly identify the sub-leading terms. We revisit \cite{Miller-book} (in particular, Sections 4.5, 3.4 and 3.2) for a general procedure, while leveraging analyticity of $\cG$ in a small neighborhood around $\g$ to obtain a specific parametrization that simplifies the argument.

\begin{lemma}[Steepest-descent contour integral, local contribution]\label{lem:local}
Let $\Gamma$ be the steepest-descent contour passing through critical point $\g>\la_1$ of $\cG$. On the event where $(\g-\la_1)\sqrt{\cG''(\g)} \gg N^{-1/2}$, there exist an absolute constant $\ttc\in (0,1)$ and a constant $\tta>0$ depending only on $\ttc$ such that, for sufficiently large $N$, 
\label{lem:integral-steepest} 
\[
\int_{\Glc} e^{\frac{N}{2}\cG(z)} \dd z = \ii e^{\frac{N}{2}\cG(\g)} \sqrt{\frac{4\pi}{N\cG''(\g)}} \left[1+O\left(\frac{\cG^{(4)}(\g)}{N\cG''(\g)^2}\right) + O\left((\d \sqrt{N})^{-1}e^{-N\d^2/2}\right) \right]
\]
where $\Glc= \Gamma\cap\{|z-\g|<\ttc(\g-\la_1)\}$ and the sequence $\d = \d_N$ is given by $\d= \tta(\g-\la_1)\sqrt{\cG''(\g)}$.
\end{lemma}

Before proving Lemma \ref{lem:local}, we mention some useful observations on derivatives of $\cG$. First, the following lemma provides a deterministic bound for derivatives of $\cG(z)$, uniformly over $z$ in a small neighborhood of $\g$, in terms of those evaluated at $\g$. 

\begin{lemma}\label{lem:neighborhood}
For every absolute constant $c\in(0,1)$ and every $\ell\geq 2$, it holds a.s.\@ that 
\[
\sup_{|z-\g|\leq c|\g-\la_1|}|\cG^{(\ell)}(z)| \leq C|\cG^{(\ell)}(\g)|
\]
where the constant $C>0$ depends only on $c$ and $\ell$. Furthermore, it holds a.s.\@ that 
\beq\label{eq:der-kversus2}
|\cG^{(k)}(\g)|\leq \frac{k!}{2}\frac{\cG''(\g)}{(\g-\la_1)^{k-2}}, \qquad \forall k\geq 2.
\eeq
\end{lemma}

\begin{proof}
The result relies crucially on the fact that all the summands in $\cG^{(k)}(\g)$ have the same sign. Indeed, fix arbitrary $0<c<1$, independent of $N$. For every $z$ where $|z-\g|< c|\g-\la_1|$, it holds that $|z-\la_j|>(1-c)(\g-\la_j)$ for every $1\leq j \leq N$. It then follows from  
\beq\label{eq:k-der}
\cG^{(k)}(z) = \frac{(-1)^k(k-1)!}{N}\sum_{j=1}^N \left[(z-\la_j)^{-k} + kh^2\b n_j^2(z-\la_j)^{-(k+1)}\right]
\eeq
and the fact that all summands in $\cG^{(k)}(\g)$ have the same sign that $|\cG^{(k)}(z)|\leq (1-c)^{-(k+1)}|\cG^{(k)}(\g)|$ and we obtain the first part of the lemma. The second part follows directly from  \eqref{eq:k-der}.  
\end{proof}

\subsubsection{Proof of Lemma \ref{lem:local}}
Throughout the proof, we denote
\[
B(z_0, r):=\{z \in \bC: |z-z_0|<r\}, \qquad z_0\in \bC, r>0.
\]
Since $\cG$ is analytic on the ball $B(\g, |\g-\la_1|)$ and $\cG'(\g)=0$, it holds that 
\beq\label{eq:analytic-g}
\cG(z) - \cG(\g) = (z-\g)^2g(z)
\eeq
where $g(z)$ is analytic on the same ball, on which $g(z) = \sum_{k=2}^\infty \frac{\cG^{(k)}(\g)}{k!}(z-\g)^{k-2}$. Let
\beq\label{eq:sqrt}
H(z) = (z-\g)\sqrt{g(z)}
\eeq
be the analytic square root of $g$ that is positive at $\g$. Then $H(\g)=0$ and $H'(\g)=\sqrt{\cG''(\g)/2}>0$. The latter implies invertibility of $H$ in a small neighborhood of $\g$, by the holomorphic inverse function theorem. However, the theorem does not specify the size of this neighborhood on which the inverse is defined. Thus, we prove the following claim directly. 

\begin{lemma}[Invertibility of $H$]\label{lem:invertibility}
For sufficiently small absolute constant $c\in (0,1)$, the function $H$ given in \eqref{eq:sqrt} is invertible on $B(\g, c|\g-\la_1|)$. 
\end{lemma}
\begin{proof}
Let $c\in(0,1)$ be a constant to be determined. For $|z-\g|<c|\g-\la_1|$, 
\beq\label{eq:diff-g-2ndder}
\begin{split}
\left|g(z) - \frac{\cG''(\g)}{2}\right| 
&\leq \sum_{k\geq 3}\frac{|\cG^{(k)}(\g)|}{k!}|z-\g|^{k-2} \\
&\leq \frac{\cG''(\g)}{2}\sum_{k\geq 3}(|z-\g|/(\g-\la_1))^{k-2} \qquad \text{by } \eqref{eq:der-kversus2}\\
&= \frac{\cG''(\g)}{2}\frac{|z-\g|}{|\g-\la_1|-|z-\g|} 
\leq \frac{c}{1-c} \frac{\cG''(\g)}{2}.
\end{split}
\eeq
Taking $c\leq 1/4$, we obtain 
\beq\label{eq:bound-g-small-c}
\frac13 \cG''(\g) \leq |g(z)| \leq \frac23\cG''(\g).
\eeq
Differentiating the power series of $g$, 
\[
|g'(z)| \leq \frac{\cG''(\g)}{2(\g-\la_1)}\sum_{k\geq 3}(k-2)\left[|z-\g|/(\g-\la_1)\right]^{k-3} \leq \frac{\cG''(\g)}{2(1-c)^2(\g-\la_1)}.
\]
Since $H'(z) 
= \sqrt{g(z)} + \frac{(z-\g)g'(z)}{2\sqrt{g(z)}}$, 
further decreasing $c$ as needed, we have 
\[
\sup_{x \in B(\g,c(\g-\la_1))}\left|H'(z)-\sqrt{\cG''(\g)/2}\right|\leq \frac12 \sqrt{\cG''(\g)/2}.
\]
This implies that $H'(z)\neq 0$ for all $z\in B(\g,c(\g-\la_1))$ and we obtain the lemma. 
\end{proof}

By Lemma \ref{lem:invertibility}, $H$ has an analytic local inverse $H^{-1}$ (see also, \cite{Stein-complex}*{Chapter 8, Prop.\@ 1.1}). That is, there exists constant $0<c'<1$ such that $H^{-1}(H(z))=z$ for $\{z \in \bC: |z-\la|<c'(\g-\la_1)\}$. The inverse necessarily satisfies $H^{-1}(0) = \g$ and $(H^{-1})'(0)=(H'(\g))^{-1} = \sqrt{2/\cG''(\g)}$. 

We define a parametrization of $\Gamma$ using this inverse $H^{-1}$. 
 In particular, let 
\beq\label{eq:param}
z(t):= H^{-1}(\ii t), \qquad |t|<\d
\eeq
for small $\d>0$ to be determined. From this parameterization, 
\[
\cG(z(t)) - \cG(\g) = H^2(z(t)) =-t^2.
\]
The parameter cutoff $\d$ can be determined in terms of the spatial cutoff $c$ in the sense that $|t|<\d \iff |z-\g|<c(\g-\la_1)$ for sufficiently small $c>0$. Indeed, by definition, 
\[
|t| = |z(t)-\g|\sqrt{|g(z(t))|}.
\]
Take $\ttc = \min\{c',1/4\}$. The bounds \eqref{eq:bound-g-small-c} hold for $|g(z(t))|$, provided that $z(t) \in B(\g, \ttc(\g-\la_1))$. In addition, by direct computation, $\frac{\dd}{\dd t}|z(t)-\g|^2>0$ for $t>0$ and sufficiently small $c>0$, implying that $|z(t)-\g|$ is strictly increasing. By continuity and strict monotonicity, there is a bijection $\d \leftrightarrow c$ for sufficiently small $c$, as we desire. To obtain the order of $\d$, note that at the boundary, $|z(\d)-\g| =\ttc (\g-\la_1)$, so
\[
\sqrt{\frac{\cG''(\g)}{3}}|z(\d)-\g| \leq \d \leq \sqrt{\frac{2\cG''(\g)}{3}}|z(\d)-\g|
\]
suggests there is a unique $\tta \in (\ttc/\sqrt3, \ttc\sqrt{2/3})$ where
\beq\label{eq:param-cutoff}
\d=\tta(\g-\la_1)\sqrt{\cG''(\g)}.
\eeq
Now take $\Glc= \Gamma \cap B(\g, \ttc(\g-\la_1))$. We obtain, as $N\to\infty$, 
\begin{align*}
\int_{\Glc}e^{\frac{N}{2}\cG(z)} \dd z 
&= \int_{-\d}^\d e^{-\frac{N}{2}t^2}z'(t)\dd t\\
&= \int_{-\d}^\d e^{-\frac{N}{2}t^2}\left[z'(0)+z''(0)t+O\left(t^2\sup_{|s|<\d}|z'''(s)|\right)\right]\dd t\\
&= \sqrt{\frac{2\pi}{N}} z'(0)\left[1+O\left(\frac{\sup_{|s|<\d}|z'''(s)|}{Nz'(0)}\right) + O\left((\d \sqrt{N})^{-1}e^{-N\d^2/2}\right) \right].
\end{align*}
In the last equality, the middle integral with $z''(0)$ vanishes due to integrand being odd function of $t$; the big-O term with $\d$ comes from tail estimates $\int_{L}e^{-s^2}\dd s = O(L^{-1} e^{-L^2})$ for diverging $L$ and from integrating by parts the third integral. Thus, the last equality holds provided $\d\sqrt{N}\to\infty$.
This is indeed the case, by \eqref{eq:param-cutoff} and the hypothesis $(\g-\la_1)\sqrt{\cG''(\g)}\gg N^{-1/2}$ of the lemma. 

We now control the third derivative of $z(s)$. Implicit differentiation of $H(z(t))=\ii t$ gives
\[
z'=\frac{\ii}{H'},\qquad z''=\frac{H''}{(H')^3},\qquad
z'''=\ii\left(\frac{H'''}{(H')^4}-\frac{3(H'')^2}{(H')^5}\right).
\]
Meanwhile, direct differentiation of \eqref{eq:sqrt} yields
\begin{align*}
&H' = g^{1/2} + \frac{(z-\g)g'}{2g^{1/2}}, \qquad H'' = \frac{g'}{g^{1/2}} + \frac{(z-\g)g''}{2g^{1/2}} - \frac{(z-\g)(g')^2}{4g^{3/2}}, \\
&H'''= \frac{3g''}{2g^{1/2}}- \frac{3(g')^2}{4g^{3/2}}+\frac{(z-\g)g'''}{2g^{1/2}}-\frac{3(z-\g)g'g''}{4g^{3/2}}+\frac{3(z-\g)(g')^3}{8g^{5/2}}.
\end{align*}
Thus, we need to uniformly bound $g', g''$ and $(z-\g)g'''$. By \eqref{eq:analytic-g}, we have
\[
g(z) = \int_0^1 (1-s)\cG''(\g+s(z-\g))\dd s
\]
which implies, for every $k\geq $1,
\beq\label{eq:k-der-g}
g^{(k)}(z) = \int_0^1 s^k(1-s)\cG^{(k+2)}(\g+s(z-\g))\dd s.
\eeq
This gives $g'''$ in terms of $\cG^{(5)}$. As we are actually interested in $(z-g)g'''$, the identity
\[
(z-\g)g'''(z) = -\int_0^1 (3s^2-4s^3)\cG^{(4)}(\g+sw)\dd s
\]
suggests we only need to control up to $\cG^{(4)}$. We obtain, uniformly on $B(\g,\ttc|\g-\la_1|)$,  
\beq
|g(z)| \asymp \cG''(\g), \qquad |g'(z)| \lesssim |\cG'''(\g)|, \qquad |g''(z)| \lesssim |\cG^{(4)}(\g)|, \qquad  |(z-\g)g'''(z)| \lesssim |\cG^{(4)}(\g)|.
\eeq
The above relations hold up to some constant multiple depending on $\ttc$.
Applying them to the derivatives of $H$, then, uniformly on $B(\g,\ttc|\g-\la_1|)$, 
\[
|H'(z)| \asymp \sqrt{\cG''(\g)}, \qquad |H''(z)| \lesssim |\cG'''(\g)|/\sqrt{\cG''(\g)}, \qquad |H'''(z)| \lesssim  \frac{|\cG^{(4)}(\g)|}{\sqrt{\cG''(\g)}} + \frac{\cG'''(\g)^2}{\cG''(\g)^{3/2}}.
\]
We obtain  
\[
\sup_{|t|<\d}|z'''(s)| 
\lesssim \frac{\cG^{(4)}(\g)}{\cG''(\g)^{5/2}} + \frac{\cG'''(\g)^2}{\cG''(\g)^{7/2}}.
\]
The two ratios are of the same order, by \eqref{eq:der-kversus2} and Cauchy-Schwarz $\cG'''(\g) \lesssim \cG''(\g)\cG^{(4)}(\g)$. In addition, \eqref{eq:der-kversus2} and the hypothesis $(\g-\la_1)\sqrt{\cG''(\g)}\gg N^{-1/2}$ imply that the ratios are $o(1)$. Since $z'(0) = \ii \sqrt{2/\cG''(\g)}$, we arrive at
\[
\int_{\Glc}e^{\frac{N}{2}\cG(z)} \dd z 
=\ii e^{\frac{N}{2}\cG(\g)} \sqrt{\frac{4\pi}{N\cG''(\g)}} \left[1+O\left(\frac{\cG^{(4)}(\g)}{N\cG''(\g)^2}\right) + O\left((\d \sqrt{N})^{-1}e^{-N\d^2/2}\right) \right].
\]
This completes our proof of Lemma \ref{lem:local}.

\subsection{Contour deformation}\label{sec:deformation}

In this section, we introduce a specific contour deformation of $\g+\ii \bR$. The new contour overlaps with the local region of steepest-descent contour studied in the previous section. Moreover, its remaining portion outside of the local region gives lower-order contribution to the integral.

\begin{figure}[H]
\centering
\resizebox{0.5\textwidth}{!}{
\begin{tikzpicture}[
  line cap=round,line join=round,
  pathline/.style={black,line width=1.2pt},
  guide/.style={gray,dashed,line width=.55pt},
  flow/.style={postaction={decorate},decoration={markings,
    mark=at position #1 with {\arrow{Stealth[length=5pt,width=3.6pt]}}}},
  leader/.style={black!60,thin},
  every node/.style={inner sep=2pt}]

\def\Rad{5.45}
\def\lamone{1.62}
\def\gam{2.16}
\def\epsrad{.405}
\def\ang{99}
\def\topY{6.87}
\pgfmathsetmacro{\gap}{\gam-\lamone}
\coordinate (G) at (\gam,0);
\draw[gray!75,thin,-Stealth] (-2.15,0)--(3.58,0) node[right,black] {$\re z$};
\draw[gray!75,thin] (0,-\topY)--(0,\topY);
\node[below left,gray] at (0,0) {$0$};
\draw[guide,flow=.74] (\gam,-\topY)--(\gam,\topY);
\node[right,gray] at (\gam,3.92) {$\gamma+\ii\mathbb R$};
\foreach \s/\sign in {1/+,-1/-}{
  \coordinate (Q) at ($(G)+({\s*120}:\epsrad)$);
  \coordinate (T) at ($(G)+({\s*120}:\Rad)$);
  \draw[guide] (T)--++({\s*120}:1.68);
  \ifnum\s=1
    \draw[pathline,flow=.49] (Q)--(T);
    \draw[pathline,flow=.62] (T) arc[start angle=120,end angle=90,radius=\Rad cm];
    \draw[pathline,flow=.54] (\gam,\Rad)--(\gam,\topY);
  \else
    \draw[pathline,flow=.51] (T)--(Q);
    \draw[pathline,flow=.38] (\gam,-\Rad) arc[start angle=-90,end angle=-120,radius=\Rad cm];
    \draw[pathline,flow=.46] (\gam,-\topY)--(\gam,-\Rad);
  \fi
  \node[left,xshift=-17pt] at ($(Q)!.58!(T)$) {$\mathcal R_R^{\sign}$};
  \node at ({\gam-.29*\Rad},{\s*(\Rad+.23)}) {$C_R^{\sign}$};
  \node[right] at (\gam,{\s*\topY}) {$\gamma\sign\ii\infty$};
}
\def\localarc#1{%
  \draw[guide] (0,0) circle[radius=\epsrad cm];
  \foreach \s in {1,-1}{
    \coordinate (P) at ({\s*\ang}:\epsrad);
    \draw[pathline] (0,0) .. controls (0,{\s*.40*\epsrad})
      and ({-.055*\epsrad},{\s*.69*\epsrad}) .. (P)
      arc[start angle={\s*\ang},end angle={\s*120},radius=\epsrad cm];
  }
  \fill (-\gap,0) circle[radius=#1pt] node[below=2pt] {$\lambda_1$};
  \fill (0,0) circle[radius=#1pt] node[below right,inner sep=1pt] {$\gamma$};
}
\begin{scope}[shift={(G)}]
  \localarc{1.2}
\end{scope}
\begin{scope}[shift={(10,0)}]
  \node at (0,3.63) {\small Detail near $\gamma$};
  \begin{scope}[scale=4.5]
    \draw[gray!75,thin] (-.77,0)--(.70,0);
    \draw[guide] (0,-.7)--(0,.7);
    \localarc{.32}
    \draw[pathline,flow=.58] (120:\epsrad)--(120:.80);
    \draw[pathline,flow=.42] (-120:.80)--(-120:\epsrad);
    \foreach \s/\sign in {1/+,-1/-}{
      \draw[leader] ({\s*109.5}:\epsrad)--(.10,{\s*.54})
        node[right,black] {$\mathcal A_{\sign}$};
    }
    \draw[leader] (38:\epsrad)--(.43,.34) node[right,black] {$B(\gamma,\epsilon)$};
    \draw[leader] (-.017,-.18)--(.46,-.23) node[right,black] {$\Glc$};
  \end{scope}
\end{scope}
\end{tikzpicture}
}
\caption{(dashed gray) Vertical contour passing through $\g$, which is the initial contour obtained from an inverse Laplace transform argument.  (solid black) The contour $\cC(R,\epsilon)$ we consider. The segment $\Glc$ is the steepest-descent contour $\Gamma$ passing through $\g$, restricted to the disk of radius $\epsilon$. The rays $\cR^\pm_R$ emanate from $\g$ at angles $\pm 2\pi/3$.}
    \label{fig:contour-new}
\end{figure}
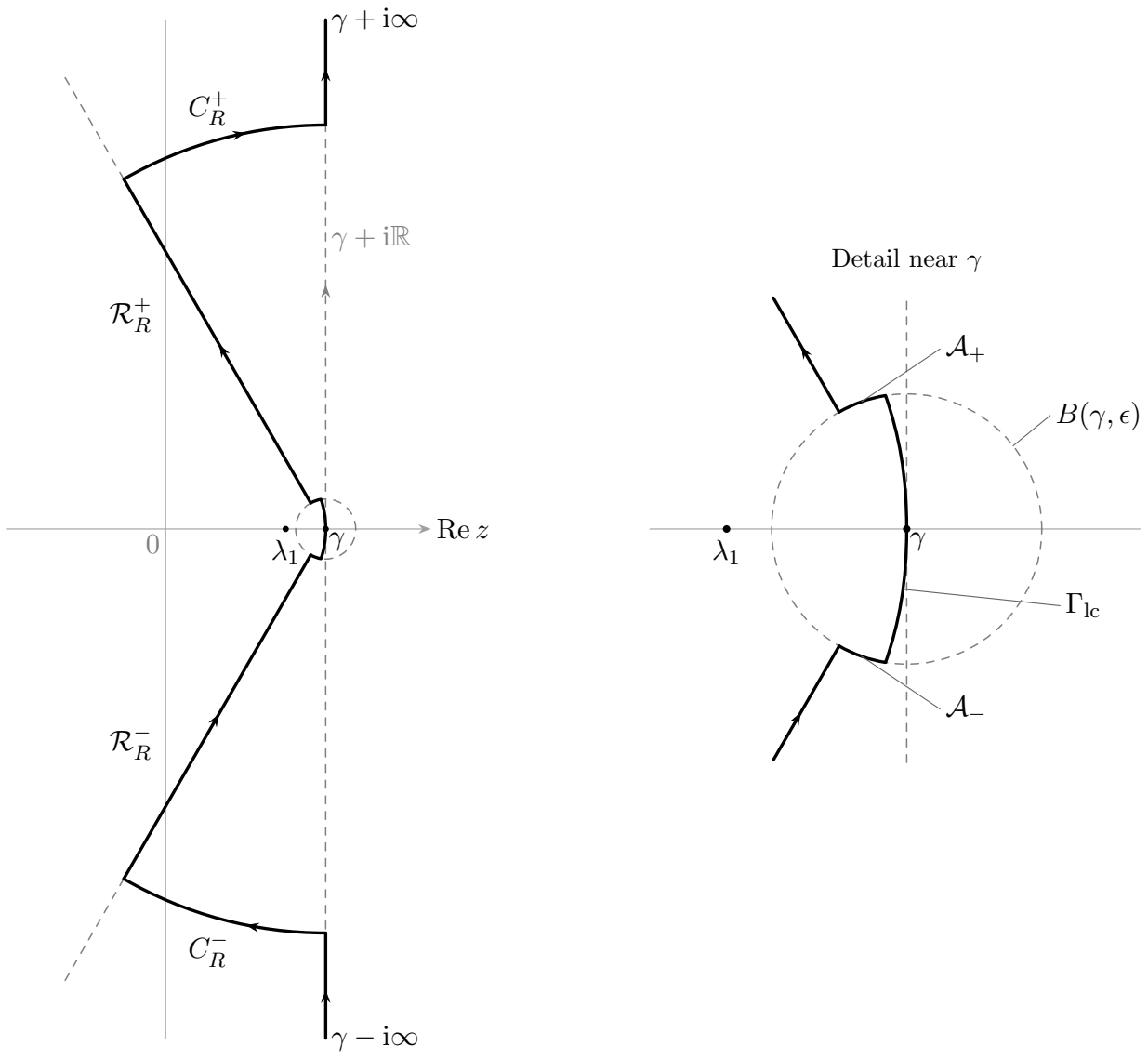

Let $\epsilon:=\ttc(\g-\la_1)$ where the absolute constant $\ttc$ is given by Lemma \ref{lem:local}. Then $\Glc = \Gamma\cap B(\g,\epsilon)$. For $R>\epsilon$, we consider the contour
\beq\label{eq:contour-C}
\cC(R,\epsilon):= \Glc \cup \cA_\pm \cup \cR^\pm_R \cup C^\pm_R \cup L^\pm_R, 
\eeq
where 
\beqq
\cR^\pm_R:= \{\g+re^{\pm2\pi\ii/3}: \epsilon \leq r\leq R \}, \qquad C^\pm_R:= \{\g+Re^{\pm\ii\theta}: \frac{\pi}{2}\leq\theta\leq\frac{2\pi}{3} \},\qquad L^\pm_R:= \{\g \pm \ii y: y>R \},
\eeqq
and $\cA_R^+$ (resp.\@ $\cA^-$) is the (shorter) part of the circular arc $\{|z|=\epsilon\}$ connecting $\Glc$ and $\cR^+_R$ (resp. connecting \@ $\Glc$ and $\cR^-_R$). A sketch of $\cC(R,\epsilon)$ is given in Figure \ref{fig:contour-new}.

\begin{remark}[The connecting arcs $\cA_R^\pm$]
In the proof of Lemma \ref{lem:contour-properties}(ii), we know that as the steepest-descent $\Gamma$ crosses $\g$ and enters $\bC^+$, it bends leftwards (in terms of parametrization, $\re z(t)$ is decreasing in $t$ for small $t>0$.) Thus, with  $\epsilon = c(\g-\la_1)$ for sufficiently small $c>0$, $\Gamma \cap B(\g,\epsilon)$ is a $C^1$ curve and the point $z(\d)$ where $\Gamma$ exits $B(\g,\epsilon)$ has $\arg(z(\d)-\g)>\pi/2$. Moreover, $\arg(z(\d)-\g)<2\pi/3$. 
This follows from $(z(\d)-\g)\sqrt{g(z(\d))}=\ii \d$ and that with our choice of $\d$ (with $\tta=\tta(\ttc)$), \eqref{eq:diff-g-2ndder} gives $|g(z(\d))-\cG''(\g)/2|\leq \frac{\ttc}{1-\ttc}(\cG''(\g)/2)$. Taking $\ttc>0$ sufficiently small gives $\arg(z(\d)-\g)$ arbitrarily close to $\pi/2$, so it is less than $2\pi/3$.  Therefore, $\cA_R^\pm$ are needed to connect $\Glc$ with the rays $\cR^\pm$.   
\end{remark}

Since the contour $\cC=\cC(R,\epsilon)$ does not cross the singularity $(-\infty, \la_1]$, by Cauchy theorem,
\beq\label{eq:cauchy-int}
\int_{\g-\ii\infty}^{\g+\ii\infty}e^{\frac{N}{2}\cG(z)}  \dd z 
=\int_\cC e^{\frac{N}{2}\cG(z)}  \dd z,
\eeq
and we obtain 
\beq\label{eq:diff-integrals}
\left(\int_{\g-\ii\infty}^{\g+\ii\infty} - \int_{\Glc}\right) e^{\frac{N}{2}\cG(z)} \dd z = \int_{\cC(R,\epsilon)\setminus\Glc} e^{\frac{N}{2}\cG(z)} \dd z
\eeq
The next lemma shows that, for sufficiently large $R$, contributions to the integral over $\cC$ from any segment other than $\Glc$ is negligible with probability arbitrarily close to 1.

\begin{lemma}\label{lem:non-local}
Assume the event $(\g-\la_1)\sqrt{\cG''(\g)}\gg N^{-1/2}$. Let $\epsilon=\ttc(\g-\la_1)$ and $\d=\tta(\g -\la_1)\sqrt{\cG''(\g)}$ where $\ttc,\tta$ are given by Lemma \ref{lem:local}. There exists constant $R = R(\ttc)>0$ such that, for sufficiently large $N$,  the contour $\cC(R,\epsilon)$ satisfies
\[
\left|\int_{\cC(R,\epsilon)\setminus\Glc} e^{\frac{N}{2}\cG(z)} \dd z\right| \leq Ce^{\frac{N}{2}\cG(\g)}\left[\frac{R}N3^{-N/4}+\epsilon e^{-cN\d^2}\right].
\]
\end{lemma}

\begin{proof}[Proof of Lemma \ref{lem:non-local}]
Fix $R>0$. We suppress the subscripts $R$ in the contour segments. The contributions from $\cA_\pm, C^\pm$ and $L^\pm$ are the simplest to control.  

For $L^\pm$, by the definition of $\cG$, 
\begin{align*}
\re\left(\cG(\g+\ii y)-\cG(\g)\right)
&\leq -\frac{1}{2N}\sum_{j=1}^N\log(1+\frac{y^2}{(\g-\la_j)^2}) \\
&\leq -\frac{1}{2}\log\left(1+y^2(\g-\la_N)^{-2}\right) \leq -\log|y|+\log(\g-\la_N).
\end{align*}
Thus, 
\beq\label{eq:segment-L-pm}
\left|\int_{L^\pm}e^{\frac{N}2(\cG(z)-\cG(\g))}\dd z \right| \leq 2(\g-\la_N)^{N/2} \int_R^\infty y^{-N/2}\dd y = \frac{4R}{N-2}\left(\frac{\g-\la_N}{R}\right)^{N/2}.
\eeq

Next, consider $C^\pm$. For $z=\g+Re^{\ii \theta} \in C^\pm$, using notation $d_j:=\g-\la_j$,
\beqq
\begin{split}
\re\left(\cG(z)-\cG(\g)\right) 
&= \b R \cos\theta - \frac{1}{2N}\sum_{j=1}^N\log\left(\frac{d_j^2+2d_jR\cos\theta+R^2}{d_j^2}\right)\\
&\qquad +\frac{h^2\b}{N}\sum_{j=1}^Nn_j^2\left(\frac{d_j+R\cos\theta}{d_j^2+2d_jR\cos\theta+R^2}-\frac1{d_j}\right).
\end{split}
\eeqq
Assume $R\geq 2(\g-\la_N)$. This and $-1/2\leq\cos\theta\leq0$ imply 
\[
d_j^2+2d_jR\cos\theta+R^2 \geq d_j^2+R(R-d_j) \geq d_j^2+R^2/2,
\]
and that the external field term is non-positive.  We obtain 
\[
\re\left(\cG(z)-\cG(\g)\right) \leq \b R \cos\theta - \frac{1}{2}\log\left(1+\frac12R^2(\g-\la_N)^{-2}\right),
\]
and thus, for $R>2(\g-\la_N)$,
\beq\label{eq:segment-C-pm}
\begin{split}
\left|\int_{C^\pm}e^{\frac{N}2(\cG(z)-\cG(\g))}\dd z\right| 
&\leq \left(1+\frac12R^2(\g-\la_N)^{-2}\right)^{-N/4} \cdot R\int_{\pi/2}^{2\pi/3}e^{\frac12NR\b\cos\theta}\dd\theta \\
&\leq \frac{\pi}{N\b}\left(1+\frac12R^2(\g-\la_N)^{-2}\right)^{-N/4}.
\end{split}
\eeq
The last inequality holds by a change of variable $u=\theta-\pi/2$ and $\sin u\geq 2u/\pi$ for $u\in [0, \pi/2]$.

For $\cA^\pm$, we have verified at the top of Section \ref{sec:deformation} that $\cA^+ \subseteq \{\g+\epsilon e^{\ii \theta}: \frac{\pi}{2}\leq \theta\leq \frac{2\pi}{3}\}$. For such range of $\theta$, $\cos(2\theta) \leq -1/2$. Also, by Lemma \ref{lem:neighborhood}, 
\[
\sup_{|z-\g|\leq \e}|\cG'''(z)|\leq C|\cG'''(\g)| \leq \tilde{C}\cG''(\g)/\epsilon.
\]
By Taylor expansion, $\left|\re\left(\cG(z)-\cG(\g)\right)- \frac{\cG''(\g)}{2}\e^2\cos(2\theta)\right| \leq C\cG''(\g)\epsilon^2$ for some absolute constant $C>0$. 
Thus, for some absolute constants $c_0,c_1,c_2>0$,  $\left|\re\left(\cG(z)-\cG(\g)\right)\right| \leq c\cG''(\g)\epsilon^2$ 
and 
\beq\label{eq:segment-A-pm}
\left|\int_{\cA^\pm}e^{\frac{N}2(\cG(z)-\cG(\g))}\dd z \right| \leq c_0\epsilon e^{-c_1N\cG''(\g)\e^2} \leq c_2\epsilon e^{-cN\d^2}.
\eeq

Lastly, we consider the rays $\cR^\pm$. A key observation, which will be verified below, is that 
\beq\label{eq:re-rays}
\re\left(\cG(\g+\tau e^{\pm2\pi\ii/3})-\cG(\g)\right) \leq -\frac{\cG''(\g)}{4}\frac{\tau^2}{1+\tau/\epsilon}, \qquad \tau>0.
\eeq
 Since $\cR^\pm = \{\g+re^{\pm2\pi\ii/3}: r \in [\epsilon,R]\}$, it follows from \eqref{eq:re-rays} that
\beqq
\left|\int_{\cR^\pm}e^{\frac{N}{2}(\cG(z)-\cG(\g))}\dd z\right| 
\leq 2\int_\epsilon^\infty \exp\left\{-\frac{N\cG''(\g)}{8}\frac{r^2}{1+r/\epsilon}\right\}\dd r.
\eeqq
By a change of variable $s=r/\epsilon$ and the fact $\frac{s^2}{1+s}\geq s/2$ for $s\geq 1$, we arrive at 
\beq\label{eq:segment-R-pm}
\left|\int_{\cR^\pm}e^{\frac{N}{2}(\cG(z)-\cG(\g))}\dd z\right| 
\leq \frac{32}{N\epsilon\cG''(\g)} e^{-\frac1{16}N\epsilon^2\cG''(\g)} \leq C\epsilon\frac{e^{-cN\d^2}}{N\d^2}.
\eeq

Combining \eqref{eq:segment-L-pm}, \eqref{eq:segment-A-pm}, \eqref{eq:segment-C-pm} and \eqref{eq:segment-R-pm}, taking $R>2(\g-\la_N)$, we arrive at 
\[
\left|\int_{\cC(R,\epsilon)\setminus\Glc} e^{\frac{N}{2}\cG(z)} \dd z\right| \leq Ce^{\frac{N}{2}\cG(\g)}\left[\frac{R}N3^{-N/4}+\epsilon e^{-cN\d^2}\right],
\]
as claimed by the lemma. The proof is complete upon verifying \eqref{eq:re-rays}. 

By conjugate symmetry of $\cG$, it suffices to consider $\cR^+$. With the notation $d_j:=\g-\la_j$, the critical point equation determining $\g$ reads
\[
\b = \frac1N\sum_{j=1}^N \left(\frac1{d_j} + \frac{h^2\b n_j^2}{d_j^2}\right).
\]
From this equation, 
\begin{align*}
\cG(z)-\cG(\g) 
&=\frac1N\sum_{j=1}^N \left[\frac{z-\g}{d_j} - \log\left(1+\frac{z-\g}{d_j}\right)\right]+ \frac1N\sum_{j=1}^N \frac{h^2\b n_j^2}{d_j} \left[\frac{z-\g}{d_j} + \frac{1}{1+(z-\g)/d_j}-1\right]\\
&= \frac1N\sum_{j=1}^N \left[ f\left(\frac{z-\g}{d_j}\right) +\frac{h^2\b n_j^2}{d_j} g\left(\frac{z-\g}{d_j}\right)\right],
\end{align*}
where the second equality holds upon defining, for $w\in \bC_+$, 
\beq
f(w):= w-\log(1+w), \qquad g(w):= w^2/(1+w).
\eeq
Now we can study the real parts of $f$ and $g$ along $\cR^+$, uniformly in $j$. If $w=re^{2\pi\ii/3}$ for $r>0$, then 
\begin{align*}
\frac{\dd}{\dd r}\re f(w) 
= \frac{\dd}{\dd r}\left(-\frac{r}{2}-\frac12\log(1-r+r^2)\right) 
= -\frac{r(1+r)}{2(1-r+r^2)} \leq -\frac{r}{2(1+r)}.
\end{align*}
We obtain
\[
\re f(w)\leq -\int_0^r \frac{s}{2(1+s)}\dd s \leq -\frac{r^2}{4(1+r)}.
\]
Similarly, $\re g(w)= \re\left(w^2/(1+w)\right) 
= -\frac{r^2(1+r)}{2(1-r+r^2)} \leq -\frac{r^2}{2(1+r)}.$
Together, we obtain 
\beq\label{eq:real-fg}
\re f(re^{2\pi\ii/3})\leq -\frac{r^2}{4(1+r)}, \qquad \re g(re^{2\pi\ii/3})\leq -\frac{r^2}{2(1+r)}
\eeq
For $z \in \cR^+$ and $1\leq j \leq N$, $w_j:= \frac{z-\g}{d_j} = \frac{\tau}{d_j} e^{2\pi\ii/3}$ where $\epsilon \leq \tau \leq R$. By \eqref{eq:real-fg} and $d_j >\epsilon$, 
\[
\re \left(\cG(z)-\cG(\g)\right) \leq -\frac{\tau^2}{4N}\sum_{j=1}^N \frac{1}{1+\tau/d_j}\left(\frac1{d_j^2} + \frac{2h^2\b n_j^2}{d_j^3}\right) \leq -\frac{\cG''(\g)}{4}\frac{\tau^2}{1+\tau/\epsilon}.
\]
The last inequality uses $\cG''(\g)=\frac{1}{N}\sum_{j=1}^N \left(\frac1{d_j^2} + \frac{2h^2\b n_j^2}{d_j^3}\right)$. We obtain \eqref{eq:re-rays}.
\end{proof}

\subsection{Proof of Proposition \ref{prop:contour_general}}\label{sec:combined-local-nonlocal}
The proposition assumes the event $(\g-\la_1)\sqrt{\cG''(\g)} \gg N^{-1/2}$. On this event, the contour $\Glc$ of Lemma \ref{lem:local} is defined, and the associated $\d$ satisfies $N\sqrt{\d}\gg 1$.  By \eqref{eq:cauchy-int} and \eqref{eq:diff-integrals}, 
\[
\int_{\g-\ii\infty}^{\g  +\ii\infty}e^{\frac{N}{2}[\cG(z)-\cG(\g )]}\dd z 
= \int_{\Glc}e^{\frac{N}{2}[\cG(z)-\cG(\g )]}\dd z + \int_{\cC(R,\epsilon)\setminus\Glc}e^{\frac{N}{2}[\cG(z)-\cG(\g )]}\dd z. 
\]
Lemma \ref{lem:local} gives
\[
\int_{\Glc}e^{\frac{N}{2}[\cG(z)-\cG(\g )]}\dd z  
= \ii \sqrt{\frac{4\pi}{N\cG''(\g)}} \left[1+O\left(\frac{\cG^{(4)}(\g)}{N\cG''(\g)^2}\right) + O\left((\d \sqrt{N})^{-1}e^{-N\d^2/2}\right) \right],
\]
for sufficiently large $N$. At the same time, on the same event, Lemma \ref{lem:non-local} implies
\[
\left|\int_{\cC(R,\epsilon)\setminus\Glc} e^{\frac{N}{2}[\cG(z)-\cG(\g )]}\dd z\right| \leq C\left[\frac{R}N3^{-N/4}+\epsilon e^{-cN\d^2}\right],
\]
which holds for sufficiently large constant $R>2(\g-\la_N)$ and for sufficiently large $N$. In particular, taking $R_N=N$ and recalling $\epsilon=\ttc(\g-\la_1)$, then 
\[
\int_{\g-\ii\infty}^{\g  +\ii\infty}e^{\frac{N}{2}[\cG(z)-\cG(\g )]}\dd z = \ii \sqrt{\frac{4\pi}{N\cG''(\g)}} \left[1+O\left(\frac{\cG^{(4)}(\g)}{N\cG''(\g)^2}\right) + O\left(\left[\epsilon+(\d \sqrt{N})^{-1}\right]e^{-cN\d^2}\right)\right]
\]
and we obtain the proposition.

\section{High temperature and critical regimes}\label{sec:hightemp}

For the following analysis, we work in the setting where $\b$ satisfies
\beq\label{eq:def_high+crit_regime}
-N^{-\frac13}(\log N)^{\frac12-\e}<1-\b\ll 1
\eeq
for any $\e\in(0,\frac12)$.
This scaling window around the critical temperature encompasses several different regimes.  On the high temperature side, we include any scaling where $\b\uparrow1$ (even at logarithmically slow scaling).  On the low temperature side, it is a smaller window.  We will ultimately be interested in evaluating the free energy at external field strength $h_c(N,\b)$ for any $\b$ throughout this region.  The limiting free energy fluctuations throughout this regime turn out to be purely Gaussian.
The regimes defined by \eqref{eq:def_high+crit_regime} all have a critical point $\g$ of $\cG$ that satisfies $\g-2\gg N^{-\frac23}$ when $h=h_c$, which enables us to analyze them with a unified approach.  In contrast, the low temperature regime ($1-\b<-N^{-\frac13}(\log N)^\frac12$) has $\g-2\sim N^{-2/3}$ when $h=h_c$.

We derive an asymptotic expansion for the free energy in the regimes \eqref{eq:def_high+crit_regime}.  Our method is inspired by the analysis in Section 6.1 of \cite{Baiketal21}, but we adapt their methods to the setting where $\b$ can depend on $N$, while $h$ can depend on $N,\b$.  
The main result of this section is as follows:

\begin{theorem}[Free energy asymptotic expansion for high and critical temperature]\label{thm:hightemp_FE_asymp}
With probability at least $1-\xi$ for any $\xi>0,$ the free energy in the regimes \eqref{eq:def_high+crit_regime} has the asymptotic expansion
\beqq
F_N=c_N(\gt)-\frac{1}{2N}\cL_N(\gt)+\frac{h^2\b}{2\sqrt{N}}\cS_N(\gt;1)+o\left(N^{-1}(\log\tfrac{1}{1-\b})^\frac12\right)
\eeqq
where $\gt:=2+p_N$ is a deterministic approximation of $\g$ (for $p_N$ as in Theorem \ref{thm:main}) and
\beq\begin{split}\label{eq:cN(gt)}
c_N(\gt):=&\;\frac{\b\gt}{2}-\frac12s_0(\gt)+\frac{h^2\b}{2}s_1(\gt)-\frac{1}{2N}\log\left(s_2(\gt)+2h^2\b s_3(\gt)\right)\\
&\qquad+\frac{1}{4N}\log((\gt-2)^{-\frac12})-\frac12(1+\log\b)+\frac1N\log\b.
\end{split}\eeq
and
\begin{align}
\cL_N(z)&:=\sum_{i=1}^N\log(z-\la_i)-Ns_0(z)+\frac12\log((z-2)^{-\frac12})\\
\cS_N(z;k)&:=\frac{1}{\sqrt{N}}\sum_{i=1}^N\frac{n_i^2-1}{(z-\lah_i)^k}\qquad\text{for }k\geq1.
\end{align}
\end{theorem}
\begin{remark}\label{rmk:hightemp_BLcompare}
We make the following observations about the above free energy formula.
\begin{itemize}
\item For $N^{-\frac23}\ll p_N<N^{-\frac14}$, which includes the low-crit, critical, and part of the high temperature regime, we have the asymptotic expansion
\beq\label{eq:cN_asymptotics}
c_N(\gt)=\b-\frac34-\frac{\log\b}{2}+\frac{h^2\b}{2}+\left(\frac13 p_N^\frac32-\frac{h^2\b}{2}p_N^\frac12+\frac{\log N}{12N}\right)+o(N^{-1}\sqrt{\log N}).
\eeq
For larger $p_N$, the expansion includes higher powers of $p_N$.
\item Comparing the deterministic part of our free energy expansion to that of \cite{Baiketal21} in the low temperature case, the formulas match, up to a $o(N^{-2/3})$ error, which is smaller than the fluctuations in the low temperature regime.  However, the fluctuations are qualitatively different (Gaussian in our regime, but depending on Airy point process in the low-temperature one).
\item On the other hand, if we compare the deterministic part of our free energy expansion to that of \cite{Baiketal21} in the high temperature setting, the formulas match only when we formallly plug in $\b=1$.  However, the fluctuations are Gaussian in both our regime and their high-temperature regime, and these fluctuations come from the same terms $-\frac{1}{2N}\cL_N(\gt)+\frac{h^2\b}{2N^\frac12}\cS_N(\gt;1)$.
\end{itemize}
\end{remark}

\subsection{Set-up} 

The starting point for our analysis is rearranging the function $\cG$ in the free energy as
\beq\begin{split}
\cG(z)&=\b z-\frac1N\sum_{i=1}^N\log(z-\la_i)+\frac{h^2\b}{N}\sum_{i=1}^N\frac{n_i^2}{z-\la_i}\\
&=\cG_0(z)+\cG_1(z)+E_1(z)+E_2(z)
\end{split}\eeq
where
\beq\begin{split}
\cG_0(z)&=\b z-s_0(z)+h^2\b s_1(z),\\
\cG_1(z)&=s_0(z)-\frac1N\sum_{i=1}^N\log(z-\la_i)+\frac{h^2\b}N\sum_{i=1}^N\frac{n_i^2-1}{z-\hat{\la}_i},\\
E_1(z)+E_2(z)&=h^2\b\left(\frac1N\sum_{i=1}^N\frac{1}{z-\la_i}-s_1(z)\right)
+\frac{h^2\b}N\left( \sum_{i=1}^N\frac{n_i^2-1}{z-\la_i}-\sum_{i=1}^N\frac{n_i^2-1}{z-\hat{\la}_i} \right).
\end{split}\eeq
Note that $\cG_0$ is deterministic, while $\cG_1,E_1,E_2$ are random.  The goal is to show that, when $h\sim h_c$:
\begin{itemize}
\item The dominant contribution to the integral in the free energy formula comes from a neighborhood of the critical point $\g$ of $\cG$.
\item The random critical point $\g$ is well approximated by a deterministic point $\gt$ (Lemma \ref{lem:gt_approximation}).
\item $\cG(\g)$ is well approximated by $\cG_0(\gt)+\cG_1(\gt)$  where $\cG_0(\gt)$ is the deterministic leading order term and $\cG_1(\gt)$ gives the fluctuations (Lemma \ref{lem:hightemp_G(gamma)_asymp}).
\end{itemize}

\subsection{Critical point approximation} For $z-2\gg N^{-2/3}$, the function $\cG(z)$ is well approximated by $\cG_0(z)=\b z-s_0(z)+h^2\b s_1(z)$.  Furthermore, there is a unique critical point $\g_0$ of $\cG_0$ that satisfies $\g_0>2$, i.e., it solves the equation
\beq
\b-s_1(\g_0)-h^2\b s_2(\g_0)=0.
\eeq
We will further approximate $\g_0$ by $\gt$, which can be written explicitly and will be defined differently in different regimes.  Our task in this subsection is to compute $\gt$ in each regime and bound the distances $|\gt-\g_0|$ and $|\g_0-\g|$, culminating in the proof of Lemma \ref{lem:gt_approximation}.

We will use the notation $f(n)=\Olog(g(n))$ to mean that $f(n)=O(g(n)(\log\log n)^k)$ for some $k>0$.  In particular, this implies $f(n)=O(g(n)(\log n)^\e)$ for any $\e>0$.

\begin{lemma}[Critical point approximation]\label{lem:gt_approximation}
Let $\b$ satisfy \eqref{eq:def_high+crit_regime} and $h\sim h_c$.  Then, for any fixed $\xi>0$, with probability $1-\xi$, 
\beq\label{eq:hightemp_g-gt_bound}
|\g-\gt|=\Olog 
\begin{cases}
N^{-1}(1-\b)^{-1}(\log\frac{1}{1-\b})&\text{high temp. }1-\b>N^{-\frac13}(\log N)^\frac13\\
N^{-\frac23}(\log N)^{\frac16} &\text{critical } |1-\b|\leq N^{-\frac13}(\log N)^\frac13\\
N^{-\frac23}(\log N)^{(2-5\a)/2}& \text{low-crit }\b-1\sim N^{-\frac13}(\log N)^\a\text{ for }\a\in[\frac13,\frac12).
\end{cases}
\eeq
where 
\beq\label{eq:gt_def_lemma}
 \gt=\begin{cases} 2+(1-\b)^2\b^{-1}+h^2\b&1-\b>N^{-\frac13}\log N,\\
2+\left(\tfrac12(1-\b)+\tfrac12\sqrt{(1-\b)^2+2h^2\b}\right)^2&1-\b<N^{-\frac13}\log N.\end{cases}
 \eeq
\end{lemma}
\begin{remark}
The definition of $\gt$ in \eqref{eq:gt_def_lemma}, combined with the regime definitions, give us
\beq\label{eq:gt-2_regimes}
\gt-2\asymp\begin{cases}(1-\b)^2&\text{high temp,}\\
N^{-\frac23}(\log N)^{\frac23}&\text{critical temp,}\\
\frac{N^{-2}(\log N)^2}{(\b-1)^4}&\text{low-critical temp.}
\end{cases}
\eeq
Furthermore, comparing these asymptotics to \eqref{eq:hightemp_g-gt_bound}, the lemma implies that 
\beq
|\g-\gt|\ll2-\gt\quad\text{in high, critical, and low-critical regimes.}
\eeq
Since the free energy asymptotics all depend on $2-\g$, this bound justifies the choice of $\gt$ as a reasonable deterministic approximation of $\g$.
\end{remark}
\begin{remark} The bound on $|\g-\gt|$ is non-monotonic in $\b$.  In particular, as increase $\b$ (decreasing temperature) across the regimes, our $|\g-\gt|$ bound is increasing, then constant, then decreasing.  \end{remark}

The remainder of this subsection is devoted to the proof of Lemma \ref{lem:gt_approximation}.  After showing the derivation of our definition of $\gt$, the proof consists of bounding $|\gt-\g_0|$ and $|\g_0-\g|$.  The bound on $|\gt-\g_0|$ is deterministic, while the bound on $|\g_0-\g|$ relies on Lemmas \ref{lem:G0G1_deriv} and \ref{lemma:hightemp_Ebound}, each of which holds with probability $1-\xi$ for arbitrarily small $\xi$.  By working on the intersection of the events in these two lemmas, with suitably small $\xi$ for each, we achieve the bound in Lemma \ref{lem:gt_approximation}.

\subsubsection{Derivation of formula for \texorpdfstring{$\gt$}{g-tilde}}
In addition to the previously defined low-critical and critical regimes, we now break the high temperature regime into ``high-critical'' which has $N^{-\frac13}(\log N)^{\frac13}<1-\b<N^{-\frac13}\log N$, and the true high-temperature regime, which has $1-\b>N^{-\frac13}\log N$.  These regimes require different methods for accurately approximating $\g$ and thus require different definitions of $\gt$, as displayed in Lemma \ref{lem:gt_approximation}.  We note that the choice of $N^{-\frac13}\log N$ as the cut-off between these two regimes is somewhat arbitrary.  While we use different approximation methods in the two regimes, either method would suffice for the range of $\b$ satisfying $N^{-\frac13}(\log N)^\frac12\ll 1-\b\ll N^{-\frac15}(\log N)^{\frac{1}{10}}$.

\paragraph{Low-critical, critical, and high-critical regimes}

In these regimes, $\gt$ solves the equation obtained by replacing $s_1,s_2$ with the following asymptotic approximations that hold when 
$1-\b\ll1$: 
\beq\label{eq:sk_asymptotics}
\begin{cases}s_1(z)=1-\sqrt{z-2}+O(z-2),\\ s_2(z)=\frac{1}{2\sqrt{z-2}}+O(1).\end{cases}
\eeq
We express $\gt$ in terms of the solution to the resulting quadratic, namely
\beq\label{eq:hightemp_gt_def}
\sqrt{\gt-2}=\frac12(1-\b)+\frac12\sqrt{(1-\b)^2+2h^2\b}.
\eeq

\paragraph{True high-temperature regime}

In this regime, the Taylor approximations of $s_1,s_2$ are not sufficiently accurate.  We use a two-step approximation, beginning with $\gh$, which is then refined to obtain $\gt$. We define $\gh:=\b+\b^{-1}$, which is the solution to $\b-s_1(z)=0$. Note that we use the exact formula for $s_1$ (but omit the $h$-dependent term).  

Next, we calculate the leading order term in $\g_0-\gh$ and define $\gt$ to be the sum of $\gh$ and this first-order correction term.  
More precisely, let $\g_0=\gh+\e$.  One can check that $\e$ is of order $h^2$ and we now solve for an asymptotic expansion of $\e$ with respect to $h$ (calculating the precise coefficient for the $h^2$ term only). By the definitions of $\g_0$, we have
\beq
\b-s_1(\gh+\e)-h^2\b s_2(\gh+\e)=0.
\eeq
Subtracting $\b-s_1(\gh)=0$, we get
\beq\begin{split}
s_1(\gh)-s_1(\gh+\e)&=h^2\b s_2(\gh+\e)\\
\e s_2(\gh)+O(\e^2s_3(\gh))&=h^2\b s_2(\gh)+O(\e h^2s_3(\gh)).
\end{split}\eeq
Now, recalling that $\e\sim h^2$ and $s_2(\gh)\sim (1-\b)^{-1}$ and $s_3(\gh)\sim(1-\b)^{-3},$ we get
\beq
\g_0-\gh=\e=h^2\b+O(h^4(1-\b)^{-2}),
\eeq
and thus
\beq\label{eq:hightemp_g0-gt_truehigh}
\gt:=\b+\b^{-1}+h^2\b=\g_0+O(h^4(1-\b)^{-2}).
\eeq
Rearranging the expression above, we see that $\gt-2=(1-\b)^2\b^{-1}+h^2\b$ in this regime, so the approximations for $\sqrt{\gt-2}$ in the high and high-crit regimes agree asymptotically at their common endpoint (i.e., $\sqrt{\gt-2}\simeq(1-\b)\b^{-\frac12}$ for both).

\subsubsection{Bound for \texorpdfstring{$|\g_0-\gt|$}{|g0-gt|}}
 Our next task is to bound $|\g_0-\gt|$ in each regime.  We already have this in the high temperature regime from \eqref{eq:hightemp_g0-gt_truehigh}.
Now we turn to the other regimes.  Define the functions
\begin{align}
g(x)&=\b-s_1(x^2+2)-\b h^2s_2(x^2+2)\\
\tilde{g}(x)&= 
\b-1+x-\frac{\b h^2}{2}x^{-1}\quad  \text{(for high-crit, crit, low-crit)}
\end{align}
where $\sqrt{\g_0-2}$ and $\sqrt{\gt-2}$ solve $g(x)=0$ and $\tilde{g}(x)=0$ respectively. 
To bound $|\g_0-\gt|$, we need to find a suitably small $\eta=\eta_N(\b,h)$ satisfying $\sqrt{\gt-2}-\eta<\sqrt{\g_0-2}<\sqrt{\gt-2}+\eta$.  Using the notation $\xt=\sqrt{\gt-2}$ and $x_\pm=\xt\pm\eta$, we are looking for $\eta$ such that $g(x_-)<0$ while $g(x_+)>0$. From the asymptotics of $s_1,s_2$ given in \eqref{eq:sk_asymptotics}, we have
\beq\begin{split}
g(x_\pm)&=\tilde{g}(x_\pm)+O(x_\pm^2+h^2)\\
&=\tilde{g}(\xt)\pm\eta+\frac{\b h^2}{2}(\xt^{-1}-(\xt\pm\eta)^{-1}))+O(x_\pm^2+h^2).
\end{split}\eeq
Recalling that $\tilde{g}(\xt)=0$ and imposing the requirement $\eta\ll\xt$, we get
\beq\label{eq:hightemp_gt_perturb_pm_eq}
g(x_\pm)=\pm\eta\left(1+\frac{\b h^2}{2\xt^2}(1+o(1))\right)+O(\xt^2+h^2).
\eeq
So, the desired result follows in these regimes if we can find $\eta$ satisfying $\xt^2,h^2\ll\eta\ll\xt$.  We set 
\beq
\eta=(\log\log N)\max\{\xt^2,h^2\}
\eeq
and conclude from \eqref{eq:hightemp_gt_perturb_pm_eq} that $g(x_-)<0$ and $g(x_+)>0$ and thus $|\sqrt{\gt-2}-\sqrt{\g_0-2}|<\eta$. This implies that, for the low-crit, crit, and high-crit regimes,
\beq
|\g_0-\gt|<\eta(\sqrt{\gt-2}+\sqrt{\g_0-2})=O(\eta\xt).
\eeq
Combining this with the high temperature bound, we get
\beq\label{eq:g0-gt}\begin{split}
|\g_0-\gt|&=\Olog\begin{cases}h^4(1-\b)^{-2}&\text{high temp}\\
\max\{\xt^3,h^2\xt\} &\text{high-crit, crit, low-crit}\end{cases}\\
&=\Olog\begin{cases} N^{-1}(1-\b)^{-1}(\log\frac{1}{1-\b})&\text{high}\\
(1-\b)^3 & \text{high-crit}\\
N^{-1}\log N& \text{crit}\\
N^{-2}(\log N)^2(\b-1)^{-3}&\text{low-crit}
\end{cases}
\end{split}\eeq
Comparing \eqref{eq:g0-gt} and \eqref{eq:gt-2_regimes}, we see that $|\g_0-\gt|\ll\gt-2$ in each regime.  In the next section, we will show that we also have $|\g-\g_0|\ll\gt-2$ in each regime and thus $|\g-\gt|\ll\gt-2$.

\subsubsection{Bounding \texorpdfstring{$|\g-\g_0|$}{|g-g0|}} 
For the next set of arguments, we need bounds on the derivatives of $\cG_0,\cG_1$.

\begin{lemma}[Derivatives of $\cG_0,\cG_1$]\label{lem:G0G1_deriv}
Let $z$ satisfy $N^{-\frac23}\ll\re(z-2)\ll1$ and $\im(z-2)\ll\re(z-2)$. Then, for any fixed $\xi>0$, with probability at least $1-\xi$,
\beq\label{eq:hightemp_G0^(k)_asymp}
|\cG^{(\ell)}_0(z)|\asymp|z-2|^{-\ell+\frac32}(1+h^2|z-2|^{-1}),
\eeq
\beq\label{eq:hightemp_G1^(k)_asymp}
\cG_1^{(\ell)}(z)=\Olog\left(|z-2|^{-\ell}\left(\frac{\log(N^{2/3}|z-2|)}{N}+\frac{h^2}{N^{1/2}|z-2|^{1/4}}
\right)\right).
\eeq
\end{lemma}

\begin{proof}
For $\cG_0$, we have
\begin{equation}\label{eq:hightemp_G0deriv}
\cG_0^{(\ell)}(z)= (-1)^\ell\ell!\Big(\tfrac1\ell s_\ell(z)+h^2\b s_{\ell+1}(z)\Big)
\end{equation}
where $s_\ell(z)\asymp(z-2)^{-\ell+\frac32}$ and the bound in the lemma follows.  

For $\cG_1$, we have 
\begin{align}
\cG_1(z)&=s_0(z)-\frac1N\sum_{i=1}^N\log(z-\la_i)+\frac{h^2\b}{N}\sum_{i=1}^N\frac{n_i^2-1}{z-\hat{\la}_i},\\
\cG_1^{(\ell)}(z)&=(\ell-1)!(-1)^\ell\left(-s_\ell(z)+\frac1N\sum_{i=1}^N\frac{1}{(z-\la_i)^\ell}+\frac{\ell h^2\b}{N}\sum_{i=1}^N\frac{n_i^2-1}{(z-\hat{\la}_i)^{\ell+1}}
\right)\\
&=\nonumber \Olog\left(N^{-1}\frac{\log(N^{2/3}(z-2))}{(z-2)^\ell}+\frac{h^2}{\sqrt{N}}\sqrt{s_{2(\ell+1)}(z)}
\right),
\end{align}
where the first term in the bound of $\cG_1^{(\ell)}$ comes from Lemma \ref{lem:s_k_errorbd} (we remove the expectation via Markov's inequality at the expense of replacing $O(\cdot)$ with $\Olog(\cdot)$) and the result holds with probability arbitrarily close to 1. The bound on the second term comes from Result 4.10 of \cite{Baiketal21}. Combining these with the $s_{2(\ell+1)}$ asymptotics, the lemma follows.
\end{proof}
 
Now we turn to the task of bounding the difference between $\g$ and $\g_0$.  Let $\eta'=\eta'_N(\b,h)$ be some quantity to be determined that we require to satisfy $0<\eta'\ll\gt-2$ (equivalently, it satisfies $\eta'\ll\g_0-2$, since $|\gt-\g_0|\ll\gt-2$). Define $\g_\pm=\g_0\pm\eta'$.  In order to show $|\g-\g_0|<\eta'$, it suffices to show $\cG'(\g_+)\cG'(\g_-)<0$.  Let $I_{\eta'}$ denote the interval centered at $\g_0$ with endpoints $\g_0\pm\eta'$.  Then Taylor expansion gives us
\beq
\cG'(\g_\pm)=\cG_0'(\g_0)+\cG_1'(\g_0)+E'(\g_0)\pm\eta'\Big(\cG_0''(\g_0) +\cG''_1(\g_0)+E''(\g_0)\Big)
+O\left((\eta')^{2}\max_{x\in I_{\eta'}}|\cG^{(3)}(x)|\right).
\eeq
We will show that this reduces to 
\beq\label{eq:hightemp_perturb_G'approx}
\cG'(\g_\pm)=\cG_1'(\g_0)\pm\eta'\cG_0''(\g_0) +o(\eta'\cG_0''(\g_0)),
\eeq
so it suffices to choose $\eta'\gg\cG_1'(\g_0)/\cG_0''(\g_0)$ such that $\g_\pm$ are still in the radius of convergence of $\cG$.

\paragraph{Bounding $\cG_1'(\g_0)/\cG_0''(\g_0)$} First observe that $\cG_0'(\g_0)=0$ by definition. 
We can apply Lemma \ref{lem:G0G1_deriv} at $z=\g_0$ because $|\g_0-\gt|\ll\gt-2$ and $\gt-2\gg N^{-2/3}$, so $\g_0-2\gg N^{-2/3}$. This gives us
\begin{align}
|\cG_1'(\g_0)|&=\Olog\left( N^{-\frac13}\frac{\log(N^\frac23(\g_0-2))}{N^\frac23 (\g_0-2)} +h^2N^{-\frac12}(\g_0-2)^{-\frac54}\right)\\
&\label{eq:hightemp_G1'}=\Olog\begin{cases}
N^{-1}(1-\b)^{-2}\left(\log(N^\frac23(1-\b)^2)+(\log \frac{1}{1-\b})^\frac12\right) & \text{high \& high-crit}\\
N^{-\frac13}(\log N)^{-\frac16} &\text{crit}\\
N^{-\frac13}(\log N)^{(5\a-2)/2}& \text{low-crit ($\a\in[\frac13,\frac12)$)}.
\end{cases}
\end{align}
Now, comparing this to $\cG_0''(\g_0)$, 
\beq
|\cG_0^{(\ell)}(\g_0)|\asymp(\g_0-2)^{-\ell+\frac32}(1+h^2(\g_0-2)^{-1})\asymp
\begin{cases}
(\g_0-2)^{-\ell+\frac32} &\text{high, high-crit, crit}\\
h^2(\g_0-2)^{-\ell+\frac12} &\text{low-crit}.
\end{cases}
\eeq
Thus, we get
\beq\label{eq:hightemp_G0''}
|\cG_0''(\g_0)|\asymp
\begin{cases}
(1-\b)^{-1} &\text{high \& high-crit}\\
N^{\frac13}(\log N)^{-\frac13} &\text{crit}\\
N^\frac13 (\log N)^{5\a-2} &\text{low-crit ($\a\in[\frac13,\frac12)$)},
\end{cases}
\eeq
and, by Lemma \ref{lem:G0G1_deriv}, which holds with probability at least $1-\xi$, the ratio has the bound
\beq\label{eq:hightemp_perturbation_eta_bound}
\frac{\cG_1'(\g_0)}{\cG_0''(\g_0)}=\Olog\begin{cases}
N^{-1}(1-\b)^{-1}\left(\log(N^\frac23(1-\b)^2)+(\log \frac{1}{1-\b})^\frac12\right) & \text{high \& high-crit}\\
N^{-\frac23}(\log N)^{\frac16} &\text{crit}\\
N^{-\frac23}(\log N)^{(2-5\a)/2}& \text{low-crit ($\a\in[\frac13,\frac12)$)}.
\end{cases}
\eeq
We take $\eta'$ to be $\log\log N$ times the expressions on the right hand side of the display above.

\paragraph{Bounding other terms in Taylor expansion of $\cG'(\g_\pm)$}
We verify \eqref{eq:hightemp_perturb_G'approx} by showing that
\beq\label{eq:hightemp_perturb_errorterms}
E'(\g_0)\pm\eta'\Big(\cG''_1(\g_0)+E''(\g_0)\Big)
+O\left((\eta')^{2}\max_{x\in I_{\eta'}}\left|\cG_0^{(3)}(x)+\cG_1^{(3)}(x)+E^{(3)}(x)\right|\right)
=o(\eta'\cG_0''(\g_0))
\eeq
where $\eta'$ is $\log\log N$ times the piecewise bound in \eqref{eq:hightemp_perturbation_eta_bound}.  
In order to prove this bound, we need the following lemma, whose proof is deferred to Section \ref{sec:deferred_hightemp}.

\begin{lemma}\label{lemma:hightemp_Ebound}
Suppose that $\b$ satisfies \eqref{eq:def_high+crit_regime} and $z-2>N^{-\frac23}(\log N)^\e$ for some $\e>0$ and define
\beq
\hat E(z):=\frac{h^2\log(N^{2/3}(z-2))}{N(z-2)}+\frac{h^2}{N^{2/3}\sqrt{z-2}}
\eeq
Then, with probability at least $1-\xi$ for any $\xi>0$,
\beq\label{eq:hightemp_E1E2deriv_bd}
E(z)=\Olog\left(\hat E(z)\right),\qquad E^{(\ell)}(z)=\Olog\left(\hat{E}(z)(z-2)^{-\ell}\right).
\eeq
\end{lemma}
\begin{remark}
The lemma has a condition requiring that $z-2>N^{-\frac23}(\log N)^\e$ for some $\e$.  This holds for $z=\gamma$ when $h=h_c$ and $\b-1<N^{-\frac13}(\log N)^{\frac12-\frac14\e}$.  So, Lemma \ref{lemma:hightemp_Ebound} does not apply at the boundary between the low-crit and low temp regimes, i.e., when $\b-1\sim N^{-\frac13}(\log N)^\frac12$, but it will hold arbitrarily close to that boundary.
\end{remark}

It follows from Lemma \ref{lemma:hightemp_Ebound}  that
\beq\label{eq:hightemp_Ederivbound_wrtG0}
E'(\g_0)=o(\eta'\cG_0''(\g_0))\qquad\text{and, for $\ell\geq2$,}\quad E^{(\ell)}(x)=o(\cG_0^{(\ell)}(x)).
\eeq
This allows us to remove the $E''(\g_0)$ and $E^{(3)}(x)$ terms from the equation \eqref{eq:hightemp_perturb_errorterms} that we are trying to verify.
 Furthermore, from Lemma \ref{lem:G0G1_deriv}, we see that, with probability arbitrarily close to 1,
\beq\label{eq:hightemp_G1/G0}
\cG_1^{(\ell)}(x)=\cG_0^{(\ell)}(x)\cdot \Olog\left(\frac{\log(N^\frac23(x-2))}{(N^\frac23(x-2))^\frac32}+\frac{1}{(N^\frac23(x-2))^\frac34} \right).
\eeq
In particular, $\cG_1^{(\ell)}(x)=o\left(\cG_0^{(\ell)}(x)\right)$, for each $\ell$, with probability at least $1-\xi$.  This allows us to remove the $\cG_1''(\g_0)$ and $\cG_1^{(3)}(x)$ terms from \eqref{eq:hightemp_perturb_errorterms} and reduces our task to showing that $(\eta')^{2}\max_{x\in I_{\eta'}}|\cG_0^{(3)}(x)|=o(\eta'\cG_0''(\g_0))$.  
From \eqref{eq:hightemp_G0^(k)_asymp}, we have $\frac{\cG_0^{(3)}(\g_0)}{\cG_0^{(2)}(\g_0)}\asymp(\g_0-2)^{-1}$ and from \eqref{eq:hightemp_perturbation_eta_bound}, we have $\eta'=o(\g_0-2)$.  Furthermore, for any $x\in I_{\eta'}$, we have $\cG_0^{(3)}(x)=\cG_0^{(3)}(\g_0)(1+o(1))$, using $\eta'=o(\g_0-2)$ and the asymptotic for $\cG_0^{(3)}$.  This completes the verification of \eqref{eq:hightemp_perturb_errorterms}, which, in turn, confirms that the $\eta'$ we have defined in \eqref{eq:hightemp_perturbation_eta_bound} is a bound for $|\g-\g_0|$.
Finally, combining the bound on $|\g-\g_0|$ from \eqref{eq:hightemp_perturbation_eta_bound} with the bound on $|\g_0-\gt|$ from \eqref{eq:g0-gt} completes the proof of Lemma \ref{lem:gt_approximation}.

\subsection{Computing \texorpdfstring{$\cG(\g)$}{G(gamma)}}
 We use the approximation $\g\approx\g_0\approx\gt$ and $\cG(z)\approx\cG_0(z)+\cG_1(z)$ for $z$ near $\g$ and arrive at the following Lemma.  

\begin{lemma}\label{lem:hightemp_G(gamma)_asymp}
For any fixed $\xi>0$, the following asymptotic expression for $\cG(\g)$ holds with probability at least $1-\xi$:
\beq\label{eq:hightemp_G(gamma)}\begin{split}
\cG(\g)&= \cG_0(\gt)+\cG_1(\gt)+o\left(N^{-1}(\log\tfrac{1}{1-\b})^\frac12\right)\\
&=\b\gt+h^2\b s_1(\gt)-\frac1N\sum_{i=1}^N\log(\gt-\la_i)
+\frac{h^2\b}{N}\sum_{i=1}^N\frac{n_i^2-1}{\gt-\hat{\la}_i}+o\left(N^{-1}(\log\tfrac{1}{1-\b})^\frac12\right).
\end{split}\eeq
\end{lemma}
We note that, in the asymptotic expansion for $\cG(\g)$, the first two terms on the right hand side are deterministic, while each of the two summations converges to a Gaussian random variable.  This can be shown for the first sum using either an edge CLT or a mesoscopic CLT, depending on the $\b$ regime.  For second sum, its terms are independent, so it converges to Gaussian by a Lyapunov CLT.  Furthermore, the two sums are independent, with one coming from the eigenvalues and the other from the eigenvectors. These fluctuations will ultimately give the fluctuations of the free energy.

\begin{proof}[Proof of Lemma \ref{lem:hightemp_G(gamma)_asymp}]
We need to bound the terms contributing to the little-o error in the lemma statement, which include
\beq
\cG_0(\g)-\cG_0(\gt),\quad \cG_1(\g)-\cG_1(\gt),\quad E(\g).
\eeq
We begin by noting that $\g$ is within the radius of convergence for Taylor expansions for $\cG_0$ and $\cG_1$ centered at $\gt$.  This follows from the fact that:
\begin{itemize}
\item $\frac{\cG_0^{(\ell-1)}(\gt)}{\cG_0^{(\ell)}(\gt)}\asymp\gt-2\gg|\g-\gt|$, using \eqref{eq:hightemp_G0^(k)_asymp} and \eqref{eq:hightemp_g-gt_bound}, and
\item  $\cG_1^{(\ell)}(z)=o(\cG_0^{(\ell)}(z))$ for $z-2\geq N^{-\frac23}(\log N)^\d$ for any fixed $\d>0$, using \eqref{eq:hightemp_G1/G0}.
\end{itemize}
Having verified that we work within the convergence radius, we can bound the error terms.  Let $I_N(\b)$ denote the interval centered at $\gt$ with endpoints $\gt\pm\eta''$ where $\eta''$ denotes the bound on the right hand side of \eqref{eq:hightemp_g-gt_bound}.  In particular, this interval contains both $\g$ and $\g_0$ with probability arbitrarily close to 1.  Then, by Taylor's Theorem,
\beq\begin{split}
|\cG_1(\g)-\cG_1(\gt)|&= O\left(|\g-\gt|\max_{z\in I_N(\b)}|\cG_1'(z)|\right)\\
&= \Olog\begin{cases}N^{-\frac32}(1-\b)^{-\frac32}\log N&\text{high temp}\\
N^{-1}&\text{high-crit, crit, low-crit},
\end{cases}
\end{split}\eeq
using \eqref{eq:hightemp_g-gt_bound} and \eqref{eq:hightemp_G1'}.  
Next, we bound $|\cG_0(\g)-\cG_0(\gt)|$.  Since $\cG_0'(\g_0)=0$, we have
\beq\begin{split}
|\cG_0(\g)-\cG_0(\gt)|&\leq |\cG_0(\g)-\cG_0(\g_0)|+|\cG_0(\g_0)-\cG_0(\gt)|\\
&=O\left(\max\left\{(\g-\g_0)^2,(\g_0-\gt)^2\right\}\max_{z\in I_N(\b)}|\cG_0''(z)|
\right)\\
&=\Olog\begin{cases}N^{-2}(1-\b)^{-3}(\log\frac{1}{1-\b})^2&\text{high \& high-crit}\\
N^{-1}&\text{crit \& low-crit}
\end{cases}
\end{split}\eeq
using \eqref{eq:hightemp_g-gt_bound} and \eqref{eq:hightemp_G0''}.  Finally, for $E(\g)$, using Lemma \ref{lemma:hightemp_Ebound}, we get
\beq
E(\g)=\Olog\begin{cases}N^{-1}(\log N)^\frac13&\text{high, high-crit, crit}\\
N^{-1}(\log N)^\a&\text{low-crit ($\a\in[\frac13,\frac12)$).}
\end{cases}
\eeq
\end{proof}

\subsection{Verifying conditions for the contour integral asymptotic}\label{sec:hightemp_contourCond}

There are two conditions that we need to verify in order to apply Proposition \ref{prop:contour_general}:
\begin{enumerate}
    \item \label{item:contourcond_deltaLB} $(\g-\la_1)\sqrt{\cG''(\g)}\gg N^{-1/2}$
    \item $\frac{\cG^{(4)}(\g)}{N(\cG''(\g))^2}=o(1)$
\end{enumerate}
Note that Condition \ref{item:contourcond_deltaLB} implies, for $\d=\mathtt{a}(\g-\la_1)\sqrt{\cG''(\g)}$, that $((\g-\la_1)+(\d\sqrt{N})^{-1})e^{-cN\d^2/2}=o(1)$. 

First, we recall that $\cG(\g)=\cG_0(\g)+\cG_1(\g)+E(\g)$ and using \eqref{eq:hightemp_Ederivbound_wrtG0} and \eqref{eq:hightemp_G1/G0}, we have
\beq
\cG_1^{(\ell)}(\g)+E^{(\ell)}(\g)=o(\cG_0^{(\ell)}(\g)),\quad\text{ for all }\ell\geq2.
\eeq
Thus, we have $\cG^{(\ell)}(\g)=\cG_0^{(\ell)}(\g)(1+o(1))$.  Next, we observe from \eqref{eq:hightemp_G0deriv} and the $s_\ell$ asymptotic that 
\beq
|\cG_0^{(\ell)}(\g)|\asymp(\g-2)^{-\ell+\frac32}(1+h^2(\g-2)^{-1}).
\eeq
Finally, recall that $\g-\la_1=(\g-2)(1+o(1))\gg N^{-2/3}$ throughout this regime.
Combining these facts, we have 
\beq
\frac{\cG^{(4)}(\g)}{N(\cG''(\g))^2}
\asymp\frac{1}{N(\g-2)^{3/2}(1+h^2(\g-2)^{-1})}=o(1)
\eeq
and 
\begin{equation}
    (\g-\la_1)\sqrt{\cG''(\g)}\asymp(\g-2)^\frac34 (1+h^2(\g-2)^{-1})\gg N^{-\frac12}.
\end{equation}

\subsection{Free energy computation (proof of Theorem \ref{thm:hightemp_FE_asymp})}\label{sec:hightemp_FE}
\begin{proof}[Proof of Theorem \ref{thm:hightemp_FE_asymp}] Combining Lemma \ref{lem:hightemp_G(gamma)_asymp} and Proposition \ref{prop:contour_general} with the verification from Section \ref{sec:hightemp_contourCond}, we have
\beq\begin{split}
F_N&=\frac12\cG(\g)+\frac1N\log\left(C_N\ii \sqrt{\frac{4\pi}{N\cG''(\g)}}(1+o(1))\right)\\
&=\frac12\b\gt-\frac{1}{2N}\sum_{i=1}^N\log(\gt-\la_i)+\frac{h^2\b}{2} s_1(\gt)+\frac{h^2\b}{2N}\sum_{i=1}^N\frac{n_i^2-1}{\gt-\hat{\la}_i}\\
&\qquad-\frac{1}{2}(1+\log\b)+\frac1N\log\b-\frac{1}{2N}\log \left(s_2(\gt)
+2h^2\b s_3(\gt)\right)
+o\left(N^{-1}(\log\tfrac{1}{1-\b})^\frac12\right),
\end{split}\eeq
which is exactly the asymptotic expansion given in Theorem \ref{thm:hightemp_FE_asymp}.
\end{proof}

\begin{proof}[Proof of Theorem \ref{thm:main}]
The expression $c_N$ in Theorem \ref{thm:hightemp_FE_asymp} gives the deterministic mean, while the terms involving $\cL_N$ and $\cS_N$ give the centered fluctuations.  The two fluctuation terms converge to independent Gaussians.  For $\cL_N$, we use Theorem \ref{thm:edgeCLT} (edge CLT) for the low-critical, critical, and high-critical regimes; we use Theorem \ref{cor:mesorescaled} (mesoscopic CLT) for the high-temperature regime.  For $\cS_N$, we use \cite{Baiketal21}*{Result 4.10} (Lyapunov CLT) and the asymptotic $s_2(2+p_N)\simeq\frac12p_N^{-1/2}$, and we conclude
\beq
\frac{\cL_N(\gt)}{\sqrt{\log(p_N^{-1})}}\to\cN(0,1),\qquad
\frac{\cS_N(\gt;1)}{p_N^{-1/4}}\to\cN(0,1).
\eeq
Putting everything together, this gives the convergence stated in the main theorem.
\end{proof}

\section{Low temperature analysis}\label{sec:lowtemp}

\subsection{Overview}

We consider the temperature-external field regime $(\b,h)$ given by 
\beq\label{eq:low-temp-regime}
C_1N^{-1/3}\sqrt{\log N} \leq \b-1 \leq C_2 \quad \text{and} \quad h = HN^{-1/6}(\b-1)^{1/2}
\eeq
for some positive constants $C_1, C_2$ and $H$. The lower value of $N^{-1/3}\sqrt{\log N}$ is exactly the scaling for the critical temperature window, wherein the free energy fluctuations are shown \cites{Landon22,JKOP2} (SSK model) and \cite{CWL_BSSK} (bipartite SSK model) to be an interpolation of Gaussian and Tracy-Widom distributions.  

Theorem \ref{thm:fe-expansion}, the main result of this section, is in the same spirit. It states that, when the temperature is critically scaled or lower and the external field is critically scaled as in \eqref{eq:low-temp-regime}, the fluctuations are made up of a mixture of a Gaussian variable and a function of a  and an $\Ar_1$ point process, and the latter of which arises as the limiting distribution of the rescaled GOE eigenvalues. 

The regime of \emph{strictly} low temperature and intermediate external field has been studied in \cite{landon2020fluctuations}*{Section 6} and \cite{Baiketal21}*{Section 7}. Both consider the case of strictly low temperature (i.e., not treating the case of $\b-1$ is positive and is vanishing in $N$) and critically scaled external field. 
 
\begin{theorem}[Asymptotic expansion of the free energy]\label{thm:fe-expansion}
Assume the regime given by \eqref{eq:low-temp-regime}. Given $\xi>0$, then for sufficiently large $N$, it holds with probability at least $1-\xi$ that 
\beq
F_N(\b,h) 
= \widetilde C_N+ \frac12\left[(\b-1)N^{1/3}\right]N^{-1}(\g  +H^2\b Q_N) - \frac{\sqrt{\log N}}{\sqrt{6}N}L_N+ O\left(N^{-1}\right).
\eeq
The deterministic shift $\widetilde C_N$ is given by
\beqq\label{eq:det-shift}
\begin{split}
\widetilde C_N 
&=\b - \frac34 -\frac12\log \b+ \frac12H^2\b(\b-1)N^{-\frac13}\cdot\frac1N\sum_{j=1}^N\frac{1}{2-\lah_j}
+\frac1{12}\frac{\log N}{N} - \frac{1}{2N}\log\left((\b-1)N^{1/3}\right),
\end{split}
\eeqq
and the random variables $\g $, $Q_N$ and $L_N$ are functions of the GOE eigenvalues $\{\la_i\}_{i=1}^N$ and independent standard Gaussians $\{n_i\}_i$ as follows. 
\beq\label{eq:QN-LN}
Q_N = \frac{1}{N^{\frac23}}\sum_{j=1}^N\left[\frac{n_j^2}{\g  -\la_j}  - \frac{1}{2-\lah_j}\right], \quad L_N =\frac{N}{\sqrt{\frac23\log N}}\left[\frac1N \sum_{j=1}^N\log|2-\la_j| - \frac12 + \frac16\frac{\log N}{N}\right],
\eeq
and $\g $ is the solution on $(\la_1,\infty)$ to the equation 
\beq\label{eq:crit-pt-eq}
0 = \b - \frac1N\sum_{j=1}^N \frac{1}{z - \la_j} - \frac{h^2 \b}{N}\sum_{j=1}^N \frac{n_j^2}{(z - \la_j)^2}.
\eeq
\end{theorem}

\begin{remark}[Connection with other regimes]\label{rmk:lowtemp_BLcomparison} We make the following observations from the above result, in relation to previously established results.
\begin{itemize}
    \item The current regime \eqref{eq:low-temp-regime} restricted to $\b-1=O(1)$ gives $h_c\sim N^{-1/6}$, which is studied in \cite{Baiketal21}*{Section 7} and \cite{landon2020fluctuations}*{Section 6}. Indeed, under this restriction, the free energy has order-$N^{-2/3}$ fluctuations and our asymptotic expansions agree with Result 7.1 of \cite{Baiketal21}. Note that in the notations of \cite{Baiketal21}, $\b=1/T$, $\cF_N = \b F_N(\b,h)$ and $\cE_N$ is the analog of our $Q_N$ (see the paragraph after Proposition \ref{prop:G-asymp} for more on $Q_N$.)
\end{itemize}
\end{remark}

The proof follows a similar approach to that of the previous three regimes. From the contour integral representation of the partition function, the problem translates to deriving asymptotic expansions of $\cG(\g)$ and of the integral along the vertical contour $\g+\ii\bR$, where  $\g$ to be the critical point $\g $ on $(\la_1,\infty)$ of $\cG$. 

The following proposition states that, with probability arbitrarily close to 1, the distance between the critical point and $\la_1$ is of order $N^{-2/3}$, the same order as the fluctuations of $\la_1$.

\begin{proposition}[Location of the critical point]\label{prop:crit-pt}
Assume the regime \eqref{eq:low-temp-regime}. The critical point $\g$ on $(\la_1,\infty)$ of $\cG$ satisfies
\[
\g  = \la_1+ \ft_N N^{-2/3}
\]
where, for small $\xi>0$, there exist positive constants $c_\xi< C_\xi$ such that, for sufficiently large $N$,
\[
\bP(c_\xi < \ft_N < C_\xi) \geq 1-\xi.
\]
\end{proposition}

The asymptotic evaluation of $\g $ is rather delicate, and is detailed in Section \ref{sec:crit-pt}. In particular, Proposition \ref{prop:crit-pt} follows immediately from Lemma \ref{lem:s-tight}. The lemma addresses two intermediate approximations of $\g $, one of which depends only on the $n$ largest eigenvalues, where $n$ is fixed and does not depend on $N$. Such finite-$n$ estimation resolves the technical issue of proving convergence (in law) of $\ft_N$, since the defining equation of  $\ft_N$ involves all eigenvalues $\la_1, \dots, \la_N$. In contrast, with $n$ fixed, we have the joint convergence of the top $n$ \emph{rescaled} eigenvalues to the first $n$ particles of the $\Ar_1$ random point process. 

The next proposition considers $\cG$ evaluated at $\g $. It shows that, asymptotically, the fluctuations of $\cG(\g )$ are made up of an order-$\sqrt{\log N}/N$ term and another term of order $[(\b-1)N^{1/3}]N^{-1}$ (which is between $\sqrt{\log N}/N$ and $1/N$). The proof of Proposition \eqref{prop:G-asymp}, as well as the joint convergence of the random terms are discussed in Section \ref{sec:cG-at-crit-pt}. 

\begin{proposition}[Evaluation of $\cG$ at the critical point]\label{prop:G-asymp}
Assume the regime \eqref{eq:low-temp-regime}. Let $\g$ be the critical point on $(\la_1,\infty)$ of $\cG$. Set $a_1= N^{2/3}(\la_1-2)$. Define $\ft_N$ by $\g = \la_1+\ft_N N^{-2/3}$, and let $Q_N, L_N$ be given as in \eqref{eq:QN-LN}. For every $N\in \bN$, it holds that 
\beq\label{eq:cG-exact}
\cG(\g ) 
= c_N
+[(\b-1)N^{1/3}]N^{-1}\left(a_1+\ft_N+H^2\b Q_N\right) - \tfrac{\sqrt{\frac23\log N}}{N}L_N+E_{N,\b},
\eeq
where
\beq\label{eq:c_N}
c_N= 2\b - \frac12 + H^2\b(\b-1)N^{-1/3}\cdot\frac1N\sum_{j=1}^N \frac{1}{2-\lah_j}+ \frac16\frac{\log N}{N} 
\eeq
and, for every $\xi>0$, there exists $C_\xi>0$ such that, for sufficiently large $N$, 
\beq\label{eq:varep}
|E_{N,\b}| \leq C_\xi N^{-1}.
\eeq
\end{proposition}

The decomposition \eqref{eq:cG-exact} is exact and holds for every $N\in\bN$. It states that $\cG(\g )$ has a deterministic, order-one leading term and the next sub-leading term reads $h^2\b\cdot\frac1N\sum_{j=1}^N (2-\lah_j)^{-1}$, where the sum involving the classical locations of the semicircle law converges to $\int_{-2}^2(2-x)^{-1}\rho_{sc}(\dd x)=1$. Since $\frac1N\sum_{j=1}^N (2-\lah_j)^{-1}-1 = O(N^{-1/3})$, which makes the total replacement error $O((\b-1)N^{-2/3})$, the same order as the free-energy fluctuations, we keep the exact sum with the classical locations. This is also the reason for our definition of $Q_N$.

In addition, the expansion \eqref{eq:cG-exact} also explain the source of randomness in the free energy expansion of Theorem \ref{thm:fe-expansion}. We will show in Lemma \ref{lem:joint-conv} that, asymptotically, the terms $L_N$ and $a_1+\ft_N-H^2\b Q_N$ that form the fluctuations of $\cG(\g )$ are, respectively, a Gaussian variable and a function of the $\Ar_1$ random point field and a sequence of i.i.d.\@ chi-squared variables. The former follows from the edge central limit theorem \cites{JKOP1,Landon22,LambertPaquette23}. Due to the scaling factors in front of the two terms, if we are strictly inside the low temperature regime $\b-1 \gg N^{-1/3}\sqrt{\log N}$, the Gaussian term $L_N$ is negligible and only the Airy-related term contributes. At the boundary $\b-1\sim N^{-1/3}\sqrt{\log N}$, both terms contribute. Thus, we see the continuous transition through two different regimes.

The final ingredient that will allow us to prove Theorem \ref{thm:fe-expansion} is the following asymptotic expression for the contour integral given in Proposition \ref{prop:contour}. The proposition follows from Proposition \ref{prop:contour_general} after verifying the assumptions om $\cG''(g)$.

\begin{proposition}[Contribution of the contour integral]\label{prop:contour}
Assume the regime \eqref{eq:low-temp-regime}. Given $\xi>0$, then for sufficiently large $N$, it holds with probability at least $1-\xi$ that
\[
\int_{\g  -\ii\infty}^{\g  +\ii\infty}e^{\frac{N}{2}[\cG(z)-\cG(\g )]}\dd z 
= \ii\sqrt{\frac{4\pi}{N\cG''(\g )}}\left(1+O([(\b-1)N^{1/3}]^{-1})\right).
\]
Furthermore, on the same probability event, 
\beq\label{eq:log-2nd-derivative}
\frac{1}{2N}\log\left(\frac{4\pi}{N\cG''(\g )}\right) = -\frac23\frac{\log N}{N} - \frac{1}{2N}\log\left((\b-1)N^{1/3}\right)+ O(N^{-1}).
\eeq
\end{proposition}

When $\b-1>C$ for some positive constant $C$ as in the case of \cite{landon2020fluctuations}, the free energy fluctuations are of order $N^{-2/3}$ and $\log(N\cG''(\g ))/N$ is of strictly smaller order. Thus, this term with $\cG''(\g)$ is dropped in the expansion. Since the current regime treating $\b-1$ ranges between
order $\sqrt{\log N}/N$ and order one, we retain the term, and in particular, its deterministic leading term as in \eqref{eq:log-2nd-derivative}.

We now combine the propositions to have a proof of the main theorem.

\begin{proof}[Proof of Theorem \ref{thm:fe-expansion}]
We have
\beqq
F_N(\b,h) 
= \frac1N \log C_N + \frac12\cG(\g ) + \frac1N \log\int_{\g -\ii \infty}^{\g +\ii \infty}  \exp \left(\frac{N}{2}[\cG(z)-\cG(\g )]\right) \dd z.
\eeqq
Applying Propositions \ref{prop:G-asymp} and \ref{prop:contour} to have 
\begin{align*}
F_N(\b,h) 
&=\left[\frac12c_N +\frac1N \log C_N\right] + \frac12\left[(\b-1)N^{1/3}\right]N^{-1}(a_1+\ft_N+H^2\b Q_N) - \frac{\sqrt{\log N}}{\sqrt{6}N}L_N\\
&\quad+\frac{1}{2N}\log\left(\frac{4\pi}{N\cG''(\g )}\right) + O\left(N^{-1}\right).
\end{align*}
It remains to compute the contribution from the terms involving $c_N$, $C_N$, and $N\cG''(\g)$. By \eqref{eq:c_N}, \eqref{eq:log-2nd-derivative} and the fact that
\beqq
C_N = \frac{\Gamma(N/2)}{2\pi\ii (N\b/2)^{N/2-1}} = \frac{\sqrt{N}\b}{2\ii\sqrt{\pi}(\b e)^{N/2}}(1+O(N^{-1}))
\eeqq
following from the asymptotic bbehavior of Gamma functions, we obtain 
\[
\frac12c_N +\frac1N \log C_N+\frac{1}{2N}\log\left(\frac{4\pi}{N\cG''(\g )}\right)=\widetilde C_N + O(N^{-1})
\]
where $\widetilde C_N$ as given in \eqref{eq:det-shift}. This completes our proof. 
\end{proof}

The following lemma provides the joint convergence of the random variables that appear as the fluctuations in the asymptotic expansion of the free energy. Combining Theorem \ref{thm:fe-expansion} and Lemma \ref{lem:joint-conv}, we obtain a proof of Theorem \ref{thm:main-low}.

\begin{lemma}\label{lem:joint-conv}
Assume the regime \eqref{eq:low-temp-regime}. Further assume $\b=\b_N$ converges to some $\ttb$ as $N \to\infty$.
Let $a_1, \ft_N, Q_N$ and $L_N$ be as in Proposition \ref{prop:G-asymp}. As $N\to\infty$, we have the joint convergence in distribution 
\beq\label{eq:joint-conv}
(a_1,\ft_N, Q_N, L_N) \to (\a_1, \zeta_\infty, \cQ, \cZ)
\eeq
where the limiting random variables are given as follows.
\begin{enumerate}[label=(\roman*)]
    \item $\{\a_j\}_{j=1}^\infty$ is the $\Ar_1$ random point field;
    \item $\zeta_\infty$ is the positive solution to $\sum_{j=1}^\infty \frac{n_j^2}{(\a_1 - \a_j +\zeta)^2}= (H^2\ttb)^{-1} $; 
    \item $\cQ$ is given by $\cQ= \lim\limits_{k\to \infty}\sum_{j=1}^k\left[ \frac{n_j^2}{\a_1 -\a_j + \zeta_\infty} - \frac{1}{(2\pi j/3)^{2/3}}\right]$;
    \item $\cZ\sim \cN(0,1)$ is independent of $\a_1, \zeta_\infty$ and $\cQ$.
\end{enumerate}
\end{lemma}

The proof of Lemma \ref{lem:joint-conv} is provided at the end of Section \ref{sec:cG-at-crit-pt}, after we establish some necessary definitions (e.g., Definition \ref{def:Airy}) and various key estimates of the finite-$N$ random variables in \eqref{eq:joint-conv}.

\begin{remark}[Independence between Gaussian variable and the Airy point process]\label{rmk:ind}
Definition \ref{def:Airy} characterizes the $\Ar_1$ point process by specifying the joint law of its top $k$ particles, for every fixed positive integer $k$. Thus, in proving Lemma \ref{lem:joint-conv}, a key idea is to approximate quantities such as $\ft_N$ and $Q_N$, which depend on the whole spectrum $\{\la^{(N)}_i\}_{i=1}^N$, by analogous quantities that only depend on the first $n$ eigenvalues $\la^{(N)}_1, \dots, \la^{(N)}_n$, for some fixed $n$ independent of $N$. Knowing this trick, if one can prove that the edge log-determinant $L_N$ is independent of these top $n$ eigenvalues, then it follows that, in the limit $N\to\infty$, the Gaussian random variable $\cZ$ is independent of the Airy point process (consequently, of $\a_1, \zeta_\infty$ and $\cQ$). 

That the log-determinant and the largest eigenvalue $\la_1$ are independent is shown in \cites{JKOP2} (for GOE) and \cite{CWL_BSSK} (for Gaussian Wishart matrices). The strategy is to show, via tri-diagonal form with independent entries \cite{DE02}, that the largest eigenvalue and the log-determinant can be approximated by statistics computed from two disjoint (and thus independent) blocks of the tri-diagonal matrix. This leads to independence of the two limiting variables. The argument can be extended to yield independence between the top $n$ eigenvalues and the log-determinant that we need.

However, we consider an alternative approach, using the result of \cite{LP21}. Theorem 1.8 of \cite{LP21} provides a coupling of the characteristic polynomial and the stochastic Airy function (whose zeros have the law of the $\Ar_\upbeta$ point process) for a general Gaussian $\upbeta$-ensemble. For completeness, as part of the proof of Lemma \ref{lem:joint-conv}, we sketch the argument where we apply the theorem to the case of GOE matrices in order to derive our claimed independence.
    
\end{remark}

The rest of the section is organized as follows. Eigenvalue estimates and probability events that are specific to the low-temperature regimes are provided in Section \ref{sec:low-temp-prelim}, with proofs deferred to Section \ref{sec:deferred-eval-stats}. Section \ref{sec:crit-pt} analyzes the critical point $\g$ and proves Proposition \ref{prop:crit-pt}. Section \ref{sec:cG-at-crit-pt} proves Proposition \ref{prop:G-asymp} and the joint convergence of Lemma \ref{lem:joint-conv}. Lastly, Section \ref{sec:integral} applies the general contour integral result of Proposition \ref{prop:contour_general} to prove Proposition \ref{prop:contour}.

\subsection{Low-temperature preliminaries}\label{sec:low-temp-prelim}

The lemma is a direct corollary of the square-root decay near the edges of the semicircle support. 

\begin{lemma}\label{lem:quantiles}
For each $N\in\bN$, let $\{\lah_i\}_{i=1}^N$ be the classical locations of the semicircle law, as defined in \eqref{eq:classical-loc}. There exists absolute constant $c>0$ such that, for every $N$ and every $j \leq N$,
\beq\label{eq:quantiles}
c^{-1} j^{2/3} \leq N^{2/3}(2-\lah_j) \leq cj^{2/3}.
\eeq
\end{lemma}

There are various special sums involving the eigenvalues of $J$ that are crucial to our analysis of the current regime. They are eigenvalue statistics, some of which are weighted via the overlaps $n_j$'s between GOE eigenvectors and the external field. 

\begin{definition}[Eigenvalue statistics]\label{def:eval-stats}
For $1 \leq j \leq N$, set $a_j:= N^{2/3}(\la_j-2)$.  For fixed $x>0$, let
\beqq
\Xi_N(x):= \sum_{j=1}^N \frac{1}{a_1-a_j+x} - N^{1/3}, \qquad Y_N:= \sum_{j=2}^N \frac{1}{a_1-a_j} - N^{1/3}.
\eeqq
For real $\ell>\frac32$ and $n\leq N$, we set
\beqq
\begin{aligned}
A_{N,\ell} &:= \sum_{j=2}^N \frac{1}{(a_1-a_j)^\ell},\\
A_{N,n,\ell} &:= \sum_{j=n+1}^N \frac{1}{(a_1-a_j)^\ell},
\end{aligned}
\qquad 
\begin{aligned}
B_{N, \ell} &:=\sum_{j=2}^N \frac{n_j^2}{(a_1-a_j)^\ell},\\
B_{N,n,\ell} &:= \sum_{j=n+1}^N \frac{n_j^2}{(a_1-a_j)^\ell}.
\end{aligned}
\eeqq
\end{definition}

We also recall the infinite random point process that characterizes the GOE joint edge limit.

\begin{definition}[$\Ar_1$ random point process, cf.\@ \cites{TracyWidom94,TracyWidom96,RRV-betaensembles-2011}]\label{def:Airy}
Let $H_N$ be a normalized GOE matrix, i.e. $H_N$ i symmetric with independent entries on and above the diagonal satisfying
\[
(H_N)_{ii}\sim \cN(0,2/N), \qquad (H_N)_{ij}\sim\cN(0,1/N) \text{ for } i<j.
\]
The eigenvalues $\la_1\geq \la_2\geq \dots \geq \la_N$ of $H_N$ satisfy that, for every fixed integer $k\geq 1$,
\[
\left(N^{2/3}(2-\la_1), \dots, N^{2/3}(2-\la_k)\right) \to (\a_1, \dots, \a_k)
\]
in distribution. The point process $\a_1 >\a_2>\dots$ is called the $\Ar_1$ random point field, or, the Airy-$\upbeta$ point process with $\upbeta=1$.
\end{definition}

Built on the baseline probability events (Definition \ref{def:event}), we can control the eigenvalue statistics with the following two lemmas. Together, they provide a probability event on which key estimates of our analysis hold. Their proofs are deferred to Section \ref{sec:deferred-eval-stats}.

\begin{lemma}[Main probability event]\label{lem:eval-stats}
Consider eigenvalue statistics of Definition \ref{def:eval-stats}. For every $\xi>0$ and $\eta>0$, there exist integers $k_\xi< N_\xi$, $n_0=n_0(\xi,\eta)$, $N_0 = N_0(\xi,\eta)$ and constant $C_\xi>0$ such that, with probability at least $1-\xi$, the following statements hold simultaneously. 
\begin{enumerate}
    \item For $N\geq N_\xi$, $a_1-a_j>cj^{2/3}$ for every $ k_\xi \leq j \leq N$.
    \item For every $N \geq N_0$ and every $n_0 \leq n < N$, $\max_{2\leq \ell \leq 5}\max\{A_{N,n,\ell}, B_{N,n,\ell}\}\leq\eta$.
    \item For $N\geq N_\xi$, $\max_{2\leq \ell \leq 5}\max\left\{A_{N,\ell}, B_{N,\ell}\right\}< C_{\xi}$.
\end{enumerate}
\end{lemma}

\begin{lemma}[Tightness of the Stieltjes transform estimation]\label{lem:Xi_N}
For every $\xi,R>0$, there exists $C=C(\xi, R)>0$ such that, for sufficiently large $N$,
\[
\bP\left(\sup_{0 < x \leq R}\frac{|\Xi_N(x)|}{1+x^{-1}} \leq C\right) \geq 1-\xi.
\]
\end{lemma}

The lemma verifies tightness of $\Xi_N(x)$ for deterministic $x$ in any bounded subset of $(0,\infty)$. This forms a foundation for a later argument, where we consider $\Xi_N(\ft_N)$ which is random due to the dependence on the critical point $\g >\la_1$ of the function $\cG$.

\subsection{Critical point analysis}\label{sec:crit-pt}
Recall that we write the critical point $\g  >\la_1$ of $\cG$ as $\g  = \la_1+\ft_N N^{-2/3}$. Writing the critical point equation in full, the defining equation for $\ft_N$ reads:
\beq
\sum_{j=1}^N \frac{n_j^2}{(a_1-a_j+\ft_N)^2} + \frac{(H^2\b)^{-1}}{(\b-1)N^{1/3}}\Xi_N(\ft_N)= (H^2\b)^{-1}.
\eeq

Define $\tilde{t}$ and $t_n$, for any $n \leq N$, to be the positive solutions to the respective equations:
\begin{align}
\sum_{j=1}^N \frac{n_j^2}{\left(a_1-a_j+\tilde{t}\right)^2} = (H^2\b)^{-1}, \qquad \sum_{j=1}^n \frac{n_j^2}{(a_1-a_j+t_n)^2}  = (H^2\b)^{-1}.
\end{align}
The following estimates connecting $\ft_N$ to $\tilde{t}$ and $t_n$ are crucial to the subsequent analyses. 

\begin{lemma}[Tightness of the estimates]\label{lem:s-tight}
Given $\xi>0$, there exist $c,C>0$ depending on $\xi$ such that, for sufficiently large $N$, $\bP(c<\tilde{t}<C) \geq 1-\xi$. Furthermore, with the same constants, 
\[
\bP(c<\ft_N<C) \geq 1-\xi, \qquad \bP(|\Xi_N(\ft_N)|\leq C) \geq 1-\xi.
\]
\end{lemma}

\begin{proof}[Proof of Lemma \ref{lem:s-tight}]
Fix $\xi>0$. Throughout the proof, we set
\[
\mathcal{T}:= (H^2\b)^{-1}, \qquad \e_{N,\b}:= [(\b-1)N^{1/3}]^{-1}
\]
and define, for $x>0$, 
\[
f_N(x):= \sum_{j=1}^N \frac{n_j^2}{(a_1-a_j+x)^2}, \qquad \Xi_N(x):= \sum_{j=1}^N (a_1-a_j+x)^{-1} - N^{1/3}.
\]
Conditioning on the disorder matrix $J$, $n_1$ is standard Gaussian. Take $p=p(\xi)>0$ such that
\beq\label{eq:n1-sq}
\bP\left(n_1^2\geq p\right)\geq1-\xi/3.
\eeq
On this event, $\mathcal{T}=f_N\left(\tilde{t}\right)
\geq n_1^2/(\tilde{t})^2
\geq p/(\tilde{t})^2$, which yields the lower bound $\tilde{t}\geq\sqrt{p/\mathcal{T}}$. By Item 2 of Lemma \ref{lem:eval-stats}, there exists $m=m(\xi)$ and $N_0=N_0(\xi) \in \bN$
such that, for all $N\geq N_0$,
\[
\bP\left(\sum_{j=m+1}^N\frac{n_j^2}{(a_1-a_j)^2}\leq\mathcal{T}/2\right)
\geq 1-\xi/3.
\]
Conditioning on $J$, $\sum_{j=1}^{m}n_j^2\sim\chi_m^2$, so we choose $R=R(m,\xi)<\infty$ such that
\[
\bP\left(\textstyle{\sum}_{j=1}^{m}n_j^2\leq R \vert J\right) 
\geq 1-\xi/3
\]
By the tower property, the same bound holds for the event without conditioning.
Set $\mathcal{W}:=\sqrt{2R/\mathcal{T}}$. On the intersection of the preceding two events,
\[
\begin{aligned}
f_N(\mathcal{W})
&=
\sum_{j=1}^{m} \frac{n_j^2}{(a_1-a_j+\mathcal{W})^2} + \sum_{j=m+1}^{N} \frac{n_j^2}{(a_1-a_j+\mathcal{W})^2}\\
&\leq \frac{1}{\mathcal{W}^2}\sum_{j=1}^{m}n_j^2 + \sum_{j=m+1}^{N} \frac{n_j^2}{(a_1-a_j)^2}\\
&\leq \frac{R}{\mathcal{W}^2}+\frac{\mathcal{T}}{2} 
=\mathcal{T}.
\end{aligned}
\]
Because $f_N$ is decreasing and $f_N(\tilde{t})=\mathcal{T}$, this implies $\tilde{t}\leq \mathcal{W}.$ Together, we obtain that, outside an event of probability at most $\xi$, 
\beq\label{eq:stilde-tight}
C_0^{-1}\leq\tilde{t}\leq C_0, \qquad C_0:=
\max\left\{ \mathcal{W},\sqrt{\mathcal{T}/p} \right\}.
\eeq
This proves the first claim of the lemma.

Next, we additionally define
\[
\tilde{f}_N(x):= f_N(x) - \mathcal{T}, \qquad \Phi_N(x):= f_N(x) - \mathcal{T} + \mathcal{T} \e_{N,\b} \Xi_N(x).
\]

Then $\tilde{f}_N(\tilde{t}) = 0$ and $\Phi_N(\ft_N) = 0$. Let $p>0$ be as in \eqref{eq:n1-sq}. Set $(c,C):= \left(\frac{1}{2C_0}, 2C_0\right)$. Then, 
\begin{align}
\tilde{f}_N(c) 
&= \tilde{f}_N(c) - \tilde{f}_N(\tilde{t}) 
= f_N(c) - f_N(\tilde{t}) \geq n_1^2\left(\frac{1}{c^2} - \frac{1}{\tilde{t}^2}\right) \geq  3pC_0^2.\\
\tilde{f}_N(C) 
&= -\left[\tilde{f}_N(\tilde{t})-\tilde{f}_N(C)\right] 
\leq -n_1^2 \left(\frac{1}{\tilde{t}^2} - \frac{1}{C^2}\right) \leq -\frac{3p}{4C_0^2}.
\end{align}

Thus, there is a deterministic $\eta=\eta(\xi)>0$ such that $\tilde{f}_N(c) \geq \eta$ and  $\tilde{f}_N(C) \leq -\eta$. Since $c, C$ are deterministic, by Lemma \ref{lem:Xi_N}, there exists $M = M(\xi)>0$ so that, for sufficiently large $N$, 
\[
\bP\left(|\Xi_N(c)| \leq M \text{ and } |\Xi_N(C)| \leq M\right) \geq 1-\xi/3.
\]
In the current regime, $\e_{N,\b}\to 0$, so $\e_{N,\b} M \mathcal{T}< \eta/2$ for sufficiently large $N$. Therefore, 
\[
\Phi_N(c) \geq \eta - \e_{N,\b} M\mathcal{T}>0 \qquad \text{ while } \qquad \Phi_N(C) \leq -\eta + \e_{N,\b} M\mathcal{T}<0.
\]
By continuity, $\Phi_N$ has a zero in $(c,C) \subset (0, \infty)$. By uniqueness, this zero must be $\ft_N$. Thus,
\begin{align*}
\bP(c<\ft_N<C) 
&\geq \bP\left(\{c_0<\tilde{t}<C_0\} \cap \{n_1^2 \geq p\} \cap \{|\Xi_N(c)| \leq M \text{ and } |\Xi_N(C)| \leq M\}\right)\\
&\geq  1-\xi.
\end{align*}

Lastly, by Lemma \ref{lem:Xi_N}, there exists $L_\xi>0$ so that, at the right endpoint $C$, 
\[
\bP\left(|\Xi_N(C)| \leq L_\xi\right) \geq 1-\xi/3
\]
for sufficiently large $N$. Therefore,
\begin{align*}
\Xi_N(\ft_N) 
&= \Xi_N(C) + \left(\Xi_N(\ft_N) - \Xi_N(C)\right)\\
&= \Xi_N(C) + (C-\ft_N)\frac{1}{C\ft_N} + (C-\ft_N)\sum_{j=2}^N [(a_1-a_j+\ft_N)(a_1-a_j+C)]^{-1}.
\end{align*}
Boundedness of $\ft_N$ implies
\[
|\Xi_N(\ft_N)| \leq |\Xi_N(C)| + c^{-1} + C A_{N, 2}.
\]
By Item 3 of Lemma \ref{lem:eval-stats}, there exists $0< M_\xi< \infty$ such that, for sufficiently large $N$,  $\bP(A_{N,2} \leq M_\xi)\geq 1-\xi/3$.  
We obtain, for sufficiently large $N$, $|\Xi_N(\ft_N)| \leq C_\xi$ for $C_\xi:= L_\xi +c^{-1} +C M_\xi$, with probability at least $1-\xi$.
\end{proof}

The following lemma controls the error of approximating $\ft_N$ by a function of finitely many eigenvalues, which allows us to connect $\ft_N$ to the $\Ar_1$ point process.

\begin{lemma}[Difference between estimates]\label{lem:s-sn}
Given $\xi>0$, there exists $n_0=n_0(\xi)$ and $N_0=N_0(\xi)$ such that, for every $n \geq n_0$ and every $N \geq \max(N_0,n)$, there exists an event $\cF = \cF(n, N)$ such that $\bP(\cF) \geq 1-\xi$ and on this event, 
\[
|\ft_N - t_n| \leq \xi.
\]
\end{lemma}

\begin{proof}[Proof of Lemma \ref{lem:s-sn}]
Fix $\xi>0$. The proof makes use of the intermediate $\tilde{t}$ and essentially consists of verifying the following two claims.
\begin{enumerate}
\item There exists $C_\xi>0$ such that, for sufficiently large $N$, with probability at least $1-\xi$, 
\beq\label{ineq:s-stilde}
|\ft_N - \tilde{t}| \leq C_\xi[\b-1)N^{1/3}]^{-1}.
\eeq
\item There exist $n_0=n_0(\xi)$ and $N_0=N_0(\xi)$ such that, for every $n \geq n_0$ and every $N \geq \max(N_0,n)$, there exists an event $\cF = \cF(n, N)$ such that $\bP(\cF) \geq 1-\xi$ and on this event, 
\beq\label{eq:stilde-sn}
|\tilde{t} - t_n| = \tilde{t}-t_n \leq \xi.
\eeq
\end{enumerate}
For the first item, recall $\tilde{t}$ and $\ft_N$ solve the respective equations
\[
\tilde{f}_N(\tilde{t})=0, \qquad\qquad \tilde{f}_N(\ft_N) - \mathcal{T} \e_{N,\b}\Xi_N(\ft_N) = 0. 
\]
By the Mean Value Theorem, there exists some $x_0$ between $\ft_N$ and $\tilde{t}$ such that 
\[
|\tilde{f}_N'(x_0)|\cdot |\ft_N - \tilde{t}| = |\tilde{f}_N(\ft_N)-\tilde{f}_N(\tilde{t})| = \mathcal{T} \e_{N,\b}|\Xi_N(\ft_N)|.
\]
By Lemma \ref{lem:s-tight} and $n_1\vert J \sim \cN(0,1)$, there exists an event with probability at least $1-\xi$, on which 
\[
n_1^2> p \quad\text{and}\quad c<\tilde{t}<C \quad\text{and}\quad c<\ft_N<C \quad\text{and}\quad |\Xi_N(\ft_N)| \leq C',
\]
for some constants $p, c,C,C'>0$ depending on $\xi$. On this event, uniformly over all $x$ between $\ft_N$ and $\tilde{t}$, we have
\[|\tilde{f}_N'(x)| = 2
\sum_{j=1}^N \frac{n_j^2}{(a_1-a_j+x)^3} \geq \frac{2p}{x^3} \geq \frac{2p}{c^3}, 
\]
where the first inequality follows by considering only the first term. Thus, on this event, 
\[
|\ft_N- \tilde{t}|= \frac{\mathcal{T}\e_{N,\b}|\Xi_N(\ft_N)|}{|\tilde{f}_N'(x_0)|} \leq \frac{\mathcal{T}  C' c^3}{2p(\b-1)N^{1/3}} \leq \frac{C_\xi}{(\b-1)N^{1/3}}. 
\]

For the second claim, first observe that $t_n \leq \tilde{t}$ by their definitions. Now, 
\begin{align*}
\sum_{j=n+1}^N \frac{n_j^2}{(a_1-a_j)^2} 
&\geq  \sum_{j=n+1}^N \frac{n_j^2}{(a_1-a_j + \tilde{t})^2} \\
&= (\tilde{t} - t_n)\sum_{j=1}^n\frac{n_j^2[(a_1-a_j + \tilde{t})+(a_1-a_j + t_n)]}{(a_1-a_j + t_n)^2(a_1-a_j + \tilde{t})^2} \\
&\geq (\tilde{t} - t_n)\frac{n_1^2}{\tilde{t}^3}.
\end{align*}
In particular, we obtain $\tilde{t} - t_n \leq (\tilde{t})^3n_1^{-2}B_{N,n, 2}$ where $B_{N,n, 2}:=\sum_{j=n+1}^N n_j^2(a_1-a_j)^{-2}$.
Choose $p>0$ such that $\bP(n_1^2>p) \geq 1-\xi/3$. Let $c = c_\xi$ be chosen from Lemma \ref{lem:s-tight} such that $\bP(c^{-1}<\tilde{t}<c) \geq 1-\xi/3$. Lastly, by Item 2 of Lemma \ref{lem:eval-stats}, there exist integers $n_0(\xi), N_0(\xi)$ such that, for every $N \geq N_0$ and every $n_0 \leq n \leq N_0$, $\bP\left(B_{N,n, 2} \leq \frac{p}{c^3} \xi\right) \geq 1-\frac{\xi}{3}$. Let $\cE_{p, c, n}$ be the intersection of the three events. Then, for sufficiently large $N$ and for $n \geq n_0$, $\bP(\cE_{p, c, n}) \geq 1-\xi$ and, on this event, 
\beq\label{ineq:stilde-sn}
|\tilde{t} - t_n| = \tilde{t} - t_n \leq \frac{c^3}{p} \cdot \frac{p}{c^3} \xi = \xi. 
\eeq
Combining \eqref{ineq:s-stilde} and \eqref{ineq:stilde-sn}, noting that $1/[(\b-1)N^{1/3}]= o(1)$ in $N$, we obtain the lemma.
\end{proof}

\subsection{Asymptotic expansion of \texorpdfstring{$\cG(\g )$}{cG(g)} and the joint convergence}\label{sec:cG-at-crit-pt}

First, we prove the asymptotic expansion of $\cG(\g)$, up to error of order $1/N$. 

\begin{proof}[Proof of Proposition \ref{prop:G-asymp}]
At the critical point $\g = \la_1 + \ft_N N^{-2/3} = 2 + (a_1+\ft_N)N^{-2/3}$,
\beq\label{eq:cGgamma}
\cG(\g ) = \b\g - \frac1N\sum_{j=1}^N\log(\g -\la_j) + \frac{H^2\b(\b-1)}{N^{4/3}}\sum_{j=1}^N\frac{n_j^2}{\g-\la_j}
\eeq
where the first and last terms of $\cG(\g )$ are, respectively, 
\begin{align*}
\b\g &= 2\b + \b(a_1+\ft_N)N^{-2/3},\\ 
\frac{H^2\b(\b-1)}{N^{4/3}}\sum_{j=1}^N\frac{n_j^2}{\g-\la_j} &= \frac{H^2\b(\b-1)}{N^{1/3}}\cdot \frac1N\sum_{j=1}^N \frac{1}{2-\lah_j} + \frac{H^2\b(\b-1)}{N^{2/3}}Q_N.
\end{align*}
The sum of logarithms in \eqref{eq:cGgamma} becomes
\beq\label{eq:logdet}
\frac1N\sum_{j=1}^N\log(\g-\la_j)
=\frac1N\sum_{j=1}^N\log|2-\la_j| + N^{-2/3}(a_1 + \ft_N) + A_N + B_N
\eeq
where we set
\begin{align}
A_N &:= N^{-1}(a_1 + \ft_N)\Xi_N(\ft_N),\\
B_N &:= \frac1N\sum_{j=1}^N \left\{\frac{2-\la_1-\ft_N N^{-2/3}}{\la_1-\la_j+\ft_N N^{-2/3}} - \log\left|1+\frac{2-\la_1-\ft_N N^{-2/3}}{\la_1-\la_j+\ft_N N^{-2/3}}\right| \right\}. \label{def:Bn}
\end{align}
Gathering the terms, we obtain 
\beq\label{eq:cG-exact2}
\begin{split}
\cG(\g) 
&=C_N +(\b-1)N^{-2/3}\left(a_1+\ft_N+H^2\b Q_N\right) -\tfrac{\sqrt{\frac23\log N}}{N}L_N + E_{N,\b},
\end{split}
\eeq 
where we define $E_{N,\b} = -(A_N + B_N)$.

Fix $\xi>0$. Let $\xi'>0$, depending on $\xi$ and not on $N$, to be chosen. We have
\[
A_N = N^{-1}(a_1+\ft_N)\Xi_N(\ft_N).
\]
On the event $\cE_{\xi'}$ given by \eqref{def:event}, $a_1 \in [t,T]$ is bounded. Moreover, tightness of $\ft_N$ and of $\Xi_N(\ft_N)$ are obtained in Lemma \ref{lem:s-tight}, respectively. Therefore, there exists $C_1>0$ such that 
\[
\bP(|A_N| \leq C_1N^{-1}) \geq 1-\xi'/2.
\]

Consider $B_N$. Given $\xi>0$, there exists $k = k(\xi)$ such that, for sufficiently large $N$, 
\beq\label{eq:eval-ratio}
\bP\left(\frac{2-\la_1-\ft_N N^{-2/3}}{\la_1-\la_j+\ft_N N^{-2/3}}\geq-\frac12 \quad \forall k< j\leq N\right) \geq 1-\xi. 
\eeq
The event of \eqref{eq:eval-ratio} is equivalent to  $a_1+a_j+\ft_N\leq 0$ for all $k<j\leq N$, and by monotonicity of $a_j$'s, it holds iff $a_1+a_{k+1}+\ft_N\leq 0$. By tightness of $a_1$ and of $\ft_N$ (by Lemma \ref{lem:s-tight}) and the fact that, for fixed $k$, $a_k\to \a_k$ and $\a_k\to -\infty$, we can take $k=k(\xi)$ large enough so that, for sufficiently large $N$,  $a_1+a_{k+1}+\ft_N\leq 0$ holds with probability $1-\xi$. 

With $k(\xi)$ we just obtained, write $B_N = B_{N,1} + B_{N,2}$ where $B_{N,1}$ is the sum in $B_N$ restricted to indices $1 \leq j \leq k$ and $B_{N,2}$ is defined with indices $j > k$. Since $B_{N,1}$ is $1/N$ times a sum of order-one many terms, where each term is $O(1)$ using tightness of $\ft_N$ and the events $\Ffour, \Ffive$, we obtain $|B_{N,1}| \leq c_\xi N^{-1}$. Next, by the fact that, for some $C>0$, $|\log(1+x)-x|\leq Cx^2$ for all $x\geq -\frac12$ and Item 2 of Lemma \ref{lem:eval-stats}, we have
\begin{align*}
|B_{N,2}| 
&\leq C(2-\la_1-\ft_N N^{-2/3})^2\frac1N\sum_{j=k+1}^N\frac{1}{(\la_1 - \la_j)^2} \\
&\leq c_\xi N^{1/3}(2-\la_1-\ft_N N^{-2/3})^2 = c_\xi N^{-1} (a_1+\ft_N)^2.
\end{align*}
Again, tightness result for $\ft_N$ in Lemma \ref{lem:s-tight} and that $a_1$ is bounded on the event $\event$ yield
\[
\bP(|B_N| \leq C_2N^{-1}) \geq 1-\xi'/2,
\]
for some constant $C_2>0$ depending on $\xi'$. We now take $\xi'$ as a scalar multiple of $\xi$ so that combining the estimates for $A_N$ and $B_N$ gives probability at least $1-\xi$. We obtain the proposition.
\end{proof}

Next, we prove Lemma \ref{lem:joint-conv}, which states the joint convergence of the random variables appearing in the asymptotic expansion of $\cG(\g )$ (and as a result, in the asymptotic expansion of the free energy in Theorem \ref{thm:fe-expansion}). Within the proof, we also verify that $\zeta_\infty$ and $\cQ$ each is well-define a.s. 

The trick of replacing $\ft_N$ by its finite-$n$ estimate $t_n$ is reused in proving Lemma \ref{lem:joint-conv}, reducing the sum $Q_N$, which depends on all eigenvalues, to an analogous quantity $Q_N^{[n]}$, with dependence only in the top $n$ eigenvalues. More precisely,  for every $n \leq N$ where $n=O(1)$, let
\beq\label{def:QNn}
Q_N^{[n]}=Q_N^{[n]}(t_n) := \frac{1}{N^{2/3}}\sum_{j=1}^n\left[\frac{n_j^2}{\la_1 -\la_j + t_n N^{-2/3}}  - \frac{1}{2-\lah_j}\right]
\eeq
be defined with the estimate $t_n$ of $\ft_N$. Note that, in this notation, the original $Q_N$ is exactly
\[
Q_N = Q_N^{[N]}(\ft_N).
\]
The first lemma, which is analogous to \cite{landon2020fluctuations}*{Lemma 6.9}, shows that $Q_N$ is well approximated by $Q_N^{[n]}$, for some choice of $n$ depending on the probability bound. 

\begin{lemma}\label{lem:Q-truncation-at-n}
 Given $0<\xi<1$, there exist $n_0, N_0\in \bN$ depending on $\xi$ such that, for $N\geq N_0$, there exists an event $\cF_{n_0, N}$ with $\bP(\cF_{n_0, N})\geq 1-\xi$, on which, for every $n\geq n_0$,
 \[
 \left|Q_N - Q_N^{[n]}\right| \leq \xi.
 \]
\end{lemma}

\begin{proof}[Proof of Lemma \ref{lem:Q-truncation-at-n}]
Fix $\xi>0$. Without loss of generality, $\xi<1$. Throughout the proof, we set
\[
b_j:=-a_j=N^{2/3}(2-\la_j), \qquad \hat{b}_j:=N^{2/3}(2-\lah_j).
\]
Thus $d_j:=a_1-a_j$ implies $d_j= a_1+b_j$.

By the definitions of $Q_N$ and $ Q_N^{[N]}$, it suffices to show existence of the probability event on which the following estimates hold:
\beq\label{eq:n-truncation-claims}
\left|\frac{n_1^2}{\ft_N} - \frac{n_1^2}{t_n} \right| \leq \xi/2 \qquad \text{and}\qquad \left|\sum_{j=2}^N \left(\frac{n_j^2}{d_j+\ft_N}-\frac{1}{\hat{b}_j}\right) - \sum_{j=2}^n \left(\frac{n_j^2}{d_j+t_n}-\frac{1}{\hat{b}_j}\right) \right| \leq \xi/2.
\eeq
Let $\eta>0$, to be chosen. By Lemmas \ref{lem:s-tight}, \ref{lem:s-sn}, Corollary \ref{cor:event}, and Items 1 and 3 of Lemma \ref{lem:eval-stats}, there is an
event of probability at least $1-\xi/2$ on which
\begin{equation}\label{eq:s-good-event}
c_0\leq \ft_N,t_n\leq C_0,\quad
|t_n-\ft_N|\leq\eta,\quad
n_1^2\leq M_\xi, \quad
d_j\geq c j^{2/3} \forall j\geq k_\xi, \quad 
A_{N,2} = \sum_{j=2}^N\frac{n_j^2}{d_j^2}\leq L_\xi,
\end{equation}
where $c>0$ is an absolute constant and $c_0,C_0,M_\xi,k_\xi, L_\xi$ do not depend on $N$ nor $n$. 

We denote by $\cF_{N,\xi, \eta}$ the intersection of $\cE_{\xi/2}$ from Corollary \ref{cor:event} and the event of \eqref{eq:s-good-event}. Then $\bP(\cF_{N,\xi, \eta}) \geq 1-\xi$. 
It follows immediately that, on $\cF_{N,\xi, \eta}$, 
\beq\label{eq:eta-choice-first}
\left|\frac{n_1^2}{\ft_N}-\frac{n_1^2}{t_n}\right|
=\frac{n_1^2|t_n-\ft_N|}{\ft_N t_n}
\leq \frac{M_\xi}{c_0^2}\eta \leq \frac{\xi}{2},
\eeq
where the last inequality holds upon taking $\eta$ sufficiently small. This proves the first claim of \eqref{eq:n-truncation-claims}.

It remains to show that, on the same event, the second claim holds. This claim concerns
\begin{align}
\Delta_{N,n}
&:= \sum_{j=2}^N\left(\frac{n_j^2}{d_j+\ft_N}-\frac{1}{\hat{b}_j}\right) - \sum_{j=2}^n\left(\frac{n_j^2}{d_j+t_n}-\frac{1}{\hat{b}_j}\right) \label{eq:X_Nn-def}\\
&= \sum_{j=2}^n
\frac{n_j^2(t_n-\ft_N)}
{(d_j+\ft_N)(d_j+t_n)} + \sum_{j=n+1}^N n_j^2\left(\frac{1}{d_j+\ft_N} -\frac{1}{\hat{b}_j}\right) + \sum_{j=n+1}^N \frac{n_j^2-1}{\hat{b}_j}. \label{eq:X_Nn-expanded}
\end{align}
Let $\Delta^{(1)}, \Delta^{(2)}$, and $\Delta^{(3)}$ denote the three terms of \eqref{eq:X_Nn-expanded}, in the order in which they are listed. On the same event, using $\ft_N, t_n>0$, 
\beq\label{eq:eta-choice-second}
|\Delta^{(1)}|
\leq |t_n-\ft_N|\sum_{j=2}^N\frac{n_j^2}{d_j^2} 
\leq L_\xi\eta \leq\frac{\xi}{8},
\eeq
where we further decrease $\eta$ so that the last inequality holds.

For $\Delta^{(3)}$, conditionally on the disorder matrix $J$, $\{n_j\}_{j=1}^N$ are independent standard Gaussian variables, so $\bE_g[\Delta^{(3)}\mid J]=0$ and, by property \eqref{eq:quantiles} of the classical locations,
\[
\Var_g(\Delta^{(3)}\mid J) =2\sum_{j=n+1}^N \hat{b}_j^{-2} \leq C \sum_{j=n+1}^N j^{-4/3} \leq C n^{-1/3}.
\]
By Chebyshev's inequality,
\begin{equation}\label{eq:centered-tail-bound}
\begin{split}
\mathbb P_g\left(|\Delta^{(3)}|>\xi/8
\,\middle|\,J
\right) \leq
C\xi^{-2}n^{-1/3},
\qquad J\in\mathcal F_{N,\xi,n}.
\end{split}
\end{equation}
Hence, by choosing $n$ sufficiently large, the last term in
\eqref{eq:X_Nn-expanded} is at most $\xi/8$ on $\mathcal F_{N,\xi, n}$.

Lastly, 
\[
\Delta^{(2)} \leq Y_{N,n}, \qquad Y_{N,n}:= \sum_{j=n+1}^N n_j^2\left|\frac1{a_1+b_j+\ft_N}-\frac1{\hat{b}_j}\right|.
\]
On $\cF_{N,\xi,\eta}$, 
\[
\min(\hat{b}_j,a_1+b_j+\ft_N) \geq cj^{2/3},\qquad  \forall j \geq k_\xi.
\]
Indeed, the bound holds for $a_1+b_j+\ft_N$ by the fourth event listed in \eqref{eq:s-good-event}; it holds for $\hat b_j$ by property \eqref{eq:quantiles} of the semicircle quantiles. 
Thus, for $n>k_\xi$, setting $M:= \lfloor N^{2/5}\rfloor$, we write 
\beqq
\begin{split}
Y_{N,n}
&= \sum_{j=n+1}^N n_j^2\left|\frac{a_1+\ft_N+(b_j-\hat{b}_j)}{(a_1+b_j+\ft_N)\hat{b}_j}\right|\\
&\leq \sum_{j=n+1}^{M} n_j^2 \frac{T+C_0+|(3\pi/2j)^{\frac23}-b_j| + |(3\pi/2j)^{\frac23}-\hat{b}_j|}{j^{4/3}} + \sum_{j=M+1}^N n_j^2\frac{|a_1+\ft_N+(b_j-\hat{b}_j)|}{(cj^{2/3})^2}.
\end{split}
\eeqq

For the latter sum, $|a_1+\ft_N+(b_j-\hat{b}_j)| \leq t+C_0+cN^\d \leq CN^\d$
on the event $\cF_{N,\xi,\eta}$, which contains eigenvalue rigidity $\Fone$ (we take $0<\d<\frac1{15}$). Thus, the sum is $O(N^{2\d}M^{-1/3}) = O(N^{-\frac2{15}+2\d})=o(1)$, assuming $\max_{M< j\leq N}n_j^2 \leq N^\d$ (which holds with high probability).

Meanwhile, let $\tilde{Y}_{N,n}$ denote the first sum. By Lemma \ref{lem:rigidity_logversion}, for some $K_\xi>0$, it holds that 
\[
\bE\left[\left|(3\pi/2j)^{2/3}-b_j\right|\boldsymbol{1}_{\Ftwo\cap \{b_j>C\}}\right] \leq \frac{c\log j}{j^{1/3}}, \qquad K_\xi \leq j \leq N^{2/5}. 
\]
We take $n$ sufficiently large so that $n\geq \max\{K_\xi, k_\xi\}$ and
$\hat b_j>C$ for every $j>n$, then take $N$ sufficiently
large so that $n<N$.
The semicircle quantile expansion gives
\[
\left|\hat b_j-(3\pi/2j)^{2/3}\right|
\leq C\left(j^{-1/3}+N^{-2/3}j^{4/3}\right)
\leq Cj^{-1/3},
\qquad K_\xi<j\leq N^{2/5}.
\]
Thus, on $\cF_{N,\xi,\eta}$, we have 
\[
\tilde{Y}_{N,n} \leq C(T+C_0)\sum_{j=n+1}^M\frac{n_j^2}{j^{4/3}}
+ C\sum_{j=n+1}^M
\frac{n_j^2|(3\pi/2j)^{2/3}-b_j|}{j^{4/3}}
+ C\sum_{j=n+1}^M
\frac{n_j^2}{j^{5/3}}.
\]
Using $\cF_{N,\xi,\eta}\subseteq\Ftwo$, $\bE_g[n_j^2\mid J]=1$ and conditioning on $J$, it follows that 
\begin{align*}
\bE\left[\tilde{Y}_{N,n}\boldsymbol{1}_{\cF_{N,\xi,\eta}}\right]
&\leq C_\xi\sum_{j=n+1}^M j^{-4/3} + C\sum_{j=n+1}^M\frac{\log j}{j^{5/3}} + C\sum_{j=n+1}^M \frac1{j^{5/3}} \leq C_\xi n^{-2/3} \log n.
\end{align*}
Combining the bounds of the two sums to arrive at
\[
\bP\left(
\cF_{N,\xi,\eta}\cap
\left\{Y_{N,n}>\frac{\xi}{4}\right\}
\right)
\leq
\frac{4C_\xi}{\xi} n^{-2/3} \log n.
\]
Outside this additional exceptional event,
on $\cF_{N,\xi,\eta}$, $|\Delta^{(2)}|\leq\xi/8$.

In summary, we choose the parameters in the following order. First choose $\eta>0$ so that \eqref{eq:eta-choice-first} and \eqref{eq:eta-choice-second} hold. Next choose $n_0>\max\{k_\xi, K_\xi\}$ large enough that the right-hand side of
\eqref{eq:centered-tail-bound} is at most $\xi$ and that all
$n$-dependent deterministic errors above are at most $\xi/4$. Then, for every fixed $n\geq n_0$ and every sufficiently large $N$,
there is an event $\mathcal F_{N,n}$ with $\mathbb P(\mathcal F_{N,n})\geq1-\xi$
on which
\[
|\Delta_{N,n}| \leq \frac{3\xi}{8} <\xi/2 \qquad \text{and} \qquad \left|\frac{n_1^2}{\ft_N}-\frac{n_1^2}{t_n}\right|
\leq\xi/2.
\]
This proves the lemma.
\end{proof}

We are now ready to prove the joint convergence.

\begin{proof}[Proof of Lemma \ref{lem:joint-conv}]
We write the vectors of random variables as
\[
X_N:= (a_1, \ft_N, Q_N, L_N), 
\qquad \cX_\infty:= (\a_1, \zeta_\infty, \cQ,\cZ).
\]
Take arbitrary $\mathbf{c}= (c_1, \dots, c_4) \in \bR^4$ and fix a bounded Lipchitz function $F: \bR \to \bR$. By Lemmas \ref{lem:s-sn} and \ref{lem:Q-truncation-at-n}, it follows that, for every $\xi>0$, there exists $n$, and correspondingly $X^{[n]}_N:= (a_1, t_n, Q^{[n]}_N, L_N)$, such that for sufficiently large $N$,
\[
\left\vert\bE\left[F\left(\mathbf{c}\cdot X_N\right)\right] 
- 
\bE\left[F\left(\mathbf{c}\cdot X_N^{[n]}\right)\right]\right\vert \leq \xi.
\]
The above estimate holds from the fact that the left-hand side is bounded by 
\beq\label{eq:bound-xi0}
2\|F\|_\infty \bP\left(\{|\ft_N-t_n|>\xi_0\} \cup \left\{\left\vert Q_{N}-Q_{N}^{[n]}\right\vert>\xi_0\right\}\right)+(|c_2|+|c_3|)\mathrm{Lip}(F)\xi_0,
\eeq
where we choose $\xi_0>0$ sufficiently small so that \eqref{eq:bound-xi0} is less than $\xi$.

Since $t_n$ and $\mathbf{c}\cdot X_N^{[n]}$ are continuous functions of $\{\la_j\}_{j=1}^N$ and the first $n$ largest eigenvalues of $J$ converges jointly to the $\Ar_1$ point field, by the continuous mapping theorem, we have
\[
\mathbf{c}\cdot X_N^{[n]} \longrightarrow \mathbf{c}\cdot \cX_n
\]
in distribution, where the limiting variable is of the form $\cX_n:=(\a_1, \zeta_n, \cQ_n,\cZ)$ with 
\[
\cQ_n := \sum_{j=1}^n\left[ \frac{n_j^2}{\a_1 -\a_j + \zeta_n} - \frac{1}{(2\pi j/3)^{2/3}}\right].
\]
Thus, $\lim\limits_{N\to \infty} \bE\left[F\left(\mathbf{c}\cdot X_N^{[n]}\right)\right] = \bE\left[F\left(\mathbf{c}\cdot \cX_n\right)\right]$. It remains to show $\lim\limits_{n\to \infty}\bE\left[F\left(\mathbf{c}\cdot \cX_n\right)\right]=\bE\left[F\left(\mathbf{c}\cdot \cX_\infty\right)\right]$. This requires proving an analog of Lemma \ref{lem:Q-truncation-at-n} for the comparison $|\cQ_-\cQ_n|$ (in which well-definedness of $\cQ$ is also verified), as well as 
an analog of Lemma \ref{lem:s-sn} in order to control $\zeta_\infty-\zeta_n$, where $\zeta_n$ is defined as the positive solution to
\beq\label{eq:zeta-n}
\sum_{j=1}^n \frac{n_j^2}{(\a_1-\a_j+\zeta_n)^2}=(H^2\b)^{-1}.
\eeq
Existence and uniqueness of $\zeta_n$ follows readily from the derivative of the left-hand side of \eqref{eq:zeta-n}, while the assumption that $\b \to \ttb$ and the fact that the infinite sum $\sum_{j=1}^\infty \frac{n_j^2}{(\a_1-\a_j+x)^2}$, for fixed $x>0$, is finite a.s.\@ implies that $\zeta_\infty$ is well-defined.
Since all the estimates for the eigenvalues $\la_j$ needed to establish these lemmas have direct analogues for the $\Ar_1$ point field (see, e.g., \cite{LS22}*{Section 6}), the arguments are almost identical and we omit the details. 

Lastly, we verify the independence between $\cZ$ and the three random variables given by the $\Ar_1$ point process. As outlined in Remark \ref{rmk:ind}, it suffices to prove the following claim: For every fixed $k \in \bN$, independent of $N$, the top $k$ rescaled eigenvalues $(a_1^{(N)}, \dots, a_k^{(N)})$ and $L_N$ are asymptotically independent. Applying this claim with $k=n$, where $n$ is obtained from Lemmas \ref{lem:s-sn} and \ref{lem:Q-truncation-at-n}, we obtain that $a_1, \ft_N, Q_N$ are asymptotically independent from $L_N$. 

By \cite{LP21}*{Theorem 1.8} with $t=0$, given a compact set $K \subset \bR$, there exists $\epsilon\in(0,1/6)$ such that, for $T:=(\log N)^{1-\epsilon}$, then for any $x\in K$, 
\beq\label{eq:charac-poly}
\Psi_N(x) = \exp\left(A_N+g_N -\frac12v_N+ \e_N(x)\right)(\mathrm{SAi}_x(0)+\Upsilon_x^{(N)}(0)),
\eeq
where $\Psi_N(x)$ is the weighted characteristic polynomial and satisfies
\beq\label{eq:log-charac-poly}
\log|\Psi_N(x)| = \log\det|(2+xN^{-2/3})I - J| -\frac{N}{2} -\frac16\log N+O(1), \quad N\to\infty.
\eeq
Furthermore, $\mathrm{SAi}_x(0)$ is the stochastic Airy function and in particular, $\boldsymbol{\chi}:= \{x: \mathrm{SAi}_x(0) = 0 \}$ has the law of the $\Ar_1$ point process; $g_N$ is a centered Gaussian, independent of $(\mathrm{SAi}_x(0), A_N)$ and 
\begin{align*}
\bE[A_N] &=0, \qquad \Var(A_N)=\log T+O(1) = O(\log\log N),\\
\Var(g_N) &= \frac23\log N +O(\log\log N), \quad v_N:=\Var(A_N+g_N)=  \frac23\log N +O(\log\log N).
\end{align*}
Lastly, 
$\e_N(x)$, $\Upsilon_x^{(N)}(0)$ are random and, with probability at least $1 - e^{-(\log N)^{1-\epsilon}}$,  
\beq\label{eq:logdet-small-terms}
\e_N(x), \Upsilon_x^{(N)}(0)  = O((\log N)^{\epsilon-\frac16}) , \qquad \log|\mathrm{SAi}_x(0)+\Upsilon_x^{(N)}(0)| = O(1),
\eeq
uniformly over $x \in K$. Taking logarithm of \eqref{eq:charac-poly} and combining with \eqref{eq:log-charac-poly}, one obtains, at $x=0$,
\begin{align*}
\log\det|2-J|-\frac{N}{2}+\frac16\log N
&= g_N - \frac12v_N+\frac13\log N + A_N + \re\e_N(0) + \log|\mathrm{SAi}_0(0)+\Upsilon_0^{(N)}(0)|  \\
&= g_N + O(\log\log N).
\end{align*}
The left-hand side is exactly $\sqrt{\frac23\log N}L_N$ (see \eqref{eq:QN-LN}), so we obtain that 
\[
L_N - \frac{g_N}{\sqrt{\Var{g_N}}} \to 0 \quad \text{in probability}.
\]

At the same time, the rescaled eigenvalues $a^{(N)}_1, \dots, a^{(N)}_N$ are $x_i$ where $x_1\geq x_2\geq \dots \geq x_N$ are the zeros of $\Psi_N(0)$. By \eqref{eq:charac-poly}, $x_i$'s are also zeroes of $\mathrm{SAi}_x(0)+\Upsilon_x^{(N)}(0)$. By tightness, with probability arbitrarily close to 1, there exists compact set $K\subset \bR$ which contains the top $n$ zeros of $\mathrm{SAi}_x(0)$, which we denote by $\chi^{(N)}_1>\chi^{(N)}_2>\dots >\chi^{(N)}_n$. Since the zeros of $\mathrm{SAi}_x(0)$ are simple a.s.\@ and $\Upsilon_x^{(N)}(0)=O((\log N)^{\epsilon-\frac16})$ uniformly on $K$, it holds that for each $j \leq n$, $|a^{(N)}_j - \chi^{(N)}_j| = |x_j - \chi^{(N)}_j| \to 0$ in probability. Union over finite $n$, then
\[
\max_{j\leq n}|a^{(N)}_j - \chi^{(N)}_j| \to 0 \quad \text{in probability}.
\]
Since $\boldsymbol{\chi}$ and $g_N$ are independent, we obtain the claim.
\end{proof}

\subsection{Derivative bounds needed for treatment of the integral}\label{sec:integral}

In this section, we derive Proposition \ref{prop:contour} by applying Proposition \ref{prop:contour_general}. The latter provides an asymptotic expansion of the contour integral, on the event that $(\g-\la_1)\sqrt{\cG''(\g)}\gg N^{-1/2}$. The error terms are then given in terms of $\cG^{(4)}(\g)/[N(\cG''(\g))^2]$ and $(\g-\la_1)\sqrt{\cG''(\g)}$. 

The following lemma provides the estimates we need of the first four derivatives of $\cG$ at $\g$. 

\begin{lemma}[Derivatives of $\cG$]\label{lem:cG-derivatives}
Given $\xi>0$, there exist constants $c_0, c>0$ depending on $\xi$ such that, with probability at least $1-\xi$, the following statements hold simultaneously.
\begin{enumerate}[label={(\roman*)}]
    \item $|\cG^{(\ell)}(\g)| \leq cN^{\frac23(\ell-1)}(\b-1)$ for each $\ell\in\{2,3,4\}$. 
    \item For the second derivative, $c_0(\b-1)N^{2/3} \leq |\cG''(\g)| \leq c(\b-1)N^{2/3}$. 
\end{enumerate}
\end{lemma}

\begin{proof}[Proof of Lemma \ref{lem:cG-derivatives}] 
Fix $\xi>0$. For $\ell\in \bN$, 
\beq\label{eq:G-derivatives}
\begin{split}
\frac{N^{-\frac23\ell+1}}{(\ell-1)!}
|\cG^{(\ell)}(\g)|
&= \sum_{j=1}^N \frac{1}{\left(a_1-a_j+\ft_N\right)^\ell} + \ell h^2\b N^{2/3}\sum_{j=1}^N \frac{n_j^2}{\left(a_1-a_j+\ft_N\right)^{\ell+1}}.
\end{split}
\eeq
There exists constants $p,C_0>0$ and $N_0$ depending on $\xi$ such that, for $N\geq N_0$
\beq\label{eq:event1}
\bP\left(n_1^2\geq p \text{ and } C_0^{-1}<\ft_N<C_0\right) \geq 1-\xi/2.
\eeq
The bounds on $\ft_N$ hold by Lemma \ref{lem:s-tight}. By Item 3 of Lemma \eqref{lem:eval-stats}, there exists $C_1>C$ depending on $\xi$ so that, for large $N$,
\beq\label{eq:event2}
\max_{2\leq \ell\leq 5}\left(\sum_{j=2}^N \frac{1}{(a_1-a_j)^\ell},\sum_{j=2}^N \frac{n_j^2}{(a_1-a_j)^\ell}\right)\leq C
\eeq
with probability at least $1-\xi/2$. On the intersection of the events \eqref{eq:event1} and \eqref{eq:event2}, by \eqref{eq:G-derivatives} and and $h^2\sim N^{-1/3}(\b-1)$, it holds for each $2\leq \ell \leq 5$ that
\beq\label{eq:kder_upper}
|\cG^{(\ell)}(\g)| 
\leq C_\xi N^{\frac23\ell-1} \left[1 + h^2\b N^{2/3}\right] \leq C'_{\xi}N^{\frac23(\ell-1)}(\b-1), \quad 2\leq \ell \leq 5
\eeq
for some constants $C_\xi, C'_\xi>0$ depending only on $\xi$. This proves part (i) of the lemma. 

Equation \eqref{eq:kder_upper} gives $\cG''(\g) \leq C_{\xi}N^{\frac23}(\b-1)$. Retaining only the first term in each sum of \eqref{eq:G-derivatives}, 
\beqq
\cG''(\g) > N^{\frac13}\ft_N^{-2} + 2 N h^2\b n_1^2\ft_N^{-3} \geq C''_\xi(\b-1)N^{2/3}
\eeqq
for some for some constant $C''_\xi>0$. The two bounds  together yield part (ii) of the lemma.
\end{proof}

By Lemma \eqref{lem:cG-derivatives}, given $\xi>0$, it holds with probability at least $1-\xi$ that, for large enough $N$, 
\beqq\label{eq:der-ratios}
\cG''(\g) \asymp (\b-1)N^{2/3}, \qquad \frac{\cG^{(4)}(\g)}{N(\cG''(\g))^2} = O\left([(\b-1)N^{1/3}]^{-1}\right).
\eeqq  
At the same time, by Proposition \ref{prop:crit-pt},  $\g-\la_1 \asymp N^{-2/3}$ with probability at least $1-\xi$ for large $N$. Therefore, 
\[
(\g-\la_1)\sqrt{\cG''(\g)} \asymp (\b-1)^{1/2}N^{-1/3},
\]
which is at least order $N^{-1/2}(\log N)^{1/4}$. In particular, it is strictly larger than order $N^{-1/2}$ and Proposition \ref{prop:contour_general} follows. For $\d>0$ a scalar multiple of $(\g-\la_1)\sqrt{\cG''(\g)} $,
\[
(\d \sqrt{N})^{-1}e^{-N\d^2/2} \ll \frac{\cG^{(4)}(\g)}{N(\cG''(\g))^2},
\]
which explains the error term  $O\left([(\b-1)N^{1/3}]^{-1}\right)$ in the statement of Proposition \ref{prop:contour}.

\section{Deferred proofs}\label{sec:proofs_deferred}
\subsection{Mesoscopic CLT}\label{sec:mesoCLT}

In this section we prove Theorem \ref{cor:mesorescaled} for Gaussian $\upbeta$-ensembles. For consistency with the related paper \cite{LambertPaquette23}, upon which our proof techniques are based, we present a version of our CLT in which the matrix is scaled to have limiting spectral support $[-1,1]$ (in the definition above, this corresponds to removing the factor $\frac14$ in the exponential).  The result in Theorem \ref{thm:meso} is easily translated to the version with limiting spectral support $[-2,2]$ that appears in Theorem \ref{cor:mesorescaled}.

\begin{theorem}[Mesoscopic CLT with spectral edge at 1]\label{thm:meso}
    Let $\varphi_N(z) = \det(z - (4N\upbeta)^{-1/2}A)$ where $A$ is an unnormalized $N \times N$ matrix from the Gaussian $\upbeta$-ensemble. Given a sequence $z = z_N$ converging to the rescaled spectral edge as 
    \[
    z = 1+ p_N \quad \text{where} \quad N^{-2/3}(\log N)^{\frac23(1+\a)} \leq p_N \leq C,
    \]
    for some constants $\a,C>0$, we have the following convergence in distribution. 
    \beq\begin{split}
    &\frac{\log(\varphi_N(z)) - Ng(z)-m_1(z)}{\sqrt{v_1(z)}} \to \cN\left(0,1\right),
    \qquad g(z)=\frac2\pi\int_{-1}^1\log(z-x)\sqrt{1-x^2}\dd x, \\
    &m_1(z)=\left(\frac{1}{\upbeta}-\frac12\right) \log\left(\frac{2\sqrt{z^2-1}}{z+\sqrt{z^2-1}}\right),\qquad 
    v_1(z)=\frac2\upbeta\log\left(\frac{z+\sqrt{z^2-1}}{2\sqrt{z^2-1}}\right)
    \end{split}\eeq

\end{theorem}
This theorem builds on the work of Lambert--Paquette and bridges a transitional regime between two of their results. Their result in the hyperbolic regime, \cite{LambertPaquette23}*{Theorem 1.5} gives a CLT similar to ours for the range $N^{-\frac29}\leq p_N\leq C$ (although the authors suggest that this range could be extended lower).  On the other hand, edge CLTs (see \cite{JKOP1}*{Theorem 1} and \cite{LambertPaquette21}*{Corollary 1.6}) cover the range $-C\leq p_N\ll N^{-2/3}(\log N)^2$.  Our theorem addresses the range between these two cases and can be derived fairly straightforwardly from \cite{LambertPaquette23}*{Theorem 1.7}.  Once, Theorem \ref{thm:meso} is proved, Theorem \ref{cor:mesorescaled} is a direct corollary, using the fact that
\beq\begin{split}
\sum_{i=1}^N\log(z-\la_i)&=N\log2+\log(\varphi_N(\tfrac12 z)),\\
Ns_0(z)&=N\log2+Ng(\tfrac12 z).
\end{split}\eeq

\begin{proof}[Proof of Theorem \ref{thm:meso}]  For every $n \in \bN$ with $n \leq N$, define
\beq
\Phi_n(z) = \det([z - (4N\upbeta)^{-1/2}A]_{n,n}),
\eeq
the characteristic polynomial of the principal $n \times n$ minor of $(4N\upbeta)^{-1/2}A$.  Then \cite{LambertPaquette23}*{Theorem 1.7} gives an asymptotic formula for $\Phi_n(z)$ when $1\leq n\leq N_H$, where $N_H$ denotes the largest index in the hyperbolic regime.  It turns out that, for a certain range of $z$, we get $N_H=N$  (i.e. Theorem 1.7 gives an asymptotic for the full log-characteristic polynomial).  In particular, if $z\geq 1+\frac12N^{-2/3}(\Omega\log N)^{\frac23}$ for some $\Omega\leq N^{\d/6}$ with $\d\in(0,\frac12)$, then \cite{LambertPaquette23}*{Definition 1.6} implies that $N_H=N$.  The parameter $\Omega$ is a slowly growing function that controls the probability with which Theorem 1.7 holds, and we will take it to be $(\log N)^\a$ for some $\a>0$.

Working within this setting where $N_H=N$ and $z$ is in the  region
\beq
\mathcal{D}_H := \left\{ z\in \bR:  z \geq 1 + N^{-2/3}(\Omega\log N)^{2/3} \right\},
\eeq
\cite{LambertPaquette23}*{Theorem 1.7} says that
\beq\label{eq:varphi}
\varphi_{N}(z) = \pi_{N-1}(z)\la_+(z)\frac{\exp\left(\sqrt{\frac{2}{\upbeta}}\mathfrak{g}_1(z)\right)}{\bE \exp\left(\sqrt{\frac{2}{\upbeta}}\mathfrak{g}_1(z)\right)}\left( 1 + O(|\Gamma_N(z)|)\right),
\eeq
where $\pi_{N-1},\la_+$ and $\mathfrak{g}$ are described below and, for any $\eta,R>0$, there exists $c_R(\upbeta,\d)$ such that
\beq
\max_{z\in\mathcal{D}_H}\PP\left(|\Gamma_N(z)|\geq\eta\right)\leq c_R^{-1}(N^{-c_R\eta^2\Omega}+N^{4-R\Omega}).
\eeq
Taking $\Omega=(\log N)^\a$ and $\eta=(\log N)^{-\a/2}$ and any $R>0$, we get $\PP\left(|\Gamma_N(z)|\geq\eta\right)\to0$.    This yields $\frac{\varphi_N(z)\bE \exp \left(\sqrt{\frac2\upbeta} \mathfrak{g}_1(z)\right)}{\pi_{N-1}(
z)\la_+(z)\exp \left(\sqrt{\frac2\upbeta} \mathfrak{g}_1(z)\right)} \to 1$ in probability, which implies that the quantity converges to 1 in distribution as well. Then, taking logarithm and applying the continuous mapping theorem, 
\beq\label{eq:logto0}
\log (\varphi_N(z)) - \log(\pi_{N-1}(z)\la_+) + \log \bE \exp\left(\sqrt{\frac{2}{\upbeta}}\mathfrak{g}_1(z)\right) - \sqrt{\frac{2}{\upbeta}}\mathfrak{g}_1(z) \to 0.
\eeq
Now we define $\la_+,\pi_{N-1},\mathfrak{g}_1$ and use them to compute the constants in our theorem.  The quantities $ \la_+(z)$ and $\mathfrak{g}_1(z)$ are a deterministic function and a Gaussian process respectively, satisfying 
 \beq
 \la_+(z):=\frac{z + \sqrt{z^2-1}}{2},\qquad 
 \sqrt{\frac2\upbeta
}\mathfrak{g}_1(z) \sim \cN\left( 0, -\tfrac2\upbeta \log \left(1-J(z)^2\right) \right),\qquad J(z):=z-\sqrt{z^2-1}
 \eeq
while $\pi_n$ denotes the $n$th monic Hermite polynomial with respect to the weight $e^{-2N x^2}$ on $\bR$.
We now consider the asymptotics of $\log(\pi_{N-1}(z)\la_+)$. By \cite{LambertPaquette23}*{Proposition A.3}, there is $\e>0$ such that 
\[
\pi_{N-1}(z)\la_+ = \pi_N(z)(1 + O(N^{-\e})).
\]
Furthermore, from \cite{LambertPaquette23}*{(A.10)}, we have
\beq\begin{split}
\pi_N&=\frac12(\g(z)+\g(z)^{-1})e^{Ng(z)}(1+O(N^{-\e}))\quad\text{where}\quad \g(z)=\left(\frac{z+1}{z-1}\right)^\frac14\\
&=\frac{(z+\sqrt{z^2-1})^\frac12}{2^\frac12(z^2-1)^\frac14}e^{Ng(z)}(1+O(N^{-\e})).
\end{split}\eeq
Finally, we note that
\beq\begin{split}
\bE \exp\left(\sqrt{\frac{2}{\upbeta}}\mathfrak{g}_1(z)\right)&=\exp\left(\frac12\left(\frac2\upbeta\Var\mathfrak{g}_1(z)\right)\right)
=\exp\left(-\frac1\upbeta\log(2-2z^2+2z\sqrt{z^2-1}))\right)\\
&=\exp\left(\frac1\upbeta\log\left(\frac{z+\sqrt{z^2-1}}{2\sqrt{z^2-1}}\right)\right)
\end{split}\eeq
Putting all this together, the asymptotics of the mean are 
\beq\label{eq:mean}
\begin{split}
\EE&[\log\varphi(z)]=\log(\pi_{N-1}(z)\la_+) - \log \bE \exp\left(\sqrt{\frac{2}{\upbeta}}\mathfrak{g}_1(z)\right)\\
&= \log \pi_N(z) -\frac{1}{\upbeta} \log\left(\frac{z+\sqrt{z^2-1}}{2\sqrt{z^2-1}}\right)+ O(N^{-\e})\\
&=Ns_0(z)+\left(\frac12-\frac{1}{\upbeta}\right) \log\left(\frac{z+\sqrt{z^2-1}}{2\sqrt{z^2-1}}\right)+O(N^{-\e}).
\end{split}
\eeq

\end{proof}

\subsection{Deferred from Section \ref{sec:steepestdescent}}\label{sec:deferred-contour}

\begin{proof}[Proof of Lemma \ref{lem:contour-properties}]
For (i), taking Taylor expansion about the saddle point $\g$,
\[
\cG(z)-\cG(\g)=\frac{\cG''(\g)}{2}(z-\g)^2+O((z-\g)^3), 
\]
where $\cG''(\g)>0$. In polar forms, $\cG''(\g) = |\cG''(\g)|$ and $z-\g = re^{\ii\theta}$, and as $r\to 0$,
\begin{align*}
\re[\cG(z)-\cG(\g)] &= \frac{|\cG''(\g)|}{2}r^2\cos(2\theta)+O(r^3),\\
\im[\cG(z)-\cG(\g)] &= \frac{|\cG''(\g)|}{2}r^2\sin(2\theta)+O(r^3).
\end{align*}
Thus, emanating from $\g$, there are four rays along which $\im\cG(z) = \im\cG(\g)=0$ that are tangent to the directions $\theta=\frac{k\pi}{2}$, for $k=-1, 0, 1, 2$. Considering the sign of $\cos(2\theta)$, the even values of $n$ correspond to directions of steepest ascent away from $\g$, while the odd values correspond to direction of steepest descent away from $\g$. Therefore, at $\g$, $\Gamma$ is tangent to the direction $\theta = \pm\frac{\pi}{2}$.

For (ii), we observe for every $y>0$ that 
\beq\label{eq:cG-imaginary}
\im \cG(x+\ii y) = \b y - \frac1N\sum_{j=1}^N \Arg \left(x-\la_j +\ii y\right) - \frac{h^2\b y}{N}\sum_{j=1}^N \frac{n_j^2}{(x-\la_j)^2+y^2},
\eeq
where $\Arg \left(x-\la_j +\ii y\right)\in(0,\pi)$ for each $j$ by the principal logarithms.
The identity
\beqq
\frac{\Arg(x-\la_j+\ii y)}{y}
=\int_{-\infty}^{\la_j}\frac{\dd t}{(x-t)^2+y^2}, \qquad y>0
\eeqq
which follows from $\frac{\dd}{\dd t}\Arg(x-t+\ii y)=\frac{y}{(x-t)^2+y^2}$ and the fundamental theorem of calculus, yields
\beqq
f(x,y):=\frac{\im\cG(x+\ii y)}{y}
=\b-\frac1N\sum_{j=1}^N
\left[
\int_{-\infty}^{\la_j}\frac{\dd t}{(x-t)^2+y^2}
+\frac{h^2\b n_j^2}{(x-\la_j)^2+y^2}
\right].
\eeqq
Differentiating, we obtain $\partial_y f(x,y)>0$.
Moreover,
\beqq
\lim_{y\to\infty}f(x,y)=\b,
\qquad
\lim_{y\downarrow0}f(x,y)=
\begin{cases}
-\infty, & x\leq\la_1,\\
\cG'(x), & x>\la_1.
\end{cases}
\eeqq
Since $\cG'(x)<0$ on $(\la_1,\g)$ and $\cG'(x)\geq0$ on
$[\g,\infty)$, there is exactly one positive solution $y(x)$ of
$f(x,y)=0$ for every $x<\g$, and none for $x\geq\g$.
By the implicit function theorem,
\beq\label{eq:Gamm-plus}
\Gamma^+:=\{x+\ii y(x):x<\g\}
\eeq
is real analytic, proving (ii).

Lastly, the symmetry $\cG(\overline z)=\overline{\cG(z)}$ for $z\in\bC\setminus(-\infty,\la_1]$ identifies the lower branch
\[
\Gamma^-:=\Gamma \cap\{z: \im z<0\}=\overline{\Gamma^+}.
\]
Thus $\Gamma$ is symmetric across the $x$-axis, proving (iii). The fact that $y(x)$ for $x<\gamma$ making up \eqref{eq:Gamm-plus} is strictly positive and (iii) together imply $\Gamma \cap \bR = \{\gamma\}$, proving (iv). 
\end{proof}

\subsection{Deferred from Section \ref{sec:hightemp}}\label{sec:deferred_hightemp}

\begin{proof}[Proof of Lemma \ref{lemma:hightemp_Ebound}] We work on the event $\cE_{\xi/3}\cap\cE'_{\xi/3}$, which holds with probability at least $1-\frac23 \xi$ (we leave this extra wiggle room of $\xi/3$ to allow for the use of Markov's inequality later).
Using Lemma \ref{lem:s_k_errorbd} and Markov's inequality, $E_1=\Olog(\frac{h^2\log(N^{2/3}(z-2))}{N(z-2)})$ and this lemma also gives the corresponding bound on $E_1^{(\ell)}$.  

To bound $E_2$, we observe that, using the lower bound on $z-2$ together with eigenvalue rigidity, we have $z-\la_i=(z-\lah_i)(1+o(1))$ and, following from this,
\beq
E_2^{(\ell)}(z)
=O\left(\frac{h^2}{N}\sum_{i=1}^N\left|\frac{(n_i^2-1)(\la_i-\lah_i)}{(z-\lah_i)^{\ell+2}}\right|\right).
\eeq
We now prove \eqref{eq:hightemp_E1E2deriv_bd} for $\ell\geq0$.  To achieve this, we need to break the sum into pieces.

\paragraph{For indices $[1,K]$} we can apply the events $|\hat{\la}_i-\la_i|<QN^{-\frac23}$ and $\max_{i\leq K} n_i^2<M$ from $\Ffive,\Fsix$.  We also 
use $z-\hat{\la}_i>z-2$.  This gives us
\beq
\frac{h^2}{N}\sum_{i=1}^K\left|\frac{(n_i^2-1)(\hat{\la}_i-\la_i)}{(z-\lah_i)^{\ell+2}}\right|
<\frac{h^2}{N}\sum_{i=1}^K\frac{QMN^{-\frac23}}{(z-2)^{\ell+2}}
=O\left(\frac{h^2}{N(z-2)^{\ell+1}}\right).
\eeq

\paragraph{For indices $[K,N^{2/5}]$} we take the expectation of the sum and will subsequently bound it using Markov's inequality. Using the bound \eqref{eq:rigidity_logversion_ii} from Lemma \ref{lem:rigidity_logversion}, and noting that $|\la_i-\lah_i|=|A_i|(1+o(1))$ for $i<\frac{N}{2}$, we have
\beq
\EE\left[\mathbf1_{\cE_{\xi/3}}\frac{h^2}{N}\sum_{i=K}^{N^{2/5}}\frac{|n_i^2-1||\la_i-\hat{\la_i}|}{(z-\hat{\la}_i)^{\ell+2}}\right]<\frac{h^2}{N}\sum_{i=K}^{N^{2/5}}\frac{N^{-2/3}}{(z-\hat{\la}_i)^{\ell+2}},
\eeq 
and by Markov's inequality, with probability approaching 1 on the event $\cE_{\xi/3}$,
\beq
\frac{h^2}{N}\sum_{i=K+1}^{N^{2/5}}\left|\frac{(n_i^2-1)(\hat{\la}_i-\la_i)}{(z-\hat{\la}_i)^{\ell+2}}\right|=\Olog\left(\frac{h^2}{N}\sum_{i=K}^{N^{2/5}}\frac{N^{-2/3}}{(z-\hat{\la}_i)^{\ell+2}}\right).
\eeq
We will combine this sum with the one in the next paragraph and bound them together.

\paragraph{For indices $[N^{2/5},N-N^{2/5}]$} we can apply classical eigenvalue rigidity to uniformly bound $|\hat{\la}_i-\la_i|<N^{-\frac23+\frac\e2-\frac{2}{15}}$ and use the event $\max |n_i^2-1|<N^{\e/2}$.  Then, $\e<\frac{2}{15}$, we have
\beq
\frac{h^2}{N}\sum_{i=N^{2/5}+1}^{N-N^{2/5}}\left|\frac{(n_i^2-1)(\hat{\la}_i-\la_i)}{(z-\hat{\la}_i)^{\ell+2}}\right|
=O\left(\frac{h^2}{N}\sum_{i=N^{2/5}+1}^{N-N^{2/5}}\frac{N^{-\frac23}}{(z-\hat{\la}_i)^{\ell+2}}\right).
\eeq
Combining this with the bound over the previous index set, we have
\beq
\frac{h^2}{N}\sum_{i=K+1}^{N-N^{2/5}}\left|\frac{(n_i^2-1)(\hat{\la}_i-\la_i)}{(z-\hat{\la}_i)^{\ell+2}}\right|=\Olog\left(h^2N^{-\frac23}s_{\ell+2}(z)\right)=\Olog\left(\frac{h^2}{N^\frac23(z-2)^{\ell+\frac12}}\right).
\eeq

\paragraph{For indices $[N-N^{2/5},N]$} we can apply classical eigenvalue rigidity to uniformly bound $|\hat{\la}_i-\la_i|<N^{-\frac23+\frac\e2}$ and use the event $\max |n_i^2-1|<N^{\e/2}$.  This gives us
\beq
\frac{h^2}{N}\sum_{i=N-N^{2/5}}^N\left|\frac{(n_i^2-1)(\hat{\la}_i-\la_i)}{(z-\hat{\la}_i)^{\ell+2}}\right|
<\frac{h^2}{N}\sum_{i=N-N^{2/5}}^N\frac{N^{-\frac23+\e}}{(z-\hat{\la}_i)^{\ell+2}}
=O(h^2N^{-\frac53+\e+\frac25}).
\eeq
Thus, for $\e<\frac{4}{15}$, this part of the sum contributes $o(h^2N^{-1})$.

\end{proof}

\subsection{Deferred from Section \ref{sec:lowtemp}}\label{sec:deferred-eval-stats}

\begin{proof}[Proof of Lemma \ref{lem:eval-stats}]
Fix $\xi>0$ and $\eta>0$. 

We first prove \textbf{Item 1}. Let $\xi'>0$ depending on $\xi$, to be chosen. Let $\d \in (0,2/5)$ and set 
\[
\cE_{[3]}:= \Fone\cap \Ftwo \cap \Fthree, 
\]
where the individual events are defined in Definition \ref{def:event}. 
By Corollary \ref{cor:event}, there are $K, T$ depending on $\xi'$ but not on $N$ such that, for sufficiently large $N$, 
\[
\bP(\cE_{[3]}) \geq 1-\xi'.
\]
On $\Fthree$, $|a_1| \leq T$. On $\Ftwo$, for $K \leq j \leq N^{2/5}$,  $\left\vert a_j + (3\pi j/2)^{2/3}\right\vert \leq \frac1{10}j^{2/3}$, implying that 
\[
-a_j \geq c_1j^{2/3}, \qquad c_1:= (3\pi/2)^{2/3} - 1/10 >0.
\]
Therefore, 
\beq\label{eq:a1-aj_fromK}
a_1-a_j \geq c_1j^{2/3} - T, \qquad K \leq j \leq N^{2/5}.
\eeq
If $j \geq (2T/c_1)^{3/2}$, then $a_1-a_j \geq \frac{c_1}{2}j^{2/3}$. For $j \geq N^{2/5}$, we have the estimate $N^{2/3}(2-\la_j) \geq \frac{c_2}{2}j^{2/3} $ for sufficiently large $N$. Indeed, the latter case holds by observing that 
\begin{align*}
N^{2/3}(2-\la_j) \geq N^{2/3}(2-\lah_j) - \frac{N^{\d}}{\min\{j^{1/3}, (N+1-j)^{1/3}\}} 
\end{align*}
where the rigidity error is $o(j^{2/3})$, uniformly over $j \geq N^{2/5}$ for sufficiently large $N$, and that $N^{2/3}(2-\lah_j) \geq c_2j^{2/3}$
for some absolute constant $c_2>0$ from Lemma \ref{lem:quantiles}.
Using $a_1 \geq -T$ on $\Fthree$,
\beq\label{eq:a1-aj_rest}
a_1-a_j = a_1 + N^{2/3}(2-\la_j) \geq -T+ \frac{c_2}{2}j^{2/3}\geq \frac{c_2}{4}j^{2/3}, \qquad j\geq N^{2/5}
\eeq
for sufficiently large $N$. Combining \eqref{eq:a1-aj_fromK} and \eqref{eq:a1-aj_rest} while taking
\[
k_{\xi'}\geq \max\{K, (2T/c_1)^{3/2}\} \qquad \text{and} \qquad c:=\min\{\frac{c_1}{2}, \frac{c_2}{4}\}>0
\]
then, on $\cE_{[3]}$, $a_1-a_j \geq cj^{2/3}$ for every $ j \geq k_{\xi'}$. This settles Item 1. 


We now consider \textbf{Item 2}. On the event $\cE_{[3]} = \cE_{[3]}(\xi')$, Item 1 holds, so for $n \geq k_{\xi'}$,
\beqq
\begin{split}
A_{N,n,\ell} 
&= \sum_{j=n+1}^N (a_1-a_j)^{-\ell} 
\leq c^{-\ell} \sum_{j=n+1}^N j^{-\frac23\ell} \leq c^{-\ell} \int_{n}^\infty x^{-\frac23\ell}\dd x 
= C_{\ell}n^{-\frac23\ell+1},
\end{split}
\eeqq
where, provided $\ell>3/2$, we have $C_\ell:=c^{-\ell}\left(\tfrac23\ell-1\right)^{-1}>0$. Take $C_n:=\max_{2 \leq \ell\leq 5} C_\ell n^{-\frac23\ell+1}$. Then, for sufficiently large $N$ and for $n\geq k_{\xi'}$,
\[
\bP\left(\max_{2 \leq \ell\leq 5}A_{N,n,\ell}>C_n\right) \leq \bP(\cE_{[3]}^c) \leq \xi'. 
\]
At the same time, conditioning on the disorder matrix $J$, the eigenvector matrix $U = [u_1, \dots, u_N]$ is fixed and $(n_1, \dots, n_N)^\top = U^\top g \sim \cN(0, I_N)$. The sum $B_{N,n,\ell}$ with numerators $n_j^2$ then satisfies
\[
\bE_g\left[B_{N,n,\ell}\vert J\right] = \sum_{j=n+1}^N \frac{1}{(a_1-a_j)^2} = A_{N,n,\ell}.
\]
Thus, on the event $\cE_{[3]}$, for $n\geq k_{\xi'}$, $\bE_g\left[B_{N,n,\ell}\vert J\right] \leq C_{\ell}n^{-\frac23\ell+1} \leq C_n$. This implies 
\beqq
\begin{split}
\bP_g(B_{N,n,\ell}> \eta) 
\leq \bP(\cE_{[3]}^c) + \bE\left[\boldsymbol{1}_{\cE_{[3]}}\bP_g(B_{N,n,\ell}> \eta\vert J)\right]
\leq \xi'+ \frac{C_n}{\eta}.
\end{split}
\eeqq
Taking $n_0\geq k_{\xi'}$ sufficiently large so that $C_{n_0} \leq \eta$ and $\frac{C_n}{\eta} \leq \xi'$. Then for sufficiently large $N$, 
\[
\bP\left(\max_{2\leq\ell\leq5} \max\{A_{N,n,\ell}, B_{N,n,\ell}\} > \eta\right) \leq \bP\left(\cE_{[3]}^c\right) + 8\xi' \leq 9\xi',
\]
for every $n \geq n_0$. We obtain Item 2. 

Lastly, we verify \textbf{Item 3}. Let $\xi''>0$ depending on $\xi$, to be chosen.   By Item 2, there exist $m=m(\xi'',\ell)$ and $N_1$ such that, for $N\geq N_1$,
\[
\bP\left(\max_{2\leq\ell\leq5} \max\{A_{N,m,\ell}, B_{N,m,\ell}\} \leq1 \right) \geq 1-\xi''.
\]
Choose $r,R>0$ such that, for all sufficiently large $N$, $\bP\left(\Ffour\right)=\bP\left(r<a_1-a_2<R\right)\geq1-\xi''.$
On this event, $a_1-a_j\geq a_1-a_2\geq r$ for all $2 \leq j\leq m$ and hence, $\sum_{j=2}^m(a_1-a_j)^{-\ell} \leq\frac{m-1}{r^\ell}$. 
Conditional on $J$, $\sum_{j=2}^m n_j^2\sim \chi^2_{m-1}$, so Markov's inequality gives
\[
\mathbb P_g\left(
\sum_{j=2}^m n_j^2>\frac{m-1}{\xi''}
\,\middle|\,J
\right)\leq\xi''.
\]
Thus, outside an event of probability at most $3\xi''$, 
\[
A_{N,\ell}\leq1+(m-1)r^{-\ell} \quad \text{and} \quad B_{N,\ell}\leq1+\frac{m-1}{\xi'' r^\ell}.
\]
Item 3 then follows upon taking $\eta_{\xi''}:=1+(m-1)(\xi'')^{-1}(\max_{2\leq\ell\leq5}r^{-\ell})$.

Together, we have shown 
\[
\bP(\text{Item 1}) \geq 1-\xi', \qquad \bP(\text{Item 2}) \geq 1-7\xi', \qquad \bP(\text{Item 3}) \geq 1-3\xi''.
\]
Let $\cE$ be the intersection of the three items. Then $\bP(\cE) \geq \sum_{j=1}^3\bP(\text{Item } j)-2 \geq 1-\xi$, 
upon taking $\xi', \xi''>0$ to be sufficiently small scalar multiples of $\xi$. This completes the proof of the lemma.
\end{proof}

\begin{proof}[Proof of Lemma \ref{lem:Xi_N}]
Fix positive constants $\xi$ and $R$. Let $x \in (0, R]$. Recall the random variables $\Xi_N(x)$, $A_{N,2}$ and $Y_N$ given in Definition \ref{def:eval-stats}. More specifically, 
\[
A_{N,2}:= \sum_{j=2}^N \frac{1}{(a_1-a_j)^2}, \qquad Y_N:= \sum_{j=2}^N \frac{1}{a_1-a_j} - N^{1/3}.
\]
Observe that, for any $x>0$,
\beq
\begin{split}
\Xi_N(x)
= \sum_{j=1}^N \frac{1}{a_1-a_j+x} - N^{1/3}
= \frac{1}{x} + Y_N + x\sum_{j=2}^N \frac{1}{(a_1-a_j)(a_1-a_j+x)}.
\end{split}
\eeq
Since $x>0$ and $a_1-a_j>0$ for all $2 \leq j \leq N$, $0 \leq \sum_{j=2}^N [(a_1-a_j)(a_1-a_j+x)]^{-1} \leq  A_{N,2}.$
Thus, 
\beq\label{eq:Xi-bound}
|\Xi_N(x)| \leq x^{-1}+|Y_N|+xA_{N,2}.
\eeq

By \cite{LS22}*{Theorem 6.1}, $Y_N$ converges in distribution to a random variable $Y$ involving the $\mathrm{Airy}_1$ random point field. Thus, there exists $0< L_\xi< \infty$ such that, for sufficiently large $N$, 
\[
\bP(|Y_N| \leq L_\xi) \geq 1-\xi/2.
\]
Finally, by Item 3 of Lemma \ref{lem:eval-stats}, there exists $0< M_\xi< \infty$ such that, for sufficiently large $N$,   
\[
\bP(A_{N,2} \leq M_\xi)\geq 1-\xi/2.
\]
Equation \eqref{eq:Xi-bound} then implies that, on the intersection of these two events, for every $C>0$, 
\beq
\begin{split}
|\Xi_N(x)| 
&\leq x^{-1} + L_\xi + C M_\xi, \qquad 0<x<C\\
&\leq C_\xi(1+x^{-1}), \qquad C_\xi:= 1+L_\xi+CM_\xi
\end{split}
\eeq
The intersection has probability at least $1-\xi$, proving the lemma. 
\end{proof}


\end{document}